\documentclass{amsart}
\usepackage{nicefrac}
\usepackage{amssymb, amsmath,mathtools}
\usepackage{mathrsfs}
\usepackage{amscd}
\usepackage{verbatim}
\usepackage{stmaryrd}
\usepackage[dvipsnames]{xcolor}
\usepackage{a4wide}
\usepackage{bbm}

\usepackage{enumitem}

\usepackage[colorlinks,linkcolor={blue},citecolor={blue},urlcolor={purple},bookmarks=true,bookmarksdepth=2]{hyperref}

\usepackage[colorinlistoftodos,prependcaption,textsize=tiny]{todonotes}

\usepackage{forest}
\usepackage{tikz}
\tikzset{>=latex}

\usepackage{tabularx}
\newcolumntype{L}{>{\arraybackslash}X}
\usepackage{multirow}

\theoremstyle{plain}
\newtheorem{theorem}{Theorem}[section]
\theoremstyle{remark}
\newtheorem{remark}[theorem]{Remark}
\newtheorem{example}[theorem]{Example}
\theoremstyle{plain}
\newtheorem{corollary}[theorem]{Corollary}
\newtheorem{lemma}[theorem]{Lemma}
\newtheorem{proposition}[theorem]{Proposition}
\newtheorem{definition}[theorem]{Definition}

\newtheorem{assumption}[theorem]{Assumption}

\numberwithin{equation}{section}

\newcommand{\N}{\mathbb{N}}

\newcommand{\Q}{\mathbb{Q}}
\newcommand{\R}{\mathbb{R}}

\newcommand{\ceqq}{\coloneqq}
\newcommand{\eqqc}{\eqqcolon}
\newcommand{\col}{\colon}  
\newcommand{\pf}{p_{\kern-.5pt \alpha}}
\newcommand{\ptf}{p_{\kern-.5pt \tilde{\alpha}}}

\newcommand{\E}{{\mathbb E}}
\renewcommand{\P}{{\mathbb P}}
\newcommand{\F}{{\mathscr F}}

\newcommand{\G}{\mathcal{G}}  
\newcommand{\eps}{\varepsilon}
\newcommand{\fsp}{\mathrm{L}^{\mathrm{det}}_{p,\kappa,\alpha}}
\newcommand{\gsp}{\mathrm{L}^{\mathrm{stoch}}_{p,\kappa,\tilde\alpha}}
\newcommand{\Opk}{\mathcal{O}_{p}^\kappa}

\newcommand{\wkqp}{w_{\scriptscriptstyle\kappa q/p}}
\newcommand{\wktqtp}{w_{\scriptscriptstyle\kappa\tilde q/\ptf}}

\newcommand{\wk}{w_{\kappa}}
\newcommand{\wn}{w_{\nu}}
 
\newcommand{\kc}{\kappa_{\mathrm{c}}}

\newcommand{\bphieps}{\Psi^{\eps}} 
\newcommand{\Om}{\Omega} 
\newcommand{\om}{\omega}

\newcommand{\guxG}{\gamma(U,X_{\nicefrac12+\tilde\alpha})}
\newcommand{\guxB}{\gamma(U,X_{\nicefrac12})}

\makeatletter
\newcommand{\plus}{%
  \DOTSB\mathop{\mathpalette\mattos@bigplus\relax}\slimits@
}
\newcommand\mattos@bigplus[2]{%
  \vcenter{\hbox{%
    \sbox\z@{$#1\sum$}%
    \resizebox{!}{0.9\dimexpr\ht\z@+\dp\z@}{\raisebox{\depth}{$\m@th#1+$}}%
  }}%
  \vphantom{\sum}%
}
\makeatother

\newcommand{\Tor}{\mathbb{T}}
\newcommand{\T}{\mathbb{T}}

\newcommand{\A}{{\mathcal A}}

\newcommand{\loc}{{loc}}

\newcommand{\calL}{\mathcal{L}}

\newcommand{\Xtr}{X_{1-\frac{1+\kappa}{p},p}}
\newcommand{\Xtrzero}{X_{1-\frac{1}{p},p}}

\DeclareMathOperator*{\esssup}{\textup{ess\,sup}}

\newcommand{\dd}{\,\mathrm{d}}
\newcommand{\ddd}{\mathrm{d}}

\renewcommand{\MR}{\mathrm{MR}}

\newcommand{\BB}{\mathcal{B}}

\newcommand{\one}{\mathbbm{1}}

\newcommand{\norm}[1]{{\left\vert\kern-0.25ex\left\vert\kern-0.25ex\left\vert #1
    \right\vert\kern-0.25ex\right\vert\kern-0.25ex\right\vert}}

\newcommand{\into}{\hookrightarrow}

\def\XXint#1#2#3{{\setbox0=\hbox{$#1{#2#3}{\int}$ }
\vcenter{\hbox{$#2#3$ }}\kern-.6\wd0}}

\allowdisplaybreaks

\begin{document}

\author{Esm\'ee Theewis}
\address[Esm\'ee Theewis]{Delft Institute of Applied Mathematics\\
Delft University of Technology \\ P.O. Box 5031\\ 2600 GA Delft\\The
Netherlands}
\email{e.s.theewis@tudelft.nl}

\author{Mark Veraar}
\address[Mark Veraar]{Delft Institute of Applied Mathematics\\
Delft University of Technology \\ P.O. Box 5031\\ 2600 GA Delft\\The
Netherlands.} \email{m.c.veraar@tudelft.nl} 

\date{December 24, 2026}
 
\title[Large deviations for SPDE\lowercase{s} in maximal regularity spaces]{Large deviations for SPDE\lowercase{s} in maximal regularity spaces} 



\begin{abstract} 
In the $L^p(L^q)$ maximal regularity framework for SPDEs developed by Agresti and the second author, we prove an abstract large deviation principle (LDP) and uniform large deviation principle (ULDP). 
    
We show that global well-posedness of a small-noise SPDE and its skeleton equations  already suffices for an LDP in the full maximal regularity topology.  
The result holds for multiplicative Gaussian noise under the structural and maximal regularity assumptions of the local well-posedness theory, which allow for critical initial data and critical nonlinearities. We use the weak convergence approach. No separate assumptions are imposed on the stochastic control problem arising in this approach. We verify the weak convergence conditions using our sharp results on skeleton equations from two earlier works. 
  
Under  additional uniform estimates for the skeleton equations over a set of initial data, we establish a ULDP over that set, again in the full maximal regularity topology. Moreover, in the subcritical case, under a compact embedding, we prove the ULDP over bounded sets of initial data assuming only global well-posedness. 

The topology of our LDP and ULDP controls fractional regularity in both time and space, and the corresponding path space often embeds continuously into H\"older spaces. For rare events involving slopes, spikes, or oscillations in time or space,   our results can therefore give bounds beyond the reach of a (U)LDP in the uniform topology. 

In subsequent work, we will present applications to stochastic reaction-diffusion equations.
\end{abstract}

\maketitle 

\setcounter{tocdepth}{1} 
\tableofcontents

\section{Introduction}\label{sec:intro}

In this paper, we study large deviations for parabolic stochastic evolution equations driven by small Gaussian noise, written in abstract form as  
\begin{equation}\label{eq:SEE}
\begin{cases}
&\ddd Y^{\eps}(t)+A(t,Y^{\eps}(t))Y^{\eps}(t)\dd t= \big[F(t,Y^{\eps}(t))+f(t)\big]\dd t \\
&\qquad\qquad\qquad\qquad\qquad\qquad\qquad+ \sqrt{\eps}\big[B(t,Y^{\eps}(t))Y^{\eps}(t)+G(t,Y^{\eps}(t))+g(t)\big]\dd W(t),\\
&Y^{\eps}(0)=x,
\end{cases}
\end{equation}
where $W$ is a $U$-cylindrical Brownian motion. 
The coefficients $A$ and $B$ denote the linear parts of the equation, while $F$ and $G$ are nonlinear mappings, and $f$ and $g$ are inhomogeneities. The equation is of quasilinear form, in the sense that  
for each $t$, $A(t,Y^\eps(t))$ and $B(t,Y^\eps(t))$ are linear operators with domain $X_1$. In the special case where $A(t,\cdot)$ and $B(t,\cdot)$ are independent of the second component,  we call the equation semilinear. 

Our first goal is to establish a large deviation principle (LDP) for solutions $Y^\eps$ in the limit ${\eps\downarrow 0}$. Typically, an LDP implies that the solutions $Y^{\eps}$ converge in probability to the solution $Y^0$ to the deterministic equation given by \eqref{eq:SEE} with $\eps=0$. Moreover, an LDP characterizes the exponentially small probabilities belonging to events such as $\{d(Y^\eps,Y^0)>M\}$ (i.e.\ a \emph{deviation} of $Y^\eps$ from $Y^0$). Here, $d$ denotes a metric for the topology on a space $\mathcal S$ which contains the paths of the solutions $Y^\eps$. More precisely, the LDP describes the probabilistic asymptotics of $Y^\eps$ for Borel measurable subsets $E\subset\mathcal S$  in the following way: 
\begin{equation}\label{eq:LDPbounds}
-\inf_{z\in E^\circ}I(z)\leq \liminf_{\eps\downarrow0}\eps\log \P(Y^\eps\in E)\leq \limsup_{\eps\downarrow0}\eps\log \P(Y^\eps\in E)\leq -\inf_{z\in \overline{E}}I(z),
\end{equation}
where $I\col \mathcal S\to [0,\infty]$ is a \emph{rate function} prescribed by the LDP and $E^\circ$ and $\overline{E}$ denote the interior and closure of $E$ in $\mathcal S$, respectively. We note that the stronger the topology on $\mathcal S$, the more information the LDP gives, since there are more open and closed sets. We will discuss this further in Subsection \ref{sub:advantage}.  

Our second goal is to establish a uniform large deviation principle (ULDP) for the solutions $Y^\eps =Y^\eps_x$, where we also vary the initial datum $x$.  
In this paper, we consider the Freidlin--Wentzell ULDP, which gives large deviation bounds uniformly over sets of initial data (see Definition \ref{def:uldp}). In particular, it implies the LDP for each fixed $x$ whenever the rate functions are good. 

While an LDP can be used to study the probabilities of deviations and transitions between states on fixed time intervals, a ULDP can also be used to characterize exit time asymptotics, as was initiated by Freidlin and Wentzell \cite{freidlin12}. Indeed, under suitable additional assumptions, a ULDP can be used to find exponential growth rates of exit times $\tau_x^\eps\ceqq\inf\{t>0:Y_x^\eps(t,\cdot)\notin D\}$, where $D$ is a set of functions (or distributions) of the spatial variable. In such applications, probabilistic bounds are derived by exploiting the Markov property of the solutions $Y^\eps_x$ and by restarting the SPDE with new initial data at later times. Therefore, uniformity over initial data in $D$ plays a crucial role for these applications (see  \cite{freidlin12,DZ10,BDS}).

\subsection{Related literature}
Early results on large deviations for SPDEs, including reaction-diffusion equations, were proved in \cite{freidlin88,Sowers92,peszat94,KX96}. 
Major progress was made when Budhiraja, Dupuis, and Maroulas developed the weak convergence approach  \cite{budhidupuis01,BDM08}. They gave sufficient conditions for the LDP that apply to a wide class of small-noise SPDEs. In many cases, this approach has significantly simplified proofs of the LDP for stochastic evolution equations and SPDEs. It is also one of the main tools in this work. 

Stochastic evolution equations of the form \eqref{eq:SEE} and LDPs for their solutions have   been studied in   different abstract frameworks.   
 A well-known framework is the variational setting  \cite{bensoussan72,pardoux,krylov81,liurockner15,rockner22, AV22variational}, in which   typically $X_1=V$ is a Hilbert space that is part of a Gelfand triple $(V,H,V^*)$, and $A(t,Y^\eps(t))\in \calL(V,V^*)$.  
For various abstract variational settings, the LDP has been proved in the variational maximal regularity topology $C([0,T];H)\cap L^2(0,T;V)$  \cite{LDP11,LDP17,LDP5} and in the topology of $C([0,T];H)$ \cite{LDP23}. Moreover, the LDP has been proved for more specific  variational settings, covering many fluid models \cite{LDP10,LDP9,LDP19,LDP18,LDP12,LDP7,LDP1}. 

Another well-known framework is the semigroup approach to SPDEs \cite{daprato14,brzezniak97}. 
In \cite{BDS}, Salins, Budhiraja, and Dupuis  used a semigroup framework on Banach spaces to give sufficient conditions for LDPs that hold uniformly over bounded sets of initial data. Their framework has been applied to obtain  ULDPs for various SPDEs, such as the stochastic Burgers and Burgers--Huxley equations \cite{SS23,GLM24,KKM26}.  

For non-parabolic equations, the weak convergence approach has also been used to prove LDPs in $C([0,T];E)$-type topologies. Recent examples include \cite{BGOR22} for the stochastic wave equation subject to geometric constraints and \cite[Th.\ 1.4]{CLP25} for the transport equation with rough transport noise.

\subsection{The stochastic maximal regularity framework}

In the present paper, we work in the framework for nonlinear SPDEs developed by Agresti and the second author in \cite{AV22nonlinear1,AV22nonlinear2,AVsurvey,AVoberwolfach}. Their framework is based on stochastic maximal regularity and treats solutions in time-weighted $L^p(L^q)$ settings. By now, large classes of examples are covered by this approach \cite{AV22nonlinear1,AV22nonlinear2,AVsurvey,AVoberwolfach,AVreac23,AVreac24,AgrSau,BrandtRoy}, and it was recently shown that the framework is well suited to SPDEs with non-trace-class noise \cite{AGV26}. We use the structural assumptions on the coefficients from the local well-posedness theory. Under maximal regularity  and   global well-posedness assumptions for the SPDE and   skeleton equations discussed below in Subsection \ref{sub:ass and math appr}, we prove an LDP in this framework (Theorem \ref{th:LDP abstract}).

Let us now sketch the framework. We use a time integrability parameter $p\in(2,\infty)$ and time weight $t^\kappa$ with $\kappa\in[0,p/2-1)$.  
Moreover, $X_0$ and $X_1$ are UMD Banach spaces of type $2$, with $X_1$ densely and continuously embedded in $X_0$.  The leading-order coefficient $A$ takes values in $\calL(X_1,X_0)$. We allow $A$ to depend on time and (in the quasilinear case) on the solution itself. Our approach also applies on unbounded domains, since it does not require a compact semigroup. The trace space for the initial data is the real interpolation space 
\[
  X_{1-\frac{1+\kappa}{p},p}\ceqq (X_0,X_1)_{1-\frac{1+\kappa}{p},p},
\]
and we take the initial data $x$ in an open subset $\Opk\subset X_{1-\frac{1+\kappa}{p},p}$.  
Thus, for fixed $p$, a weight $t^\kappa$ with exponent $\kappa>0$ allows for rougher initial data compared to the unweighted case ($\kappa=0$).

We first consider the case in which the drift nonlinearity $F$ takes values in $X_0$ and the noise nonlinearity $G$ takes values in $\gamma(U,X_{1/2})$, where $$X_\eta\ceqq[X_0,X_1]_\eta$$ denotes the complex interpolation space. In this case, the maximal regularity space in which we prove the LDP is the Polish space (see Subsection \ref{sub:function spaces})
\begin{align*}
  \mathcal S_{p,\kappa}(0,T)\ceqq &L^p(0,T,t^\kappa\dd t;X_1)\cap C([0,T];X_{1-\frac{1+\kappa}{p},p}) 
  \cap\bigcap_{\theta\in(0,1/2)}H^{\theta,p}(0,T,t^\kappa\dd t;X_{1-\theta}). 
\end{align*}
Thus, in addition to continuity in the trace space, this topology controls fractional Sobolev regularity in time with values in $X_{1-\theta}$. In particular, this space embeds into the H\"older space $C^{\theta-\nicefrac{(1+\kappa)}{p}}(0,T;X_{1-\theta})$ for $\theta\in(\frac{1+\kappa}{p},\frac12)$.  

To illustrate the assumptions on the nonlinearities, consider the following special case of Assumption \ref{ass:nonlinear}. We suppress the time variable in the notation. Let $\beta\in(1-\frac{1+\kappa}{p},1)$, $\rho>0$, and $X_{\beta,1}\ceqq(X_0,X_1)_{\beta,1}$. For each $n>0$, we assume that there exists $L_n>0$ such that
\[
  \|F(u)-F(v)\|_{X_0}\leq L_n(1+\|u\|_{X_{\beta,1}}^\rho+\|v\|_{X_{\beta,1}}^\rho)\|u-v\|_{X_{\beta,1}}
\]
for all $u,v\in X_1\cap\Opk$ with $\|u\|_{X_{1-\frac{1+\kappa}{p},p}},\|v\|_{X_{1-\frac{1+\kappa}{p},p}}\leq n$. The parameters $\beta$ and $\rho$ are required to satisfy
\begin{equation}\tag{\text{(sub)criticality}}
  1-\frac{1+\kappa}{p}\geq\frac{\beta(1+\rho)-1}{\rho}.
\end{equation}
We impose an analogous condition on $G$ with target space $\gamma(U,X_{1/2})$. Equality in these   conditions corresponds to the critical case. For many equations, the trace space for the initial data is then also critical with respect to the scaling of the equation, see \cite[\S1.2]{AVsurvey} for a further discussion.

In Assumption \ref{ass:nonlinear}, we use the more general conditions of \cite{AVoberwolfach}, which allow $F$ and $G$ to take values in the more regular spaces $X_\alpha$ and $\gamma(U,X_{1/2+\tilde\alpha})$, respectively. The shift parameters $\alpha,\tilde\alpha\geq0$ describe the additional spatial regularity of these target spaces. This regularity allows for weaker time integrability of $F(\cdot,u)$ and $G(\cdot,u)$ and relaxes the corresponding (sub)criticality conditions \eqref{eq: subcriticalF}--\eqref{eq: subcriticalG}. The case described above corresponds to $\alpha=\tilde\alpha=0$. We focus on an example  with trace-class noise in this Introduction. However, we emphasize that also non-trace-class noise is covered by our abstract result, treating the noise as in \cite{AGV26}, as soon as global well-posedness is obtained.  

\subsection{An example: the stochastic Allen--Cahn equation}

To illustrate the choice of function spaces in an application, consider the stochastic Allen--Cahn equation on the three-dimensional torus $\Tor^3$ with multiplicative noise, 
\begin{equation}\label{eq:AC}
\begin{cases}
  \ddd u^\eps-\Delta u^\eps\dd t=[u^\eps-(u^\eps)^3]\dd t+\sqrt{\eps}\textstyle{\sum_{n\geq1}}g_n(\cdot,u^\eps)\dd W^n,\\
  u^\eps(0)=u_0,
\end{cases}
\end{equation}
where $(W^n)$ is a sequence of independent standard real Brownian motions identified as an $\ell^2$-cylindrical Brownian motion and  $g=(g_n)_{n\geq1}\colon\Tor^3\times\R\to\ell^2$. The precise quadratic growth bound on $g$ is given in Example \ref{ex:AC intro}. Here, we focus on the drift terms. 

For the leading operator $A=-\Delta$, we may take $X_0=H^{s,q}(\Tor^3)$ and $X_1=H^{s+2,q}(\Tor^3)$, where $s\in\mathbb R$ and $q\in[2,\infty)$. The Laplacian has stochastic maximal regularity on this scale.  For $p\in(2,\infty)$ and $\kappa\in[0,p/2-1)$, the corresponding maximal regularity space is 
\begin{align}\label{eq: S intro}
\mathcal S_{p,\kappa}(0,T)
=&L^p(0,T,t^\kappa\dd t;H^{s+2,q}(\Tor^3))
\cap C([0,T];B_{q,p}^{s+2-2(1+\kappa)/p}(\Tor^3)) \notag\\& 
\cap \bigcap_{\theta\in(0,1/2)}
H^{\theta,p}(0,T,t^\kappa\dd t;H^{s+2-2\theta,q}(\Tor^3)),
\end{align}
where $B_{q,p}^{s+2-2(1+\kappa)/p}(\Tor^3)$ denotes a Besov space and $H^{s+2-2\theta,q}(\Tor^3)$ denotes a Bessel potential space.

The choice of $(p,\kappa,q,s)$ depends on the nonlinearities $F$ and $G$. For the drift $F(u)=u-u^3$, since $u^3-v^3=(u-v)(u^2+uv+v^2)$, Hölder’s inequality gives
\[
\|F(u)-F(v)\|_{L^{4/3}(\Tor^3)}
\lesssim
\big(1+\|u\|_{L^4(\Tor^3)}^2+\|v\|_{L^4(\Tor^3)}^2\big)
\|u-v\|_{L^4(\Tor^3)}.
\]
To obtain the local Lipschitz estimate, we note that $X_{\beta,1}\into X_{\beta}$, and for example, taking $q=3$, $s=-5/4$, and $\beta=3/4$,  Sobolev embeddings give
\[ 
X_\beta= H^{1/4,3}(\Tor^3)
\into L^4(\Tor^3),\qquad 
L^{4/3}(\Tor^3)
\into H^{-5/4,3}(\Tor^3)=X_0. 
\]
Thus the local Lipschitz estimate holds with $\rho=2$. Taking $p=3$, as in \cite[Ex.\ 8.16]{AVsurvey}, we can choose the critical weight  $\kappa=\frac18$,   satisfying exactly $1-\frac{1+\kappa}{3}=\frac58$. 
With this choice, the trace space for the initial data is $B^0_{3,3}(\mathbb T^3)$. Since $L^3(\mathbb T^3)\hookrightarrow B^0_{3,3}(\mathbb T^3)$, we can in particular take any initial datum $u_0\in L^3(\mathbb T^3)$. 

More generally, for each $s\in(-4/3,-1]$, there is a range of admissible exponents $p$ and $q$ and weights $\kappa$, as the example below demonstrates. If the critical weight $\kc$ is used, then the   trace space for the initial data is $B^{3/q-1}_{q,p}(\Tor^3)$. For $s<-1$, we may choose $q>3$, so we can also treat initial data in Besov spaces of negative smoothness.

\begin{example}[3D Allen--Cahn equation in critical spaces]\label{ex:AC intro} 
Suppose that $g\col\Tor^3\times\R\to\ell^2$
is measurable and that there exist $L,C>0$ such that for a.e.\ $x\in\Tor^3$ and all $y,z\in\R$,
\[
  \|g(x,y)-g(x,z)\|_{\ell^2}  \leq L(1+|y|+|z|)|y-z|,
  \quad   \|g(x,y)\|_{\ell^2}^2  \leq C(1+y^4).
\] 
Suppose that
\[
s\in( -\tfrac43,-1],\qquad  q\in[2,\infty),\qquad
 \frac3{3+s}<q<\frac3{2+s},\qquad \frac2{3+s-3/q}\leq p<\infty,
\]
\[
 0\leq\kappa\leq\kc\ceqq \tfrac p2(3+s-3/q)-1.  
\]
Let $u_0\in B^{s+2-2(1+\kappa)/p}_{q,p}(\Tor^3)$ and $T\in(0,\infty)$. Then, for $\eps_0\ceqq 1/C>0$, \eqref{eq:AC} is well-posed for all $\eps\in(0,\eps_0)$, and the family $(u^\eps)_{\eps\in(0,\eps_0)}$ satisfies the LDP as $\eps\downarrow0$ in the space
$\mathcal S_{p,\kappa}(0,T)$ defined in \eqref{eq: S intro},
with good rate function $I\col\mathcal S_{p,\kappa}(0,T)
\to[0,\infty]$ given by
\[
  I(z)=\frac12\inf\Big\{\int_0^T\|\psi(s)\|_{\ell^2}^2\dd s :
    \psi\in L^2(0,T;\ell^2),\ z=u^\psi \Big\},
\]
where $\inf\varnothing\ceqq\infty$ and  $u^\psi$ is the unique strong solution in $\mathcal S_{p,\kappa}(0,T)$ to
\[
\begin{cases}
  (u^\psi)'-\Delta u^\psi=u^\psi-(u^\psi)^3+\textstyle{\sum_{n\geq 1}}g_n(\cdot,u^\psi)\psi^n,\\
  u^\psi(0)=u_0.
\end{cases}
\]

Moreover, the Freidlin--Wentzell ULDP holds uniformly over bounded sets of initial data in $B^{s+2-2(1+\kappa)/p}_{q,p}(\Tor^3)$.
\end{example}

For comparison, in the analytically weak  variational setting ($V\ceqq X_1\ceqq H^{1}$), well-posedness for the Allen--Cahn equation is treated in 1D in \cite[Th.\ 7.1]{AVsurvey} and in 2D in \cite[Ex.\ 8.4]{BGV24}.  In 3D, the available Sobolev embeddings are too weak to treat the cubic nonlinearity in the analytically weak variational setting of \cite[\S7.1.1]{AVsurvey}. In the analytically strong variational setting ($V\ceqq X_1\ceqq H^{2}$), one can establish global well-posedness on $\Tor^d$ for $d\in\{2,3,4\}$, with $H^{1}$ initial data and stronger regularity assumptions on $g$. See for example \cite[Th.\ 7.4]{AVsurvey}. 

For H\"older-continuous initial data, we can obtain an LDP and a ULDP in a stronger topology and relax
the local Lipschitz assumption on $g$ in Example \ref{ex:AC intro}.  
Indeed, by working in a different parameter range, we can ensure that the trace space embeds into $L^\infty$.
Consequently, no growth restrictions on the local Lipschitz constants of $g$ are needed. 

\begin{example}[3D Allen--Cahn equation with H\"older-continuous
initial data]\label{ex:AC holder}
Let $\gamma\in(0,1)$ and $u_0\in C^\gamma(\Tor^3)$.
Suppose that $g\col\Tor^3\times\R\to\ell^2$ is measurable
and that there exist constants $C$ and $(L_R)_{R>0}$ such that for a.e.\ $x\in\Tor^3$, 
\begin{align*}
  \|g(x,y)-g(x,z)\|_{\ell^2}&\leq L_R|y-z|,\qquad y,z\in[-R,R],\\
  \|g(x,y)\|_{\ell^2}^2&\leq C(1+y^4),\qquad  y\in\R.
\end{align*}
Suppose that 
\[
 s=-1,\quad p\in(2,\infty),\quad q\in[2,\infty),\quad
 \kappa\in[0,p/2-1), \quad  \frac3q<\lambda\ceqq 1-\frac{2(1+\kappa)}p<\gamma.
\] 

Then there exists an $\eps_0>0$ such that \eqref{eq:AC}
is well-posed for all $\eps\in(0,\eps_0)$, and for every
$T\in(0,\infty)$, the family $(u^\eps)_{\eps\in(0,\eps_0)}$
satisfies the LDP as $\eps\downarrow0$ in the space
$\mathcal S_{p,\kappa}(0,T)$ defined in \eqref{eq: S intro}. 
Moreover, for every $0<\sigma<\gamma$, the LDP also
holds in
\[
 C([0,T];C^\sigma(\Tor^3)),
\]
with the good rate function given by the same
formula as in Example \ref{ex:AC intro}.

Furthermore, in both spaces, the Freidlin--Wentzell ULDP
holds uniformly over bounded sets of initial data in
$C^\gamma(\Tor^3)$. 
\end{example}

In this example, the (U)LDP in $C([0,T];C^\sigma(\Tor^3))$ is obtained by choosing for instance $\lambda\in(\sigma,\gamma)$, $\kappa=0,$ $p=\frac2{1-\lambda}$, and $q>\frac3{\lambda-\sigma},$ so that  $C^\gamma(\Tor^3)\into B^\lambda_{q,p}(\Tor^3)\into C^\sigma(\Tor^3)$. 

In a follow-up paper, we will prove the results of Examples \ref{ex:AC intro} and \ref{ex:AC holder}. 
Moreover, we will go beyond this scalar equation and study general classes of stochastic reaction-diffusion systems. Using the main results of this paper,
we will establish LDPs and Freidlin--Wentzell ULDPs in the time-weighted $L^p(L^q)$ maximal regularity topology under suitable
coercivity/dissipativity conditions on the coefficients in the spirit of \cite{AVreac24}.

\subsection{An advantage of the maximal regularity topology}\label{sub:advantage}

As noted after \eqref{eq:LDPbounds}, an LDP in a stronger topology gives more information. 
We establish the LDP in the full maximal regularity topology of $\mathcal S_{p,\kappa}(0,T)$ (see \eqref{eq: def S 0T}). 
This topology controls fractional regularity in both time and space.  Consider, for instance, an SPDE on the  torus
$\Tor^d$. For suitable choices of $X_0$ and $X_1$,  mixed Sobolev embeddings give $\mathcal S_{p,\kappa}(0,T)\into C^{\alpha,\beta}([0,T]\times\Tor^d)$ for some $\alpha,\beta\in(0,1)$.  
Therefore, for rare events involving steep slopes, spikes, or rapid oscillations in time or space, the LDP can provide information beyond that available from an LDP in the uniform topology. 

To illustrate this, consider the sum of the temporal and spatial H\"older seminorms
\[
J(u)\ceqq \sup_{0\leq s<t\leq T}\frac{\|u(t,\cdot)-u(s,\cdot)\|_\infty}{|t-s|^\alpha}+\sup_{\substack{x,y\in\Tor^d\\x\neq y}}\frac{\|u(\cdot,x)-u(\cdot,y)\|_\infty}{|x-y|_{\Tor^d}^\beta}. 
\]
We equip $C^{\alpha,\beta}([0,T]\times\Tor^d)$ with the norm $\|u\|_\infty+J(u)$. By the continuous embedding above, $J$ is continuous on $\mathcal S_{p,\kappa}(0,T)$ and balls $A_R\ceqq\{u\in\mathcal{S}_{p,\kappa}(0,T):J(u)<R\}$ and their complements are Borel. We note that such sets are also Borel in the uniform topology (by the Lusin--Souslin theorem, since $\mathcal S_{p,\kappa}(0,T)\into C([0,T]\times\T^d)$). Thus an LDP in the uniform topology does give bounds for these events. However, these bounds may be considerably less sharp, because the interior and closure are taken in the uniform topology. Indeed, each $A_R$ is open in $\mathcal S_{p,\kappa}(0,T)$, but in the uniform topology, every path in $A_R$ can be perturbed by oscillations of arbitrarily small amplitude and high frequency to make $J$ exceed $R$. Hence we have a rather extreme contrast: 
\[
A_R^{\circ,\mathcal S_{p,\kappa}(0,T)}=A_R,\qquad A_R^{\circ,C([0,T]\times\Tor^d)}=\varnothing.
\]
The LDP lower bound on the left-hand side of \eqref{eq:LDPbounds} with the uniform topology is therefore $-\infty$, while in the maximal regularity topology, the lower bound is zero for any $R>J(Y^0)$, since $A_R$ contains $Y^0$. 

Similarly, for the complementary event $J(Y^\varepsilon)\geq R$, the set $C([0,T]\times\Tor^d)\setminus A_R$ is dense in the uniform topology, so the corresponding LDP upper bound on the right-hand side of \eqref{eq:LDPbounds} is zero. 
On the other hand, suppose that $Y^0$ is the unique zero of $I$ and that $R>J(Y^0)$.
Then the closed set $\mathcal S_{p,\kappa}(0,T)\setminus A_R$ excludes $Y^0$. Since $I$ has compact sublevel sets by our main result, its infimum on this closed set is strictly positive. Hence, in the maximal regularity topology, the LDP upper bound for $\{J(Y^\eps)\geq R\}$  is strictly negative.

\subsection{Main abstract results and proof strategy}\label{sub:ass and math appr}

Our LDP result, Theorem \ref{th:LDP abstract}, will be proved by means of the weak convergence approach \cite{budhidupuis01}, where we use the adapted version  from \cite{matoussi}, see Proposition \ref{prop: weak convergence approach}. 
In this approach, besides the SPDE \eqref{eq:SEE} itself,   two   equations associated to \eqref{eq:SEE} play a key role.  The first is  the deterministic \emph{skeleton equation} given by 
\begin{equation}\label{eq:SEE skeleton}
\begin{cases}
& u'(t) +A(t,u(t))u(t) = F(t,u(t))+f(t)+ \big[B(t,u(t))u(t)+G(t,u(t))+g(t)\big]\psi(t),\\
&u(0)=x,
\end{cases}
\end{equation}
where $\psi\in L^2(0,T;U)$ is deterministic. The second is the \emph{stochastic control problem} given by 
\begin{equation}\label{eq:SEE controlled}
\begin{cases}
&\ddd X^{\eps}(t)+A(t,X^{\eps}(t))X^{\eps}(t)\dd t= \big(F(t,X^{\eps}(t))+f(t)\big)\dd t \\
&\quad\qquad\qquad\qquad\qquad\qquad\qquad\qquad +\big[B(t,X^{\eps}(t))X^{\eps}(t)+G(t,X^{\eps}(t))+g(t)\big]\bphieps(t)\dd t\\
&\qquad\qquad\qquad\qquad\qquad\qquad\qquad\qquad + \sqrt{\eps}\big[B(t,X^{\eps}(t))X^{\eps}(t)+G(t,X^{\eps}(t))+g(t)\big]\dd W,\\
&X^{\eps}(0)=x,
\end{cases}
\end{equation}
where $\bphieps$ is a predictable, a.s.\ $L^2(0,T;U)$-valued process. 

Our first main result, Theorem \ref{th:LDP abstract}, shows that the LDP in the space $\mathcal S_{p,\kappa}(0,T)$ is guaranteed if: 
\begin{enumerate}[label=\textit{\arabic*.},ref=\textit{\arabic*.}]
  \item\label{it:1intro} $A,B,F,G,f,$ and $g$ satisfy structural assumptions corresponding to those for local well-posedness in the stochastic maximal regularity framework (Assumption \ref{ass:nonlinear}).
  \item\label{it:2intro} The small-noise equation \eqref{eq:SEE} is globally well-posed (Assumption \ref{ass:glob SPDE}).
  \item\label{it:3intro} The skeleton equation \eqref{eq:SEE skeleton} is globally well-posed (Assumption \ref{ass:glob skel}).  
  \item\label{it:4intro} $A(\cdot,v)$ has deterministic maximal regularity for each fixed $v$ (Assumption \ref{ass:Av maxreg2}).
 \item\label{it:5intro} There exists an operator $A_0$ with stochastic maximal $L^p$-regularity (Assumption \ref{ass:refoperator SMR}). 
\end{enumerate}   
When we verify the weak convergence approach conditions, we need to prove energy estimates and convergence for solutions to \eqref{eq:SEE skeleton} and \eqref{eq:SEE controlled}. The key ingredients that make everything work are the deterministic maximal regularity of condition  \ref{it:4intro} and the sharp results for linear skeleton equations from our preliminary work \cite{TV26}. 

The conditions \ref{it:1intro}--\ref{it:4intro}\ have been inspired by the work \cite{T25L2LDP} of the first author. There, an abstract $L^2$ setting is considered,  similar to the variational setting but without the full coercivity assumption. The LDP is then proved under Assumptions  \ref{it:1intro}--\ref{it:2intro}\ and under two assumed uniform a priori bounds for the skeleton equation and the stochastic control problem (see \cite[Asm.\ 2.6]{T25L2LDP}). 

In the present work, thanks to additional stopping arguments, we no longer need  such an a priori bound for the stochastic control problem, and we have replaced the a priori bound for the skeleton equation by the global well-posedness in condition \ref{it:3intro}.  
However, under suitable assumptions, condition \ref{it:3intro}\ can still be verified by proving only an a priori bound for the skeleton equation: see Proposition \ref{prop:onlyaprioricrit} and Remark \ref{rem:onlyaprioriquasi}. 
These results rely on local well-posedness theory and blow-up criteria that we recently  established in  \cite{TV26NonlSkel}.  Here, a little improvement is that the a priori bound only needs to be proved for each fixed control $\psi$, rather than uniformly over balls of $\psi$ as was the case in \cite{T25L2LDP}. A further nice feature of the weighted setting ($\kappa>0$) is that the a priori bound is required only in a space of lower spatial regularity than $\mathcal S_{p,\kappa}(0,T)$ (Proposition \ref{prop:onlyaprioricrit}). Our first main result applies for $p>2$ and is complementary to \cite{T25L2LDP}, which establishes an LDP in the important case $p=2$.  
 
For each fixed initial datum $x$, the skeleton solutions are automatically uniformly bounded in $E_{p,\kappa}(0,T)$ over bounded sets of controls by Corollary \ref{cor:uniform skeleton estimate}. For the ULDP we also need uniformity over initial data $x\in D$. 
Our second main result, Theorem \ref{th:ULDP abstract}, shows that such a bound, together with a uniform maximal regularity estimate along the skeleton solutions, suffices for the Freidlin--Wentzell ULDP under the remaining assumptions of our LDP result. 

Our third main result, Theorem \ref{th:ULDP compact subcritical}, concerns the subcritical case with a compact embedding of $X_1$ into $X_0$.  Under slightly stronger local Lipschitz assumptions
on $A$ and $B$, both uniform bounds already follow from global well-posedness of the skeleton equation for each fixed $x$, and the Freidlin--Wentzell ULDP holds over bounded sets of initial data.

In Section \ref{sec:LDP no ULDP}, we give a counterexample showing that the uniform a priori estimate for the skeleton
equation in our second main result and the compact embedding in our third main result cannot be omitted in general, even in the semilinear subcritical case.

\subsection{Organization of the paper}

In Section \ref{sec:prelim}, we discuss some notation and preliminaries. In Section \ref{sec:LDP abstract}, we specify the framework and assumptions and state our three main results, Theorem \ref{th:LDP abstract} (LDP), Theorem \ref{th:ULDP abstract} (ULDP), and Theorem \ref{th:ULDP compact subcritical} (ULDP in the subcritical case).  In Section \ref{sec:skeleton}, we prove the weak convergence approach condition concerning weak-strong continuity  for the skeleton equation. In Section \ref{sec:stoch control}, we turn to the stochastic control problem and prove the corresponding weak convergence approach condition. Using these results, in Section \ref{sec:main result proof}, we give the proof of Theorem \ref{th:LDP abstract}.   In Section \ref{sec:ULDP}, we  extend a result from Section \ref{sec:stoch control} and give the proof of Theorem \ref{th:ULDP abstract}. 
In Section \ref{sec:applicationtools}, we discuss several results that can be used to prove global well-posedness of the skeleton equation, which is one of the assumptions in Theorem \ref{th:LDP abstract}. Moreover, we provide tools for proving a uniform a priori estimate for the skeleton equation, which is needed to apply Theorem \ref{th:ULDP abstract}.  
In Section \ref{sec:ULDP compact subcritical}, we prove Theorem \ref{th:ULDP compact subcritical}. In Section \ref{sec:LDP no ULDP}, we discuss a counterexample to the ULDP.

\section{Preliminaries}\label{sec:prelim}

Throughout this paper, we let $X_0$ and $X_1$ be separable Banach spaces that are UMD and of type 2, and such that $X_1\into X_0$ continuously and densely. We let $U$ be a real separable Hilbert space.  

\subsection{Function spaces}\label{sub:function spaces}

We write $\R_+\ceqq [0,\infty)$. 
For $p\in(1,\infty)$, $\kappa\in[0,\infty)$, and $s,t\in \R$, we define  
$$\wk(t)\ceqq |t|^\kappa,\qquad \wk^s(t)\ceqq |t-s|^\kappa. $$  
For a normed space $X$ and a measurable function $w\col (s,T)\to (0,\infty)$, we define the following weighted Lebesgue space:
\begin{align*}
&L^p(s,T,w;X)\ceqq \{f\in L^0(s,T;X): \|f\|_{L^p(s,T,w;X)}<\infty\},\\
&
\|f\|_{L^p(s,T,w;X)}\ceqq \|w^{1/p}f\|_{L^p(s,T;X)}= \Big(\int_s^T w(t)\|f(t)\|_X^p\dd t\Big)^{1/p}.  
\end{align*} 
Analogously, we define the Sobolev spaces $W^{k,p}(s,T,w;X)$ for $k\in\N$. 
Furthermore, we will use the Bessel potential spaces 
\begin{equation}\label{eq:defH}
  H^{\theta,p}(s,T,w;X)\ceqq [L^p(s,T,w;X),W^{1,p}(s,T,w;X)]_\theta, \qquad \theta\in[0,1],
\end{equation}
as well as the space of continuous functions $C([s,T];X)$ equipped with the supremum norm.  

Throughout this paper, 
for $\theta\in(0,1)$ and $r\in[1,\infty]$, we let 
\[
X_\theta\ceqq [X_0,X_1]_\theta,\qquad X_{\theta,r}\ceqq (X_0,X_1)_{\theta,r}
\]
denote the complex and real interpolation spaces, respectively (see for example \cite[App.\ C]{HNVWvolume1}). 
We define the following function spaces:  
\begin{align}
&E_{p,\kappa}(s,T)\ceqq L^p(s,T,\wk^s;X_1)\cap C([s,T];\Xtr), \label{eq: def E}\\ 
&\mathcal{S}_{p,\kappa}(s,T)\ceqq E_{p,\kappa}(s,T)\cap 
\bigcap_{\theta\in(0,\theta_*)}H^{\theta,p}(s,T,\wk^s;X_{1-\theta}), \label{eq: def S 0T}
\end{align}
where $\theta_*\ceqq (\frac12-\tilde\alpha)\wedge(1-\alpha)\in(\frac{1+\kappa}{p},\frac12]$ with $\alpha, \tilde\alpha$ to be specified in Assumption \ref{ass:nonlinear}. 

Observe that by \cite[Th.\ 4.5, Cor.\ 5.2]{ALV23} and the use of an extension operator (see \cite[Prop.\ L.4.5]{HNVWvolume3}), we have the following trace embedding for any $\theta\in (\frac{1+\kappa}{p},\theta_*)\subset (\frac{1+\kappa}{p},1]$:  
\begin{equation}\label{eq:traceembtheta}
L^p(s,T,\wk^s;X_1)\cap H^{\theta,p}(s,T,\wk^s;X_{1-\theta}) \into C([s,T];\Xtr).   
\end{equation} 
The embedding constant can be taken nondecreasing in $T$ if one restricts to functions vanishing at the initial time $s$, cf.\ \cite[Prop.\ 2.10(a)]{AV22nonlinear1}. 
For $s>0$, as we are away from zero, we have a continuous restriction mapping $\mathcal S_{p,\kappa}(0,T)\to L^p(s,T;X_1)\cap H^{\theta,p}(s,T;X_{1-\theta}) \into C([s,T];\Xtrzero)$, using \eqref{eq:traceembtheta} with weight 1. 

We claim that $\mathcal{S}_{p,\kappa}(s,T)$ is a Polish space.    
Since $X_0$ and $X_1$ are UMD, and recalling the definition \eqref{eq:defH}, we have by \cite[Th.\ 3.18]{LV20} and \cite[Lem.\ 5.4]{LMV18} (for $(0,T)\subset\R_+$): 
\[
H^{\theta,p}(s,T,\wk^s;X_{1-\theta})= [L^p(s,T,\wk^s;X_1),W^{1,p}(s,T,\wk^s;X_0)]_\theta, \qquad \theta\in[0,1].
\]
Combining this with reiteration for complex interpolation, it follows that 
\begin{align}\label{eq:reiteration H}
[L^p(s,T,\wk^s;X_1), H^{\theta,p}(s,T,\wk^s;X_{1-\theta})]_{\nicefrac{\theta_0}{\theta}}=  H^{\theta_0,p}(s,T,\wk^s;X_{1-\theta_0}) 
\end{align}
for all $0<\theta_0<\theta<1$, and hence, 
\[
L^p(s,T,\wk^s;X_1)\cap H^{\theta,p}(s,T,\wk^s;X_{1-\theta})\into H^{\theta_0,p}(s,T,\wk^s;X_{1-\theta_0}).
\]
Therefore, recalling  also \eqref{eq:traceembtheta}, $\mathcal{S}_{p,\kappa}(s,T)$ is completely metrized by 
\begin{equation}\label{eq:S metric}
d(f,g)\ceqq \|f-g\|_{L^p(s,T,\wk^s;X_1)}
+\sum_{j\in\N}2^{-j}(1\wedge\|f-g\|_{H^{\theta_j,p}(s,T,\wk^s;X_{1-\theta_j})}),
\end{equation}
where we pick any sequence $(\theta_j)_j\subset (\frac{1+\kappa}{p},\theta_*)$ such that $\theta_j\uparrow\theta_*$. Separability holds by separability of $L^p(s,T,\wk^s;X_1)$ and each $H^{\theta_j,p}(s,T,\wk^s;X_{1-\theta_j})$, recalling that $X_0$ and $X_1$ are separable. 

\subsection{Strong solutions}

Both deterministic and stochastic nonlinear evolution equations play a role in this paper. Let us introduce the corresponding solution notions. 
For $T\in(0,\infty)$ and $f\in L^1(0,T;X_0)$,  we consider 
\begin{equation}
\label{eq:parabolic_problem_general}
\begin{cases}
u'(t) + \mathcal{A}(t,u(t))= f(t),\\
u(0)=x.
\end{cases}
\end{equation}  
 Furthermore, for progressively measurable $f\in L^0(\Om; L^1(0,\tau;X_0))$ and $g \in L^0(\Om; L^2(0,\tau;\guxB))$ with $\tau\col\Om\to[0,T]$ a stopping time, we consider 
 \begin{equation}
\label{eq:parabolic_problem_general_stoch}
\begin{cases}
  \ddd u(t) +\mathcal{A}(t,u(t))\dd t=f(t)\dd t +[\mathcal{B}(t,u(t))+g(t)]\dd W(t),\\
  u(0)=x.
\end{cases}
\end{equation}  

We will be working with the following solution notions. 

 \begin{definition}[Strong solution]\label{def: strong sol} 
Let $T\in(0,\infty)$. Let $\mathcal{A}\col [0,T]\times X_1\to X_0$ and $\mathcal{B}\col[0,T]\times X_1\to \guxB$ be strongly measurable and let $x\in X_0$. Let $p\in(2,\infty)$ and $\kappa\in[0,p-1)$.

Let $f\in L^1(0,T;X_0)$.  
A function $u\in L^0(0,T;X_1)$  is called a {\em strong solution} to \eqref{eq:parabolic_problem_general} if  $\mathcal A(\cdot,u(\cdot))\in L^1(0,T;X_0)$ and  
\[
u(t) = x-\int_0^t \mathcal A(r,u(r)) \dd r + \int_0^t f(r) \dd r, \quad t\in[0,T].
\] 
In this case, $u\in W^{1,1}(0,T;X_0)\cap C([0,T];X_0)$, and we will always use this continuous version of $u$.

Let $\tau\col\Om\to[0,T]$ be a stopping time. Let $f\in L^0(\Om; L^1(0,\tau;X_0))$ and $g \in L^0(\Om; L^2(0,\tau;\guxB))$ be progressively measurable.  
A progressively measurable process 
$u\col[0,\tau]\times\Om\to X_0$ is called a
\textit{strong solution} to \eqref{eq:parabolic_problem_general_stoch} on $[0,\tau]$ if $u \in L^0(0,\tau;X_1)$ a.s., $\mathcal A(\cdot,u(\cdot))\in L^1(0,\tau;X_0)$ a.s., $\mathcal B(\cdot,u(\cdot))\in L^2(0,\tau;\guxB)$ a.s., 
and a.s. 
\[
u(t)=x -\int_0^t \mathcal A(r,u(r))\dd r+\int_0^t f(r)\dd r
+\int_0^t [\mathcal B(r,u(r))+g(r)]\dd W(r), \quad t\in[0,\tau].
\] 
In this case, $u$ admits a version in $C([0,\tau];X_0)$, and we will always use this continuous version of $u$. 
\end{definition}

We also allow $\mathcal A$ and $\mathcal B$ to be defined on $[0,T]\times \mathcal O$ for an open subset $\mathcal O\subset X_1$,
provided that $u$ is a.e.\ $\mathcal O$-valued. For equations starting at time $s>0$ and for $T\in(s,\infty)$, the definition of strong solution is used analogously. 

\subsection{Deterministic and stochastic maximal regularity}\label{sub:MR SMR}

We will be using the following notion for deterministic maximal regularity. 

\begin{definition}[Maximal regularity]\label{def: MR}
Let $A\col\R_+\to\calL(X_1,X_0)$ be strongly measurable in the strong operator topology and suppose that $\sup_{t\in [0,T]} \|A(t)\|_{\calL(X_1, X_0)}<\infty$ for all $T\in(0,\infty)$.  
Let $p \in (1, \infty)$ and $\kappa \in [0,p-1)$. 

We say that $A$ has maximal $L^p(s,T,w_\kappa^s;X_0)$-regularity if there is a constant $C$ such that for all $f\in L^p(s,T,w_{\kappa}^s;X_0)$, there exists a unique strong solution $u\in L^p(s,T,w_{\kappa}^s;X_1)\cap W^{1,p}(s,T,w_{\kappa}^s;X_0)$ to 
\begin{equation}\label{eq: MR eq}
\begin{cases}
  u'  +Au =f,\\
  u(s)=0,
\end{cases}
\end{equation}
and for any $t\in (s,T]$ and any strong solution $v\in L^p(s,t,w_{\kappa}^s;X_1)\cap W^{1,p}(s,t,w_{\kappa}^s;X_0)$ to \eqref{eq: MR eq},  
\begin{equation*} 
\max\{\|v\|_{L^p(s,t,w_{\kappa}^s;X_1)},\|v\|_{W^{1,p}(s,t,w_{\kappa}^s;X_0)} \} \leq C\|f\|_{L^p(s,t,w_{\kappa}^s;X_0)}.
\end{equation*} 
The infimum of all admissible constants $C$ will be denoted by $M_{p,\kappa,A}(s,T)$ and is called the \emph{maximal $L^p(s,T,w_{\kappa}^s;X_0)$-regularity constant}. 
\end{definition}

We will use the following stochastic maximal regularity notion for an  autonomous  operator $A_0\in\calL(X_1,X_0)$. 

\begin{definition}[Stochastic maximal regularity]\label{def: SMR}
Let $A_0\in \calL(X_1,X_0)$. 
Let $p\in(2,\infty)$, $\kappa\in[0,p/2-1),$ and $T\in(0,\infty)$. We say that $A_0$ has stochastic maximal $L^p(0,T,\wk;X_0)$-regularity if the following holds: 

There exist constants $C,C_{\theta}$ such that for all $s\in [0,T)$ and every stopping time $\tau\col\Om\to [s, T]$, every progressively measurable $f\in L^p(\Om; L^p(s,\tau,w_\kappa^s;X_0))$ and $g \in L^p(\Om; L^p(s,\tau, w_\kappa^s;\gamma({U},X_{\nicefrac12})))$, there exists a unique strong solution $u \in L^p(\Omega; L^p(s, \tau, w_\kappa^s; X_1))$ to  
\begin{equation}\label{eq: SMR eq}
\begin{cases}
  \ddd u +A_0u\dd t=f\dd t +g\dd W,\\
  u(s)=0
  \end{cases}
\end{equation} 
 on $[s, \tau]$, and  
\begin{equation*}
\|u\|_{L^p(\Omega; L^p(s,\tau,w_{\kappa}^s;X_1))} \leq C\|f\|_{L^p(\Omega; L^p(s,\tau,w_{\kappa}^s;X_0))} + C\|g\|_{L^p(\Omega; L^p(s,\tau,w_{\kappa}^s;\gamma({U}, X_{\nicefrac12})))},
\end{equation*} 
and for all $\theta \in (0,1/2)$, if $\tau=t\in(s,T]$ is deterministic, then $u$ satisfies
    \[
    \|u\|_{L^p(\Omega; H^{\theta,p}(s,t, w_ \kappa^s; X_{1-\theta}))} \leq C_{\theta}\|f\|_{L^p(\Omega; L^p(s,t, w_\kappa^s; X_0))} + C_{\theta}\|g\|_{L^p(\Omega; L^p(s,t, w_\kappa^s; \gamma({U}, X_{\nicefrac12})))}.
    \]
\end{definition}

The definition above, when satisfied for all finite $T$, is also written as $(A_0, 0) \in \mathcal{SMR}_{p,\kappa}^{\bullet}$ in the literature.  
For autonomous operators $A_0\in\calL(X_1,X_0)$, the next remark summarizes some implications and relations between deterministic and stochastic maximal regularity. 

We note that by using (2) and (4) below, one could equivalently require the conditions for stochastic maximal regularity in Definition \ref{def: SMR} only for deterministic $\tau=t$, see also \cite[\S3.4]{AVsurvey}.  
 
\begin{remark}\label{rem:SMR implications}
Let $A_0\in \calL(X_1,X_0)$. The following holds for deterministic maximal regularity:
\begin{enumerate} 
\item 
If $A_0$ has maximal $L^p(0,T,\wk;X_0)$-regularity
for some $T\in(0,\infty),p\in(1,\infty)$, and $\kappa\in[0,p-1)$, then $A_0$ has maximal $L^r(s,t,w_\nu^s;X_0)$-regularity for all $0\leq s<t<\infty$, $r\in(1,\infty)$, and $\nu\in[0,r-1)$ by translation and extrapolation, see \cite[Th.\ 17.2.26, Th.\ 17.2.31, Prop.\ 17.2.36]{HNVWvolume3}. 
    
\item If $A_0$ has maximal $L^p(0,T,\wk;X_0)$-regularity, then $-A_0$ generates an analytic semigroup.  
    
\item If $A_0$ has maximal $L^p(0,T,\wk;X_0)$-regularity, then nonzero initial data $u(s)=x\in\Xtr$ can be added to equation \eqref{eq: MR eq} in Definition \ref{def: MR}, and the estimate holds with an additional term $C\|x\|_{\Xtr}$ on the right-hand side (with a new constant $C$), see \cite[Lem.\ 2.3]{TV26}. 
\end{enumerate}
Furthermore, we have the following for stochastic maximal regularity:
\begin{enumerate}[resume]
\item If $A_0$  has stochastic maximal $L^p(0,T,\wk;X_0)$-regularity, then $A_0$ has maximal $L^p(0,T,\wk;X_0)$-regularity (by taking $g=0$). 
\item If $A_0$ has stochastic maximal $L^p(0,T,\wk;X_0)$-regularity
for some $T\in(0,\infty),p\in[2,\infty)$, and $\kappa\in[0,p/2-1)\cup\{0\}$, then $A_0$ has stochastic maximal $L^r(s,t,w_\nu^s;X_0)$-regularity for all $0\leq s<t<\infty$, $r\in(2,\infty)$, and $\nu\in[0,r/2-1)$ by translation and extrapolation, see \cite{AVstability20} and \cite{LoVer}. 
\item By \cite[Prop.\ 3.11]{AVsurvey}, if $A_0$  has stochastic maximal $L^p(0,T,\wk;X_0)$-regularity, then nonzero initial data   $u(s)=x\in\Xtr$ can be added to \eqref{eq: SMR eq} in Definition \ref{def: SMR}, with an additional term $C_{\theta}\|x\|_{\Xtr}$ on the right-hand side of the estimate. Furthermore, the   $L^p(\Omega; H^{\theta,p}(s,t, w_ \kappa^s; X_{1-\theta}))$ regularity and estimate in Definition \ref{def: SMR} also hold on random intervals $(s,\tau)$ for stopping times   $\tau\col\Om\to [s, T]$. 
\end{enumerate}  
\end{remark} 

For a sufficient condition for stochastic maximal $L^p(0,T,w_\kappa;X_0)$-regularity in terms of a bounded $H^\infty$-calculus and a geometric restriction on $X_0$, we refer to \cite{lorist2026necessary} and the references therein. The geometric restriction, known as the $S_p$-condition, is fulfilled for $p\in(2,\infty)$ if $X_0$ is isomorphic to a closed subspace of an $L^q$-space with $q\in[2,\infty)$. It is also fulfilled for $p=2$ if $X_0$ is a Hilbert space.

Under the same geometric restriction on $X_0$, a characterization of stochastic maximal $L^p(0,T,w_\kappa;X_0)$-regularity in terms of an upper square function estimate can be obtained from the recent work \cite[Rem.\ 6.2, Th.\ 6.3, Th.\ 6.4]{LR26SMR}, applied with $X=X_{1/2}$.

\section{Main results}\label{sec:LDP abstract}

The main goal of this paper is to establish an LDP and a ULDP for families of  solutions $(Y^\eps)_{\eps>0}$ to \eqref{eq:SEE}. 
In the rest of the paper $X_0$ and $X_1$ are UMD Banach spaces of type $2$, with $X_1$ densely and continuously embedded in $X_0$.  

\subsection{Assumptions}

The following assumption on the coefficients in \eqref{eq:SEE} can be found in \cite[\S 4.1, (HA)]{AV22nonlinear1} and \cite{AVoberwolfach}.  

\begin{assumption}\label{ass:nonlinear}
$p\in(2,\infty)$, $\kappa\in [0,\tfrac{p}{2}-1)$, $\alpha\in [0,1-\frac{1+\kappa}{p})$, and  $\tilde\alpha\in[0,\frac12-\frac{1+\kappa}{p})$.  $\Opk$ is an open subset of $\Xtr$ and $x\in\Opk$.  

$A\col \R_+\times \Opk\to \calL(X_1,X_0)$ and $B\col \R_+\times \Opk\to \calL(X_1, \guxB)$ are strongly measurable,  
and for all $T>0$ and $ n\geq 0$, there exists $C_{n,T}>0$ such that for all $t\in[0,T]$ and $x,y\in \Opk$ with $\|x\|_{\Xtr},\|y\|_{\Xtr}\leq n$:
\begin{align}
&\begin{cases}
 &\|A(t,x)\|_{\calL(X_1,X_0)}\leq C_{n,T}, \\  
 &\|B(t,x)\|_{\calL(X_1,\guxB)}\leq C_{n,T}, \\ 
 \end{cases}\label{eq: growth bnd AB}\\
 &\begin{cases}
& \|A(t,x)-A(t,y)\|_{\calL(X_1,X_0)}\leq C_{n,T}\|x-y\|_{\Xtr}, \\  
&\|B(t,x)-B(t,y)\|_{\calL(X_1,\guxB)}\leq C_{n,T}\|x-y\|_{\Xtr}.
\end{cases}\label{eq: loc lip cond AB} 
\end{align}  
 
\[
F\col \R_+\times (X_1\cap\Opk)\to X_\alpha, \qquad G\col \R_+\times (X_1\cap\Opk)\to \guxG
\]
are Borel measurable maps that satisfy the following conditions: there exists an $m\in\N$ such that for all $n\geq 0$ and $T>0$ there exists $L_{n,T}>0$ such that for all $u,v\in X_1\cap\Opk$ with $\|u\|_{X_{1-\frac{1+\kappa}{p},p}},\|v\|_{X_{1-\frac{1+\kappa}{p},p}}\leq n$ and for all $t\in[0,T]$:   
\begin{align}
  &    \begin{cases}
      &\|F(t,u)\|_{X_{\alpha}} \leq  L_{n,T} \sum_{j=1}^m(1+\|u\|_{X_{\varphi_j,1}}^{\rho_j}\|u\|_{X_{\beta_j,1}}), \\
     &\|G(t,u)\|_{\guxG} \leq  L_{n,T}\sum_{j=1}^m(1+\|u\|_{X_{\tilde{\varphi}_j,1}}^{\tilde{\rho}_j}\|u\|_{X_{\tilde\beta_j,1}}),
      \end{cases}\label{eq: growth bnd FG}\\
&\begin{cases}
      &\|F(t,u)-F(t,v)\|_{X_{\alpha}} \leq L_{n,T} \sum_{j=1}^m(1+\|u\|_{X_{\varphi_j,1}}^{\rho_j}+\|v\|_{X_{\varphi_j,1}}^{\rho_j})\|u-v\|_{X_{\beta_j,1}}, \\
      &\|G(t,u)-G(t,v)\|_{\guxG} \leq L_{n,T} \sum_{j=1}^m(1+\|u\|_{X_{\tilde{\varphi}_j,1}}^{\tilde{\rho}_j}+\|v\|_{X_{\tilde{\varphi}_j,1}}^{\tilde{\rho}_j})\|u-v\|_{X_{\tilde{\beta}_j,1}},
      \end{cases}\label{eq: loc lip cond FG}
\end{align} 
where $\varphi_j,\tilde{\varphi}_j\in(1-\frac{1+\kappa}{p},1)$, $\beta_j\in(1-\frac{1+\kappa}{p},\varphi_j]$, $\tilde{\beta}_j\in (1-\frac{1+\kappa}{p},\tilde \varphi_j]$, and $\rho_j,\tilde{\rho}_j\in(0,\infty)$ satisfy  for $j=1,\ldots,m$:
\begin{align}
&  1-\frac{1+\kappa}{p}\geq \frac{\beta_j+\rho_j\varphi_j-\alpha-1}{\rho_j},\label{eq: subcriticalF}\\
&  1-\frac{1+\kappa}{p}\geq \frac{\tilde{\beta}_j+\tilde{\rho}_j\tilde{\varphi}_j -\tilde \alpha-1}{\tilde{\rho}_j}.\label{eq: subcriticalG} 
\end{align} 

Finally, we assume that 
\begin{align*}
&f\in L^p_\loc([0,\infty),\wk;X_0)+L^{p_\alpha}_\loc([0,\infty),\wk;X_\alpha),\\ &g\in L^p_\loc([0,\infty),\wk;\guxB)+L^{p_{\tilde\alpha}}_\loc([0,\infty),\wk;\guxG),
\end{align*}
where 
\[
\pf\ceqq \frac{p(1+\kappa)}{1+\kappa+p\alpha},\qquad 
\ptf\ceqq \frac{p(1+\kappa)}{1+\kappa+p\tilde\alpha}. 
\]
\end{assumption}

\begin{remark}\label{rem:growth bnd equiv}
Since $X_{\varphi_j,1}\into X_{\beta_j,1}$, the growth bound for $F$ in \eqref{eq: growth bnd FG} can equivalently (up to a new constant) be written as  $\|F(t,u)\|_{X_\alpha}\leq L_{n,T}(1+\sum_{j=1}^m (1+\|u\|_{X_{\varphi_j,1}}^{\rho_j})\|u\|_{X_{\beta_j,1}})$ as in \cite{AV22nonlinear1,AV22nonlinear2}.  
The same observation applies to $G$. 

Furthermore, in \eqref{eq: growth bnd FG} and \eqref{eq: loc lip cond FG} one could use the complex interpolation norms instead. Indeed, since  $X_{\eta,1}\into X_{\eta}$ for $\eta=\varphi_j,\beta_j,\tilde\varphi_j,\tilde\beta_j$, the estimates with complex interpolation norms already imply those in \eqref{eq: growth bnd FG} and \eqref{eq: loc lip cond FG}. 
\end{remark}

We now define solutions to the nonlinear equations \eqref{eq:SEE}, \eqref{eq:SEE skeleton}, and \eqref{eq:SEE controlled}. Recall that strong solutions were defined in Definition \ref{def: strong sol}. 

\begin{definition}[Strong $E_{p,\kappa}$-solution]\label{def: Epkappa sol}
Let Assumption \ref{ass:nonlinear} hold. Let $T\in(0,\infty)$. 

\begin{itemize}
\item Let $\eps>0$. A process $u\col [0,T]\times \Om\to X_0$ is called a strong $E_{p,\kappa}$-solution to \eqref{eq:SEE}  on $[0,T]$ if $u\in E_{p,\kappa}(0,T)$ a.s., $u$ is a.s.\ $\Opk$-valued, and $u$ is a strong solution to \eqref{eq:SEE}.

\item If $\eps\geq 0$ and $\Psi^\eps\col[0,T]\times\Om\to U$ is progressively measurable and a.s.\ $L^2(0,T;U)$-valued, then we call a process $u\col [0,T]\times \Om\to X_0$  a strong $E_{p,\kappa}$-solution to \eqref{eq:SEE controlled} on $[0,T]$ if $u\in E_{p,\kappa}(0,T)$ a.s., $u$ is a.s.\ $\Opk$-valued, and $u$ is a strong solution to  \eqref{eq:SEE controlled}.  

\item Let $\psi\in L^2(0,T;U)$. A function $u\col [0,T]\to X_0$ is called a strong $E_{p,\kappa}$-solution to \eqref{eq:SEE skeleton} on $[0,T]$ if $u\in E_{p,\kappa}(0,T)$, $u$ is $\Opk$-valued, and $u$ is a strong solution to \eqref{eq:SEE skeleton}.  
\end{itemize}
\end{definition}

Besides the growth and local Lipschitz conditions above for $(A,B,F,G)$, we make the following abstract assumptions to formulate our main result. 

\begin{assumption}[Well-posedness of the SPDE]\label{ass:glob SPDE} 
Assumption \ref{ass:nonlinear} holds. 
There exists an $\eps_0>0$ such that for every $U$-cylindrical Brownian motion $W$ on a filtered probability space $(\Om,\mathcal{F},(\mathcal{F}_t),\P)$ and for every $\eps\in (0,\eps_0)$ and $T\in(0,\infty)$, \eqref{eq:SEE} has a unique strong $E_{p,\kappa}$-solution $Y^\eps$ on $[0,T]$.   
\end{assumption}

\begin{assumption}[Well-posedness of the skeleton equation]\label{ass:glob skel} 
Assumption \ref{ass:nonlinear} holds. 
For every ${T}\in(0,\infty)$ and $\psi\in L^2(0,{T};U)$, there exists a unique strong $E_{p,\kappa}$-solution $u^{\psi}$  
      to \eqref{eq:SEE skeleton} on $[0,T]$.  
\end{assumption}

In Section \ref{sec:applicationtools}, we provide two useful alternatives to Assumption \ref{ass:glob skel} when well-posedness of the skeleton equation is a priori unknown: see Proposition \ref{prop:onlyaprioricrit}. 
Thanks to the local well-posedness results and blow-up criteria proved in \cite{TV26NonlSkel}, under very mild conditions, it suffices to prove an a priori estimate. Moreover, this estimate is only needed away from the initial time, which
can be useful when one has instantaneous regularization.

We do not assume separate conditions for the controlled SPDE \eqref{eq:SEE controlled}. In Lemma \ref{lem:wpn Xeps}, we will prove existence and uniqueness of a strong $E_{p,\kappa}$-solution to \eqref{eq:SEE controlled} for any $\eps\in(0,\eps_0)$ and for any predictable process $\Psi^\eps\col [0,T]\times\Omega\to U$ satisfying $\|\Psi^\eps\|_{L^2(0,T;U)}\leq K$ a.s. for some $K\in(0,\infty)$.

Next, we introduce two maximal regularity assumptions. For the relevant definitions and properties, we refer to Subsection \ref{sub:MR SMR}. The following assumption will be used  when we analyze the stochastic control problem \eqref{eq:SEE controlled}.  

\begin{assumption}[Maximal regularity]\label{ass:Av maxreg2}
Assumption \ref{ass:nonlinear} holds. 
For all $T\in(0,\infty)$ and $v\in \Opk$, $A(\cdot,v)$ has maximal $L^p(0,T,\wk;X_0)$-regularity.  
\end{assumption} 

Finally, a reference operator $A_0$ will be used in the analysis of the skeleton equation and stochastic control problem. This operator need not be directly related to the coefficients $(A,B,F,G)$, apart from the fact that it is defined between $X_1$ and $X_0$.  

\begin{assumption}[Reference operator]\label{ass:refoperator SMR}
There exists an operator $A_0\in \calL(X_1,X_0)$  such that for all $T\in(0,\infty)$, $A_0$ has stochastic maximal $L^p(0,T,\wk;X_0)$-regularity. 
\end{assumption}

\subsection{Main LDP result}

Here, we state our main large deviations result. We use the following definition of the LDP.

\begin{definition}\label{def: LDP}
Let $\mathcal{S}$ be a Hausdorff topological space, let $(\Om,\F,\P)$ be a probability space and let $(Y^\eps)_{\eps\in(0,\eps_0)}$ be a collection of $\mathcal{S}$-valued random variables on $(\Om,\F,\P)$, for some $\eps_0>0$. Let $I\colon \mathcal{S}\to[0,\infty]$ be a function. Then $(Y^{\eps})_{\eps\in(0,\eps_0)}$  satisfies the \emph{large deviation principle (LDP) on $\mathcal{S}$} as $\eps\downarrow 0$, with \emph{good rate function} $I\colon \mathcal{S}\to[0,\infty]$, if
\begin{enumerate}[label=\emph{(\roman*)},ref=\textup{(\roman*)}]
    \item $I$ has compact sublevel sets,
    \item for all open $E\subset \mathcal{S}$: $\liminf_{\eps\downarrow0}\eps\log \P(Y^{\eps}\in E)\geq -\inf_{z\in E}I(z)$,
    \item for all closed $E\subset \mathcal{S}$: $\limsup_{\eps\downarrow0}\eps\log \P(Y^{\eps}\in E)\leq -\inf_{z\in E}I(z)$.
\end{enumerate} 
\end{definition} 
Conditions (ii) and (iii) together are equivalent to requiring that the bounds \eqref{eq:LDPbounds} in the Introduction hold for every Borel set $E\subset \mathcal S$.

The following is our main theorem. It provides the small-noise LDP for \eqref{eq:SEE}. Note that Assumption \ref{ass:glob SPDE} only ensures the existence and uniqueness of strong $E_{p,\kappa}$-solutions $Y^\eps$. However, in Lemma \ref{lem:reg}, we will show that these solutions in fact belong to the smaller space $\mathcal{S}_{p,\kappa}(0,T)$. We establish the LDP in this stronger topology.   Moreover, in subcritical settings, smoother initial data may allow us to establish the LDP in a topology that controls higher spatial regularity (see Example \ref{ex:AC holder}).  
\begin{theorem}[LDP in the maximal regularity topology]\label{th:LDP abstract} 
Let the structural Assumption  \ref{ass:nonlinear} for the coefficients hold. Let the global well-posedness conditions in Assumptions \ref{ass:glob SPDE} and \ref{ass:glob skel} be satisfied. 
Suppose that the deterministic maximal regularity of Assumption \ref{ass:Av maxreg2} holds, and that there exists a reference operator as in Assumption \ref{ass:refoperator SMR}. Let $T\in(0,\infty)$. 

For $\eps\in(0,\eps_0)$ and $\psi\in L^2(0,T;U)$, let $Y^\eps$ be the unique strong $E_{p,\kappa}$-solution to \eqref{eq:SEE} on $[0,T]$, and let $u^\psi$ be the unique strong $E_{p,\kappa}$-solution to \eqref{eq:SEE skeleton} on $[0,T]$, provided by Assumptions \ref{ass:glob SPDE} and \ref{ass:glob skel}.  
Define $\mathcal{S}_{p,\kappa}(0,T)$ by \eqref{eq: def S 0T}. 

Then, for all $\eps\in(0,\eps_0)$ and $\psi\in L^2(0,T;U)$,  $Y^\eps\in \mathcal{S}_{p,\kappa}(0,T)$ a.s.\ and $u^\psi\in \mathcal{S}_{p,\kappa}(0,T)$. Furthermore, the family  $(Y^\eps)_{\eps\in(0,\eps_0)}$ satisfies the LDP on $\mathcal{S}_{p,\kappa}(0,T)$ as $\eps\downarrow 0$, with good rate function $I\col \mathcal{S}_{p,\kappa}(0,T)\to[0,\infty]$ given by 
\begin{equation*} 
I(z)=\frac{1}{2}\inf\Big\{\textstyle{\int_0^T}\|\psi(s)\|_U^2\dd s : \psi\in L^2(0,T;U), \, z=u^{\psi}\Big\}, \quad \text{where } \inf\varnothing\coloneqq \infty.
\end{equation*} 
\end{theorem} 

In general, when applying Theorem \ref{th:LDP abstract}, the main work lies in verifying the global well-posedness assumptions for the SPDE and the skeleton equation (Assumptions \ref{ass:glob SPDE} and \ref{ass:glob skel}, respectively). We note that these two assumptions are independent, even for SDEs with locally Lipschitz coefficients. 
To verify global well-posedness of the SPDE and skeleton equations, one may use results established in previous works by Agresti and the authors of this paper. Let us give some references for convenience. 

To verify Assumption \ref{ass:glob SPDE}, one can use the well-posedness theory for SPDEs in critical spaces developed by Agresti and the second author. When $\alpha=\tilde\alpha=0$ in Assumption \ref{ass:nonlinear}, local well-posedness results and blow-up criteria for semilinear and quasilinear equations are given in \cite{AV22nonlinear1,AV22nonlinear2}. For semilinear equations, improved blow-up criteria are given in \cite{AVsurvey}. For general $\alpha,\tilde\alpha$ as in Assumption \ref{ass:nonlinear}, results for both semilinear and quasilinear equations are given in \cite{AVoberwolfach}. Examples of globally well-posed SPDEs in $L^p(L^q)$ settings can be found in \cite{AV22nonlinear2,AVsurvey,AVoberwolfach}.

To verify Assumption \ref{ass:glob skel}, one can use our earlier work \cite{TV26NonlSkel} on skeleton equations. In Section \ref{sec:applicationtools}, we  specialize results on local well-posedness, blow-up criteria, and regularization   from that paper to the present setting. Proposition \ref{prop:onlyaprioricrit} uses the blow-up criteria from \cite[Th.\ 4.8, Th.\ 4.9]{TV26NonlSkel} to give sufficient conditions for Assumption \ref{ass:glob skel}. Using this proposition, one can reduce to  proving only an a priori estimate.  

\subsection{Main ULDP results}
 
In this section, we state ULDPs that hold uniformly over initial data in subsets $D$ of $\Opk$. In future applications, we will typically take $D$ to be an arbitrary $\Xtr$-bounded subset of $\Opk$. The following notion of ULDP will be used.

\begin{definition}[Freidlin--Wentzell ULDP]\label{def:uldp}
Let $(\mathcal{S},d)$ be a metric space.  
Let $(\Omega, \mathcal{F}, \mathbb{P})$ be a probability space.  Let $\eps_0\in(0,\infty)$,  let ${S}_0$ be any set, and let $\{Y^\eps_x: \eps\in(0,\eps_0),x\in {S}_0\}$ be a family of $\mathcal{S}$-valued random variables. Let $\{I_x : x \in {S}_0\}$ be a collection of lower semicontinuous maps $I_x : \mathcal{S} \to [0,\infty]$.  
Then, the family $\{Y^\eps_x: \eps\in(0,\eps_0),x\in {S}_0\}$ satisfies a \emph{Freidlin--Wentzell uniform large deviation principle (Freidlin--Wentzell ULDP) with respect to   rate functions $I_x$ uniformly over $D\subset S_0$}  if:
\begin{itemize}
\item for any $s_0 > 0$ and $\delta > 0$,
\[
\liminf_{\eps \downarrow 0} \inf_{x \in D} \inf_{z \in \Phi_x(s_0)} \big(\eps\log \mathbb{P}(d(Y^\eps_x, z) < \delta) + I_x(z)\big) \geq 0,
\]
\item for any  $s_0 > 0$  and $\delta > 0$,
\[
\limsup_{\eps \downarrow 0} \sup_{x \in D} \sup_{s \in [0,s_0]} \big(\eps \log \mathbb{P}(\mathrm{dist}_d(Y^\eps_x, \Phi_x(s)) \geq \delta) + s\big) \leq 0,
\]
\end{itemize}
where $\Phi_x(s)\ceqq \{z\in \mathcal{S} : I_x(z) \leq s\}$. If $I_x$ has compact sublevel sets $\Phi_x(s)$, then $I_x$ is called a good rate function.

For a collection $\mathscr D$ of   subsets of $S_0$, the family satisfies the Freidlin--Wentzell ULDP uniformly over $\mathscr D$ if it does so uniformly over each $D\in\mathscr D$.
\end{definition} 

If the rate functions $I_x$ are good, then the Freidlin--Wentzell ULDP defined above implies the LDP for each $x\in D$, see \cite[Ch.\ 3 Th.\ 3.3]{freidlin12}. In particular, the ULDP of Theorem \ref{th:ULDP abstract} below also implies the LDP of Theorem \ref{th:LDP abstract} for any initial datum  $x\in D$. 

For our general ULDP result, we need to assume the following uniform a priori bound for skeleton solutions.
In Subsection \ref{ss:quantitative skeleton}, we show  under mild assumptions that weaker uniform a priori estimates on intervals of existence already yield both global well-posedness of the skeleton equation and the stated bound, see Propositions \ref{prop:quant trace II} and \ref{prop:quant trace positive II} and Remark \ref{rem:quant trace quasilinear II}.

\begin{assumption}[Uniform a priori estimate for the skeleton equation]\label{ass:skel unif} 
Assumption \ref{ass:nonlinear} holds and $D\subset\Opk$. 
For every ${T},K\in(0,\infty)$, there exists a constant $N_{D,T,K}$ such that for any $x\in D$ and  $\psi\in L^2(0,{T};U)$ with $\|\psi\|_{L^2(0,T;U)}\leq K$, there exists a unique strong $E_{p,\kappa}$-solution $u^\psi_x$  to \eqref{eq:SEE skeleton} on $[0,T]$, and 
\[
\|u^\psi_x\|_{E_{p,\kappa}(0,T)}\leq N_{D,T,K}.
\]
\end{assumption}

We also need the following assumption on uniform maximal regularity constants. 
As we will prove later, Assumption \ref{ass:Av maxreg2}  gives maximal regularity along each skeleton solution (see Lemma \ref{lem:Av maxreg}), with uniform maximal regularity constants over bounded sets of controls for fixed $x$ (see the proof of Corollary \ref{cor:uniformMRconstant}).
Here, we additionally require uniformity over $x\in D$.

\begin{assumption}[Uniform maximal regularity along skeleton solutions]
\label{ass:MR unif}
In the setting of Assumptions \ref{ass:Av maxreg2} and
\ref{ass:skel unif}, suppose that for all $T,K>0$,
\[
\Lambda_{D,T,K}\ceqq
\sup_{x\in D}\ \sup_{\|\psi\|_{L^2(0,T;U)}\leq K}
M_{p,\kappa,A(\cdot,u_x^\psi(\cdot))}(0,T)<\infty.
\]
\end{assumption}
 
By Assumption \ref{ass:skel unif}, the skeleton solutions are bounded in $E_{p,\kappa}(0,T)$ uniformly over $x\in D$ and bounded sets of controls. Hence, for Assumption \ref{ass:MR unif}, it suffices to have uniform maximal regularity constants for $A(\cdot,v(\cdot))$ over
bounded sets of $\Opk$-valued $v\in E_{p,\kappa}(0,T)$. 

If $A(t,u)v=A(t)v$, the bound in
Assumption \ref{ass:MR unif} follows immediately from
Assumption \ref{ass:Av maxreg2}. For quasilinear equations
we give two sufficient conditions in
Remarks \ref{rem:quant trace quasilinear II} and
\ref{rem:MR along skeletons}.

We can now state our main ULDP result. In future applications, this theorem will typically be applied for all $\Xtr$-norm bounded subsets $D$ of $\Opk$.

\begin{theorem}[Freidlin--Wentzell ULDP]\label{th:ULDP abstract}
Let $D\subset\Opk$. Suppose that Assumptions \ref{ass:Av maxreg2}, \ref{ass:refoperator SMR}, \ref{ass:skel unif}, and \ref{ass:MR unif} hold. Suppose that  there exists an $\eps_0>0$ such that Assumption \ref{ass:glob SPDE} holds with this $\eps_0$ for every $x\in D$. 

Then, for every $T\in(0,\infty)$, the family
$\{Y_x^{\eps}:x\in D,\ \eps\in(0,\eps_0)\}$ of solutions to \eqref{eq:SEE} on $[0,T]$ satisfies the
Freidlin--Wentzell ULDP in $\mathcal S_{p,\kappa}(0,T)$, equipped with
the metric $d$ from \eqref{eq:S metric}, uniformly over $D$.
For each $x\in D$, the good rate function $I_x\col \mathcal S_{p,\kappa}(0,T)\to[0,\infty]$ is given by
\[
 I_x(z)\ceqq \frac12
 \inf\Big\{\|\psi\|_{L^2(0,T;U)}^2:
       \psi\in L^2(0,T;U),\ u_x^{\psi}=z\Big\},
\] 
where $\inf\varnothing\ceqq \infty$ and $u_x^\psi$ is the strong $E_{p,\kappa}$-solution to \eqref{eq:SEE skeleton}.
\end{theorem}

In the subcritical case, under a compact embedding and slightly stronger local Lipschitz estimates on $A$ and $B$, the two Assumptions \ref{ass:skel unif} and \ref{ass:MR unif} on uniformity can be removed, provided that the skeleton equation is globally well-posed for each initial datum in the closure of $D$ in $X_0$.

\begin{theorem}[Freidlin--Wentzell ULDP in the subcritical case]
\label{th:ULDP compact subcritical}
Let Assumptions \ref{ass:nonlinear}, \ref{ass:Av maxreg2}
and \ref{ass:refoperator SMR} hold with $\Opk=\Xtr$.
Suppose that $X_1$ embeds compactly into $X_0$ and that
\eqref{eq: subcriticalF} and \eqref{eq: subcriticalG} hold
with strict inequalities. Suppose further that for some
$\eta\in[0,1-\frac{1+\kappa}{p})$, 
\begin{align}\label{eq:Xeta lip}\begin{split}
\|A(t,x)-A(t,y)\|_{\calL(X_1,X_0)}
&\leq C_{m,T}\|x-y\|_{X_\eta},\\
\|B(t,x)-B(t,y)\|_{\calL(X_1,\guxB)}
&\leq C_{m,T}\|x-y\|_{X_\eta}\end{split}
\end{align}
for all $m,T>0$,  $t\in[0,T],$ and $x,y\in\Xtr$ with
$\|x\|_{\Xtr},\|y\|_{\Xtr}\leq m$. 

Let $D\subset\Xtr$ be bounded.
If Assumption \ref{ass:glob skel} holds for every
$x\in\overline D^{X_0}$, then
Assumptions \ref{ass:skel unif} and \ref{ass:MR unif}
hold for $D$. 
If, in addition, Assumption \ref{ass:glob SPDE} holds with
the same $\eps_0>0$ for every $x\in D$, then the
Freidlin--Wentzell ULDP of Theorem \ref{th:ULDP abstract}
holds uniformly over $D$, with the same topology and
rate functions.  
\end{theorem}

The strengthened Lipschitz estimates are automatic in the semilinear case, i.e.\ when $A(t,y)=A(t)$ and $B(t,y)=B(t)$. We prove Theorem \ref{th:ULDP compact subcritical} in
Section \ref{sec:ULDP compact subcritical}.  
 
The role of the uniform a priori estimate in Theorem \ref{th:ULDP abstract} and of the compact embedding in Theorem \ref{th:ULDP compact subcritical} will be illustrated in Section \ref{sec:LDP no ULDP}. There, we show that even in the semilinear subcritical case, global well-posedness of the SPDE and the skeleton equations, together with an LDP for every initial datum, does not guarantee a ULDP over bounded sets of initial data.

\subsection{Method and organization of the proofs}
 
We will prove Theorem \ref{th:LDP abstract} by verifying the conditions of the weak convergence approach from \cite{budhidupuis01,BDM08}. This approach is based on the Laplace principle, which is  equivalent to the LDP, and on a variational representation   for the small-noise solutions $Y^\eps$. 
The rigorous formulation of the weak convergence approach will   be given in Proposition \ref{prop: weak convergence approach}.  
Solutions to the skeleton equation \eqref{eq:SEE skeleton}  and  to the stochastic control problem \eqref{eq:SEE controlled} both play an important role. 
In our setting, the main conditions of the weak convergence approach can be formulated in terms of these two equations as follows:
\begin{enumerate}
  \item The mapping $L^2(0,T;U)\to\mathcal{S}_{p,\kappa}(0,T) \col \psi\mapsto u^\psi$, which maps controls $\psi$ to their corresponding skeleton solution $u^\psi$, is weak-to-strong continuous on each bounded ball in $L^2(0,T;U)$.  
  \item For given stochastic controls $(\bphieps)$ with a common a.s.\ bound in $L^2(0,T;U)$,  the difference between the solution to the  stochastic control problem and the skeleton solution with the same control converges to zero in probability in $\mathcal{S}_{p,\kappa}(0,T)$.   
\end{enumerate} 
The first condition above will be verified in Section \ref{sec:skeleton}, and the second condition in Section \ref{sec:stoch control}. 
After that, the full proof of Theorem \ref{th:LDP abstract} will be given in Section \ref{sec:main result proof}.

The proof of the ULDP in Theorem \ref{th:ULDP abstract} relies on   sufficient criteria from  Salins's work \cite{Salins19equivalences}, and will be given in Section \ref{sec:ULDP}. Essentially, what  we need to prove is the  analog of (2) above with uniformity over initial data in $D$. We will do this by modifying the main result of Section \ref{sec:stoch control}. 
The ULDP in Theorem \ref{th:ULDP compact subcritical} will be derived as a consequence of Theorem \ref{th:ULDP abstract} and results from \cite{TV26NonlSkel}, and will be proved in Section \ref{sec:ULDP compact subcritical}. Finally, in Section \ref{sec:LDP no ULDP}, we give an example of an equation in our framework for which the LDP holds for every initial datum, but the ULDP fails on a bounded set of initial data.

\section{Weak-strong continuity for the skeleton equation}\label{sec:skeleton}

A main step in the proof of Theorem \ref{th:LDP abstract} is to show that weak convergence of the controls implies strong convergence of the corresponding skeleton solutions. Surprisingly, this continuity property holds in a very general setting. 
Under the structural and maximal regularity assumptions below, it follows as soon as the skeleton equation has a unique global solution for each
control (see Assumption \ref{ass:glob skel}). In Section \ref{sec:applicationtools}, we give useful conditions for verifying global well-posedness in concrete applications. 

As before, $X_0$ and $X_1$ are UMD Banach spaces, with $X_1$ densely and continuously embedded in $X_0$.   The type $2$ condition is not needed in this section. 

\begin{theorem}[Weak-strong continuity of the solution map for the skeleton equation]\label{th:cpt sublevel} 
Let Assumptions \ref{ass:nonlinear},   \ref{ass:glob skel}, and \ref{ass:Av maxreg2} be satisfied.  
Suppose there exists an $A_0\in \calL(X_{1},X_{0})$ such that $A_0$ has maximal $L^{p}(0,1;X_0)$-regularity.
Let $T\in(0,\infty)$. For all $\psi\in L^2(0,T;U)$, let $u^\psi$ denote the unique  strong $E_{p,\kappa}$-solution to the corresponding skeleton equation \eqref{eq:SEE skeleton} provided by Assumption \ref{ass:glob skel}. 
Then, $u^\psi \in \mathcal{S}_{p,\kappa}(0,T)$, and 
if $\psi^k\to \psi$ weakly in $L^2(0,T;U)$, we have 
$$
u^{\psi^k}\to u^\psi\quad \text{ strongly in }\, \mathcal{S}_{p,\kappa}(0,T),
$$   
where $\mathcal{S}_{p,\kappa}(0,T)$ is defined in \eqref{eq: def S 0T}. 
\end{theorem}

To prove the result, we will first show that $u^{\psi}\in \mathcal{S}_{p,\kappa}(0,T)$ in Subsection \ref{sub:skel prelims linear} through a maximal regularity result for a linear skeleton equation. After that we prove a weak-strong continuity result in a simple situation in Subsection \ref{ss:weakstronglin}. After two technical results in Subsection \ref{ss:technicalweakstrong},  we provide the proof of Theorem \ref{th:cpt sublevel} in Subsection \ref{ss:cptsubproof}. 

\subsection{Maximal regularity for a linear skeleton equation}\label{sub:skel prelims linear}
 
Here, we specialize the linear theory developed in \cite{TV26} to the skeleton equation. We state the main result in the current setting in Proposition \ref{prop:maxreg} below. The result plays a crucial role throughout the paper.

Whenever $p,\kappa,\alpha,$ and $\tilde\alpha$ are given, we define 
\[
\pf\ceqq \frac{p(1+\kappa)}{1+\kappa+p\alpha},\qquad 
\ptf\ceqq \frac{p(1+\kappa)}{1+\kappa+p\tilde\alpha}. 
\]
Moreover, from now on, we use the following notation:
\begin{align}\label{eq: def fsp gsp}
\begin{split}
 &\fsp(s,T)\ceqq L^p(s,T,\wk^s;X_0)+ L^{\pf}(s,T,\wk^s;X_\alpha),\\
     &\gsp(s,T)\ceqq L^p(s,T,\wk^s;\guxB) +L^{p_{\tilde\alpha}}(s,T,\wk^s;\guxG).
\end{split}
\end{align}
 
For the skeleton equation theory, we will often assume the following. We recall from  Remark \ref{rem:SMR implications} that since $A_0$   is time-independent, maximal  $L^{p}(0,1;X_0)$-regularity is equivalent to maximal $L^r(s,T,\wn^s;X_0)$-regularity for any $0\leq s<T<\infty$, $r\in(1,\infty)$, and $\nu\in[0,r-1)$.

\begin{assumption}[Reference operator for the skeleton equation]\label{ass:refoperator skeleton}
There exists an $A_0\in \calL(X_{1},X_{0})$ such that $A_0$ has maximal $L^{p}(0,1;X_0)$-regularity. 
\end{assumption}

For $A_0\in\calL(X_1,X_0)$ as in Assumption \ref{ass:refoperator skeleton}, we view $A_0$  as an unbounded operator on $X_0$ with domain $X_1$, noting that $\|x\|_{X_1}\eqsim \|x\|_{X_0}+\|A_0x\|_{X_0}$, where the nontrivial inequality follows from the maximal regularity estimate in Definition \ref{def: MR} applied with $u(t)=tx, f(t)=x+tA_0x, x\in X_1$. 

\begin{assumption}[Leading operator family $\mathcal{A}$]\label{ass:Atime-dep} 
Let $p\in(1,\infty)$, $\kappa\in[0,p-1)$, and $s\in[0,\infty)$.  
Suppose that  $\mathcal{A}\col\R_+\to \calL(X_1, X_0)$ is strongly measurable in the strong operator topology, and  
\[
C_T^{\mathcal A}\ceqq\sup_{t\in [0,T]} \|\mathcal{A}(t)\|_{\calL(X_1, X_0)}<\infty, \ \ \ T\in(0,\infty).
\] 
Suppose that $\mathcal{A}$ has maximal $L^p(s,T,\wk^s;X_0)$-regularity for all $T\in(s,\infty)$ (see Definition \ref{def: MR}). 
\end{assumption} 

The following result gives sufficient conditions for maximal regularity of the linear skeleton equation. It follows from \cite[Th.\ 3.11, Rem.\ 3.12, Cor.\ 3.25, Rem.\ 3.26]{TV26}.  
Here, we use the UMD property of $X_0$ and $X_1$ for the $H^{\theta,p}$-estimate. The uniqueness and the stated dependence of the constants $R_s$ and $R_{s,\theta}$ follow from \cite[Th.\ 2.11, Rem.\ 2.12]{TV26NonlSkel}, with $b(t)=C_T^{\mathcal B}\|\psi(t)\|_U$. 
We refer to \eqref{eq: def fsp gsp} for the definitions of $\fsp(s,T)$ and $\gsp(s,T)$, and to \eqref{eq: def S 0T} for the definition of $\mathcal{S}_{p,\kappa}(s,T)$.

\begin{proposition}[{Linear skeleton equation}]\label{prop:maxreg}

Let $p\in(2,\infty)$, $\kappa\in [0,p/2-1)$,  $\alpha\in [0,1-\frac{1+\kappa}{p})$,  $\tilde\alpha\in[0,\frac12-\frac{1+\kappa}{p})$, and  $0\leq s<T<\infty$. Let Assumptions \ref{ass:refoperator skeleton} and \ref{ass:Atime-dep} hold.   

Let $\mathcal{B}\col \R_+\to \calL(X_1, \guxB)$ be   strongly measurable in the strong operator topology and suppose that $C_T^{\mathcal B}\ceqq \sup_{t\in [0,T]} \|\mathcal{B}(t)\|_{\calL(X_1,\guxB)}<\infty$ for all $T\in(0,\infty)$.

Then, for any $x\in \Xtr$, $f\in \fsp(s,T)$, $g\in \gsp(s,T)$, and $\psi\in L^2(0,T;U)$,  there exists a unique strong solution $u\in L^p(s,T,\wk^s;X_1)$ to
\begin{equation*} 
\begin{cases}
& u' +\mathcal{A} u = f  + [\mathcal{B}u+g]\psi,\\
&u(s)=x 
\end{cases}
\end{equation*}
on $[s,T]$. 
Furthermore, $u\in\mathcal{S}_{p,\kappa}(s,T)$ with $\theta_*\ceqq (\frac12-\tilde\alpha)\wedge(1-\alpha)$, and  for all  $\theta\in[0,\theta_*]$:  
\begin{align}\label{eq:maxregest}  \begin{split}
& \|u\|_{E_{p,\kappa}(s,T)} 
\leq R_{s} \Big(\|x\|_{X_{1-\frac{1+\kappa}{p},p}} +  \|f\|_{\fsp(s,T)}+\|g\|_{\gsp(s,T)}\Big),  \\
 &\|u \|_{H^{\theta,p}(s,T,w_\kappa^s;X_{1-\theta})} 
 \leq R_{s, \theta} \Big(\|x\|_{X_{1-\frac{1+\kappa}{p},p}} +\|f\|_{\fsp(s,T)}+\|g\|_{\gsp(s,T)}\Big),
 \end{split}
\end{align} 
for  constants $R_{s}$ and $R_{s,\theta}$ independent of $x,f,$ and $g$.  
The constants $R_s$ and $R_{s,\theta}$ can be chosen nondecreasing in $T$ and $\|\psi\|_{L^2(0,T;U)}$.  
Moreover, for fixed $s$ and $T$, they can be chosen uniformly over families of $\mathcal A$ and $\mathcal B$ for which
$M_{p,\kappa,\mathcal A}(s,T)$, $C_T^{\mathcal A}$, and $C_T^{\mathcal B}$ are uniformly bounded. 
\end{proposition}

Using the reference operator $A_0$ from Assumption \ref{ass:refoperator skeleton} and using Proposition \ref{prop:maxreg}, we obtain the regularization
result used in the formulation of Theorem \ref{th:cpt sublevel}. Every strong $E_{p,\kappa}$-solution then automatically belongs to $\mathcal S_{p,\kappa}(0,T)$. The result follows from \cite[Rem.\ 4.3]{TV26NonlSkel} and the embeddings proved there, but we include a short proof for convenience. 

A key observation, used here and later on,  is that for $\Opk$-valued $u\in  E_{p,\kappa}(0,T)$, the nonlinearities $F(\cdot,u)$ and $G(\cdot,u)$ belong to the spaces of the inhomogeneities $f$ and $g$ in Proposition \ref{prop:maxreg}. Indeed, if \eqref{eq: growth bnd FG} and \eqref{eq: subcriticalF}--\eqref{eq: subcriticalG} hold, then the proof of \cite[Lem.\ 3.10]{TV26NonlSkel} gives (with $G$ therein corresponding to $G\psi$ here)  
\begin{align} \label{eq: reg FG}
F(\cdot,u)\in L^{\pf}(0,T,\wk;X_\alpha), \qquad G(\cdot,u)\in L^{\ptf}(0,T,\wk;\guxG),  
\end{align} 
and if $\|u\|_{C([0,T];\Xtr)}\leq n$, then by \cite[Lem.\ 3.10, (3.15), (3.16)]{TV26NonlSkel}, 
\begin{align} \label{eq: bnd FG} \begin{split}
\|F(\cdot,u)\|_{L^{\pf}(0,T,\wk;X_\alpha)}
&\leq \hat L_{n,T}\textstyle{\sum_{j=1}^m} \big(T^{\frac{1+\kappa}{\pf}}+ T^{\eps_j}\|u\|_{L^p(0,T,\wk;X_1)}^{\theta_{\varphi_j}\rho_j+ \theta_{\beta_j}}\big)\\
 \|G(\cdot,u) \|_{L^{\ptf}(0,T,\wk;\guxG)}
&\leq \hat L_{n,T}\textstyle{\sum_{j=1}^m}\big(T^{\frac{1+\kappa }{\ptf}}+ T^{\tilde \eps_j} \|u\|_{L^p(0,T,\wk;X_1)}^{\theta_{\tilde \varphi_j}\tilde \rho_j+ \theta_{\tilde\beta_j}}\big),  
\end{split}
\end{align} 
where $\varepsilon_j, \tilde \varepsilon_j\geq 0$, $\theta_z\ceqq 1-\frac{(1-z)p}{1+\kappa}$ for $z\in\{\beta_j,\varphi_j,\tilde\beta_j,\tilde\varphi_j\}$, and the constant  $\hat L_{n,T}$ may be chosen  nondecreasing in $n$ and $T$.

\begin{lemma}[{$E_{p,\kappa}\!\mathrel{\scriptstyle\to} \mathcal{S}_{p,\kappa}$ regularization for the nonlinear skeleton equation}]\label{lem:reg skel}
Let Assumptions \ref{ass:nonlinear} and \ref{ass:refoperator skeleton} hold. Let $T>0$ and $\psi\in L^2(0,T;U)$. Let $u^\psi$ be a strong
$E_{p,\kappa}$-solution to \eqref{eq:SEE skeleton} on $[0,T]$. 
Then, $u^\psi\in \mathcal{S}_{p,\kappa}(0,T)$.   
\end{lemma}
\begin{proof} 
Let $A_0$ be the reference operator from Assumption \ref{ass:refoperator skeleton}. 
Let $\bar{f}\ceqq (A_0-A(\cdot, u^\psi))u^\psi+ {F}(\cdot, u^\psi)+{f}$ and $\bar{g}\ceqq B(\cdot, u^\psi)u^\psi+G(\cdot, u^\psi)+g$. Since $u^\psi\in E_{p,\kappa}(0,T)$, and by Assumption \ref{ass:nonlinear} and \eqref{eq: reg FG}, we have $\bar{f} \in \fsp(0,T)$ and  $\bar{g}\in \gsp(0,T)$. 

Now, $u^\psi$ solves   the linear equation 
\[
\begin{cases}
u'+A_0u= \bar f + \bar g \psi, \\
u(0)=x.
\end{cases}
\]
By Proposition \ref{prop:maxreg}, noting that $A_0$ also satisfies Assumption \ref{ass:Atime-dep}, we obtain a strong solution $u\in \mathcal{S}_{p,\kappa}(0,T)$ to the equation above. 
By the uniqueness in  Proposition \ref{prop:maxreg}, we have $u=u^\psi$.  
\end{proof}

\subsection{Weak-strong continuity for a linear skeleton equation}\label{ss:weakstronglin}

In this subsection we prove a version of Theorem \ref{th:cpt sublevel} for a linear equation for the reference operator $A_0$. For the upcoming proofs, we define  
\begin{equation}\label{eq:MRpkappatheta}
\MR_{p,\kappa}^{\theta}(0,T)\ceqq L^p(0,T,\wk;X_1)\cap H^{\theta,p}(0,T,\wk;X_{1-\theta}),\qquad \theta\in(0,1), 
\end{equation}
and we recall that the space $\mathcal{S}_{p,\kappa}(0,T)$   defined in \eqref{eq: def S 0T}   is completely  metrized by $d$ defined in \eqref{eq:S metric}. 

Lemma \ref{lem:weakstrongMR} is formulated with a general $\alpha$ for later use, but for the lemma itself one could take $\alpha=0$, so that it gives convergence in   $\mathcal{S}_{p,\kappa}(0,T)$  defined with $\theta_*\ceqq (\frac12-\tilde\alpha)\wedge (1- \alpha)= \frac12-\tilde\alpha$.

\begin{lemma}\label{lem:weakstrongMR}
Let $p\in(2,\infty)$, $\kappa\in[0,p/2-1)$, $\alpha\in [0,1-\frac{1+\kappa}{p}), \tilde\alpha\in [0,\frac12-\frac{1+\kappa}{p})$, $\ptf\ceqq\frac{p(1+\kappa)}{1+\kappa+p\tilde\alpha}$, and $T\in(0,\infty)$. Let $A_0\in \calL(X_1,X_0)$ have maximal $L^p(0,1;X_0)$-regularity.   
Let 
$$
b\in L^p(0,T,\wk;\guxB)+L^{\ptf}(0,T,\wk;\guxG)=\gsp(0,T). 
$$  
Let $(\psi^k)\subset L^2(0,T;U)$ and suppose that $\psi^k\to 0$  weakly in $L^2(0,T;U)$. 

Then, for each $k\in\N$, there exists a unique strong solution $z^k\in E_{p,\kappa}(0,T)$ to 
\begin{equation}\label{eq:lemma z^k}
    \begin{cases}
  &(z^k)'+{A}_0 z^k={b}\psi^k,\\
  &z^k(0)=0 
\end{cases}
\end{equation}
on $[0,T]$. Moreover, $z^k\in\mathcal{S}_{p,\kappa}(0,T)$ 
and  we have   convergence $z^k\to 0$ in $\mathcal{S}_{p,\kappa}(0,T)$. 
\end{lemma} 

\begin{proof}
The claimed well-posedness and regularity hold by Proposition \ref{prop:maxreg}, which we may apply with $\alpha=0$ throughout this proof since $f=0$. It remains to prove the convergence. Suppose that $\psi^k\to 0$ weakly in $L^2(0,T;U)$. 
 
Since $\mathcal{S}_{p,\kappa}(0,T)$ is metrized by $d$ defined in \eqref{eq:S metric} and $\sum_{j\in\N}2^{-j}<\infty$, it suffices to prove that $z^k\to 0$ in $\MR_{p,\kappa}^{\theta_j}(0,T)$ (see \eqref{eq:MRpkappatheta}) for each $j\in\N$. 
In particular, putting $\theta_*\ceqq  \tfrac12-\tilde\alpha$,  it suffices to prove that $$z^k\to 0 \,\text{ in } \MR_{p,\kappa}^{\theta}(0,T) \quad\text{ for all }\theta\in (\tfrac{1+\kappa}{p},\theta_*).$$  

\textbf{Step 1} (Reduction to rank-one simple functions): 
Fix an arbitrary $\theta\in(\frac{1+\kappa}{p},\theta_*)$. 
First, we show that it suffices to prove the convergence above for $b\in \mathbb{L}_0$, where 
\[\mathbb{L}_0\ceqq\{\one_D\otimes u\otimes x_1: D\in \BB([0,T]), u\in U, x_1\in X_1\}\subset \gsp(0,T),  
\]
with $(\one_D\otimes u\otimes x_1)(t)v\ceqq\one_D(t)(u,v)_U x_1\in X_{1}$ for $t\in [0,T]$ and  $v\in U$. 
Note that $\mathrm{span}(\mathbb{L}_0)$ is dense in $\gsp(0,T)$, using consecutively density of Bochner-simple functions in $L^p(0,T,\wk;\guxB)$ and $L^{\ptf}(0,T,\wk;\guxG)$, density of finite-rank operators in $\guxB$ and $\guxG$,  and density of $X_1$ in $X_{\nicefrac12}$ and $X_{\nicefrac12+\tilde\alpha}$. 
Let $S$ be the analytic $C_0$-semigroup generated by $-A_0$. Since $A_0$ is time-independent, $z^k$  is   represented by the mild solution formula
$$z^k(t)=\int_0^t S(t-s){b}(s)\psi^k(s)\dd s,$$ 
see \cite[Th.\ G.3.2]{HNVWvolume3}. 
Define for $k\in\N$:
\[
I^k\col \gsp(0,T)\to \MR_{p,\kappa}^\theta(0,T),  
\; I^k(b) \ceqq \int_0^\cdot S(\cdot-s){b}(s)\psi^k(s)\dd s. 
\]
Each $I^k$ is linear and continuous due to Proposition \ref{prop:maxreg}:  putting $K \ceqq \sup_k\|\psi^k\|_{L^2(0,T;U)}$, we have
\begin{align}\label{eq:Ikb est}
\|I^k(b)\|_{\MR_{p,\kappa}^\theta(0,T)}
 \leq R_{\theta,T,K}\|b\|_{\gsp(0,T)}  
\end{align} 
for a constant $R_{\theta,T,K}$, 
where we used that the constants $R_{s,\theta}$ are nondecreasing in $\|\psi\|_{L^2(0,T;U)}$ (and $T$) in Proposition \ref{prop:maxreg}.  
Now, if we prove that $\lim_{k\to\infty}\|I^k(b)\|_{\MR_{p,\kappa}^\theta(0,T)}=0$ for all $b\in \mathbb{L}_0$, then the latter also holds true for all $b\in \mathrm{span}(\mathbb{L}_0)$, by the triangle inequality. 
Moreover, for $b\in \gsp(0,T)$, we find $(b_n)\subset \mathrm{span}(\mathbb{L}_0)$ with $b_n \to b$ in $\gsp(0,T)$ by density. Now the uniform estimate for $(I^k)$ above and a standard $2\eps$-argument transfer the result to $b$.

\textbf{Step 2} (Pointwise convergence in $X_1$): 
From now on, we let  $b=\one_D\otimes u\otimes x_1$, with $u\in U, x_1\in X_1$. Since $x_1\in X_1$ (instead of $X_{\nicefrac12}$) and $u\otimes x_1$ has finite rank, we have $b\in L^\infty(0,T;\gamma(U,X_1))$. Consequently, $b\psi^k\to 0$ weakly in $L^2(0,T;X_1)$. 
 
Note that $S$ restricts to a strongly continuous semigroup on $X_1$. By the mild solution formula, we have
  \begin{equation}\label{eq:zk mild}
      z^k(t)=\int_0^t S(t-s){b}(s)\psi^k(s)\dd s=\int_0^t \one_D(s)(u,\psi^k(s))_U S(t-s)x_1\dd s. 
  \end{equation} 
Moreover, the Cauchy--Schwarz  inequality gives 
\begin{equation}\label{eq:zk bdd}
  \sup_{k\in\N}\sup_{t\in [0,T]}\|z^k(t)\|_{X_1}\leq \sqrt{T} \sup_{t\in [0,T]}\|S(t)\|_{\calL(X_1)}  \|b\|_{L^\infty(0,T;\gamma(U,X_1))} K . 
\end{equation}

Define the scalar functions $g^k(s) \ceqq \one_D(s)(u, \psi^k(s))_U$. 
Because $\psi^k \to 0$ weakly in $L^2(0,T; U)$,  it follows that $g^k \to 0$ weakly in $L^2(0,T)$, noting that for any $\psi\in L^2(0,T)\cong (L^2(0,T))^*$: $\one_D(\cdot)u\psi(\cdot)\in L^2(0,T;U)\cong L^2(0,T;U)^* $. 
In particular,  $M\ceqq \sup_{k\in\N}\|g^k\|_{L^2(0,T)} <\infty$.

Next, we prove that $z^k(t)\to 0$ in $X_1$ for all fixed $t \in (0, T]$. 
By \eqref{eq:zk mild}, we can write 
$$z^k(t) = \int_0^t g^k(s)y(s)\dd s, $$
where $y(s) \ceqq S(t-s)x_1$. By the strong continuity of $S$
on $X_1$, the map $s \mapsto y(s)$ belongs to $C([0,t]; X_1)$, and thus also to $L^2(0,t; X_1)$. 

To prove the claimed pointwise convergence, we use another density argument. First assume that $y$ is of the form $\one_{D}\tilde x_1$ with $D\in\BB([0,t])$ and $\tilde x_1\in X_1$.   
Then, since $g^k\to 0$ weakly,
\begin{equation}\label{eq:yn conv}
\int_0^t g^k(s)y(s)\dd s=\tilde x_1(g^k,\one_{D})_{L^2(0,t)}\to 0.
\end{equation}
By linearity of the integral, the same convergence holds if $y$ is a step function.  
Next, note that for any $y\in L^2(0,t;X_1)$,
\[
\sup_{k\in\N}\Big\|\int_0^t g^k(s)y(s)\dd s \Big\|_{X_1}\leq M\|y\|_{L^2(0,t;X_1)}.
\]
Let $y\in L^2(0,t;X_1)$ be arbitrary. We can now pick a sequence $(y_n)$ of step functions such that $y_n\to y$ in $L^2(0,t;X_1)$ and apply the uniform bound above to $y-y_n$. Together with \eqref{eq:yn conv} applied to $y_n$ and a 2$\eps$-argument, we conclude that $z^k(t)\to 0$ in $X_1$.  

\textbf{Step 3} (Convergence in $\MR_{p,\kappa}^{\theta}(0,T)$): 
First, we will prove convergence in $L^p(0,T,\wk;X_1)$. 
By \eqref{eq:zk bdd}, $(z^k)$ is uniformly bounded in $C([0,T]; X_1)$. Combined with the pointwise convergence $z^k\to 0$ in $X_1$ from Step 2 and the Dominated Convergence Theorem, we obtain   $z^k \to 0$ in $L^p(0,T,\wk;X_1)$.  
 
It remains to prove that $z^k\to 0$ in $H^{\theta,p}(0,T,\wk;X_{1-\theta})$. 
For this, first observe that the interpolation estimate following from the isomorphism \eqref{eq:reiteration H} gives for all  $\theta\in(\frac{1+\kappa}{p},\theta_*)$:
\begin{equation*} 
  \|z^k\|_{H^{\theta,p}(0,T,\wk;X_{1-\theta})}\lesssim \|z^k\|_{H^{\theta_*,p}(0,T,\wk;X_{1-\theta_*})}^{\frac{\theta}{\theta_*}}\|z^k\|_{L^p(0,T,\wk;X_1)}^{1-\frac{\theta}{\theta_*}}
\end{equation*}
with ${\theta}/{\theta_*}\in(0,1)$. 
Moreover, the bound \eqref{eq:Ikb est} also applies with $\theta=\theta_*$ (by Proposition \ref{prop:maxreg}), hence
$$
  \sup_{k\in\N}\|z^k\|_{H^{\theta_*,p}(0,T,\wk;X_{1-\theta_*})}<\infty. 
$$
Combining these two facts with the convergence $z^k\to 0$ in $L^p(0,T,\wk;X_1)$, we conclude that $z^k\to 0$ in $H^{\theta,p}(0,T,\wk;X_{1-\theta})$, completing the proof.  
\end{proof} 

\subsection{Two technical lemmas}\label{ss:technicalweakstrong}

The next result is proved by a standard perturbation argument.  

\begin{lemma}\label{lem:Av maxreg}
   Assumption \ref{ass:Av maxreg2} implies that for all $T\in(0,\infty)$ and $v\in C([0,T];X_{1-\frac{1+\kappa}{p},p})$ with $v(t)\in\Opk$ for all $t\in[0,T]$, $A(\cdot,v(\cdot))$ has maximal $L^p(0,T,\wk;X_0)$-regularity.   
\end{lemma}

\begin{proof} 
Let $v\in C([0,T];\Xtr)$ with $v(t)\in\Opk$ for all $t\in[0,T]$. Define $n\ceqq\|v\|_{C([0,T];\Xtr)}$. First, we observe that 
\begin{equation}\label{eq:M}
M\ceqq\sup_{y\in v([0,T])}M_{p,\kappa,A(\cdot,y)}(0,T)<\infty.
\end{equation}
Indeed, writing 
$M_y\ceqq M_{p,\kappa,A(\cdot,y)}(0,T)$ for $y\in v([0,T])$, the local Lipschitz estimate \eqref{eq: loc lip cond AB} and absorption in the maximal regularity estimate for $A(\cdot,y)$ give $M_z\leq 2M_y$ whenever $C_{n,T}M_y\|z-y\|_{\Xtr}\leq\tfrac12$, and by compactness of $v([0,T])$, we find that $M= \sup_{y\in v([0,T])}M_y<\infty$.

Next, we   apply the method of continuity (see \cite[Lem.\ 16.2.2]{HNVWvolume3}). 
For $\lambda\in[0,1]$ and $u\in L^p(0,T,\wk;X_1)\cap W^{1,p}(0,T,\wk;X_0)$ with $u(0)=0$, define $L_\lambda u\in L^p(0,T,\wk;X_0)$ by 
\[
  (L_\lambda u)(r)\ceqq u'(r)+A(r,v(\lambda r))u(r).
\]
Then, each $L_\lambda$ is a bounded operator between the spaces written above, and by \eqref{eq: loc lip cond AB} and uniform
continuity of $v$, $\lambda\mapsto L_\lambda$ is continuous in the operator norm.
Moreover, $L_0$ is invertible by Assumption \ref{ass:Av maxreg2}. Below we will prove a uniform lower bound for $L_\lambda$.

By uniform continuity, we may choose $\delta=\delta_v>0$ such that $
  MC_{n,T}\|v(s)-v(r)\|_{\Xtr}\leq\tfrac12$ for all $s,r\in[0,T]$ with $|s-r|\leq\delta$. 
Fix $t\in(0,T]$, $\lambda\in[0,1]$, and $u\in L^p(0,t,\wk;X_1)\cap W^{1,p}(0,t,\wk;X_0)$ with $u(0)=0$. Let $a\ceqq(t-\delta)\vee 0$ and $y\ceqq v(\lambda t)$. For $r\in(a,t)$, we have $|\lambda t-\lambda r|\leq\delta$, so by \eqref{eq: loc lip cond AB} and the choice of $\delta$,
\[
  M\|A(r,y)-A(r,v(\lambda r))\|_{\calL(X_1,X_0)}\leq\tfrac12.
\]
For $r\in(0,a)$, we have $\|A(r,y)-A(r,v(\lambda r))\|_{\calL(X_1,X_0)}\leq 2C_{n,T}$ by \eqref{eq: growth bnd AB}. Since
$u'+A(\cdot,y)u=L_\lambda u+ (A(\cdot,y)-A(\cdot,v(\lambda\cdot)) )u$, 
maximal regularity of $A(\cdot,y)$, \eqref{eq: growth bnd AB} and \eqref{eq:M} now give for all $t\in(0,T]$:
\begin{align*}
  &\max\{\|u\|_{L^p(0,t,\wk;X_1)},\|u\|_{W^{1,p}(0,t,\wk;X_0)}\}\\
  &\qquad\leq M\|L_\lambda u\|_{L^p(0,t,\wk;X_0)}+2C_{n,T}M\|u\|_{L^p(0,a,\wk;X_1)}+\tfrac12\|u\|_{L^p(0,t,\wk;X_1)}.
\end{align*}
We absorb the last term into the left-hand side. If $a>0$, we apply the resulting estimate with $t$ replaced by $a$ to bound $\|u\|_{L^p(0,a,\wk;X_1)}$. If $a=0$, this term vanishes. Repeating the argument, we reach $a=0$ after at most $\lceil T/\delta\rceil$ steps, and we obtain an estimate
\[
  \max\{\|u\|_{L^p(0,t,\wk;X_1)},\|u\|_{W^{1,p}(0,t,\wk;X_0)}\}
  \leq C_{v,T}\|L_\lambda u\|_{L^p(0,t,\wk;X_0)} 
\]
with constant $C_{v,T}\ceqq \sum_{j=1}^{\lceil T/\delta\rceil}(2M)^j(2C_{n,T})^{j-1}$ independent of $t$ and $\lambda$.

Taking $t=T$, we obtain an a priori estimate uniform in $\lambda\in[0,1]$. Since $L_0$ is invertible and $\lambda\mapsto L_\lambda$ is continuous in the operator norm, the method of continuity gives that $L_1$ is invertible. Therefore, for each $f\in L^p(0,T,\wk;X_0)$, the equation $
  u'+A(\cdot,v(\cdot))u=f,$ $u(0)=0$ 
has a unique solution $u\in L^p(0,T,\wk;X_1)\cap W^{1,p}(0,T,\wk;X_0)$. The estimate above with $\lambda=1$ gives the required maximal regularity estimate on each $(0,t)$, completing the proof.
\end{proof}

\begin{remark}\label{rem:MR lem family}
The proof of Lemma \ref{lem:Av maxreg} gives a uniform maximal
regularity estimate for any family of paths $v$ for which $n$, $M$ in
\eqref{eq:M}, and $\delta>0$ can be chosen uniformly.
For the choice of $\delta$, it suffices that $
 M\|A(t,v(s))-A(t,v(r))\|_{\calL(X_1,X_0)}\leq\tfrac12$ 
whenever $t,r,s\in[0,T]$ and $|s-r|\leq\delta$. 
\end{remark}

The last ingredient for the proof of Theorem \ref{th:cpt sublevel} is the following Lipschitz estimate for $F$ and $G$ with a $\sigma$-flexibility. This estimate will be used to close Gr\"onwall-type estimates in the proof of Theorem \ref{th:cpt sublevel}. Recall that $E_{p,\kappa}(0,T)$ was defined in \eqref{eq: def E}.

\begin{lemma}\label{lem:Gronwall est F}
Let $T\in(0,\infty)$. Let $F$ and $G$ and $(p,\kappa,\alpha,\tilde\alpha)$ be as in Assumption
\ref{ass:nonlinear}. Define
$\pf\ceqq\frac{p(1+\kappa)}{1+\kappa+p\alpha}
\in(1+\kappa,p]$ and $\ptf\ceqq\frac{p(1+\kappa)}{1+\kappa+p\tilde\alpha}
\in(2(1+\kappa),p]$. 

For all $\sigma>0$, there exists a constant $C_\sigma$ such that for all $t\in(0,T]$,  $N>0$, and $\Opk$-valued $u,v\in E_{p,\kappa}(0,T)$ with  $\|u\|_{E_{p,\kappa}(0,t)}, \|v\|_{E_{p,\kappa}(0,t)}\leq N$, we have
\begin{align*}
\|F(\cdot, u)-F(\cdot, v)&\|_{L^{\pf}(0,t,\wk;X_\alpha)}^p+\|G(\cdot, u)-G(\cdot, v)\|_{L^{\ptf}(0,t,\wk;\guxG)}^p\\
&\qquad\lesssim_{N,T}
\sigma\|u-v\|_{E_{p,\kappa}(0,t)}^p
+C_\sigma\int_0^t h(s)
\|u-v\|_{E_{p,\kappa}(0,s)}^p\dd s,
\end{align*}
where $h(s)\ceqq s^\kappa
(1+\|u(s)\|_{X_1}^p+\|v(s)\|_{X_1}^p)$ satisfies $h\in L^1(0,T)$. 
\end{lemma}

\begin{proof}
We prove the estimate for $F$. For $G$, the estimate
can be proved in full analogy due to the symmetry in
the local Lipschitz assumptions for $F$ and $G$. Furthermore, it suffices to prove the result for $m=1$, in which case we simply write $\beta_1=\beta$, $\varphi_1=\varphi$, $\rho_1=\rho$. 

By reiteration, we can identify the interpolation spaces
$X_{\beta,1}=(\Xtr,X_1)_{\theta,1}$ and $X_{\varphi,1}=(\Xtr,X_1)_{\eta,1}$, 
with $
\theta\ceqq
1-\frac{(1-\beta)p}{1+\kappa}\in(0,1)$ and $\eta\ceqq
1-\frac{(1-\varphi)p}{1+\kappa}\in(0,1)$, and hence  
\[
\|\cdot\|_{X_{\beta,1}}\lesssim\|\cdot\|_{\Xtr}^{1-\theta}\|\cdot\|_{X_1}^{\theta},
\qquad
\|\cdot\|_{X_{\varphi,1}}\lesssim\|\cdot\|_{\Xtr}^{1-\eta}\|\cdot\|_{X_1}^{\eta}.
\]

By Assumption \ref{ass:nonlinear},
the interpolation estimates above, and H\"older's inequality (with measure $s^\kappa\dd s$ and exponents
$\frac{p}{\theta\pf}$ and
$\frac{p}{p-\theta\pf}$), we find
\begin{align*}
&\|F(\cdot, u)-F(\cdot, v)\|_{L^{\pf}(0,t,\wk;X_\alpha)}^{\pf}\\
&\lesssim_{N,T}
 \int_0^t s^\kappa(1+\|u(s)\|_{X_{\varphi,1}}^{\rho}+\|v(s)\|_{X_{\varphi,1}}^{\rho})^{\pf}\|u(s)-v(s)\|_{X_{\beta,1}}^{\pf}\dd s\\
&\lesssim_N
 \int_0^t s^\kappa\|u(s)-v(s)\|_{X_1}^{\theta\pf}(1+\|u(s)\|_{X_1}^{\eta\rho}+\|v(s)\|_{X_1}^{\eta\rho})^{\pf}\|u(s)-v(s)\|_{\Xtr}^{(1-\theta)\pf}\dd s\\
&\leq \Big(\int_0^t s^\kappa\|u(s)-v(s)\|_{X_1}^p\dd s\Big)^{\frac{\theta\pf}{p}} \Big(\int_0^t s^\kappa(1+\|u(s)\|_{X_1}^{\eta\rho}+\|v(s)\|_{X_1}^{\eta\rho})^{\frac{p\pf}{p-\theta\pf}}
\|u-v\|_{E_{p,\kappa}(0,s)}^{r}\dd s\Big)^{\frac{p-\theta\pf}{p}}\\
&\lesssim_{N,T} 
\|u-v\|_{E_{p,\kappa}(0,t)}^{\theta\pf} \Big(\int_0^t s^\kappa(1+\|u(s)\|_{X_1}^p+\|v(s)\|_{X_1}^p)
\|u-v\|_{E_{p,\kappa}(0,s)}^{r}\dd s\Big)^{\frac{p-\theta\pf}{p}}\\
&=  \|u-v\|_{E_{p,\kappa}(0,t)}^{\theta\pf} \Big(\int_0^t h(s)\|u-v\|_{E_{p,\kappa}(0,s)}^{r}\dd s\Big)^{\frac{(1-\theta)\pf}{r}},
\end{align*}
where $h(s)$ is defined as in the statement and 
\[
r\ceqq \frac{p(1-\theta)\pf}{p-\theta\pf}.
\]
In the second-last line, we used that $\frac{\eta\rho p\pf}{p-\theta\pf}\leq p$, which is guaranteed by the (sub)criticality condition \eqref{eq: subcriticalF}, since the latter 
is equivalent to $\theta+\rho\eta\leq 1+\frac{p\alpha}{1+\kappa}=\frac{p}{\pf}$. 

Raising the estimate to the power $\frac{p}{\pf}$,
and applying Young's inequality (with exponents
$\frac{1}{\theta}$ and $\frac{1}{1-\theta}$),
it follows that for any $\sigma>0$:
\begin{align*}
\|F(\cdot, u)-F(\cdot, v)\|_{L^{\pf}(0,t,\wk;X_\alpha)}^p
&\lesssim_{N,T}\sigma\|u-v\|_{E_{p,\kappa}(0,t)}^p  
+C_\sigma \Big(\int_0^t h(s)\|u-v\|_{E_{p,\kappa}(0,s)}^{r}\dd s\Big)^{\frac{p}{r}}.
\end{align*} 
Now we bound the last term in the sum above. Since $\pf\leq p$, we have $p/r\geq 1$.
Applying H\"older's inequality with the measure $h(s)\dd s$ and with exponents $\frac{p}{p-r}$ and
$\frac{p}{r}$ if $p/r> 1$, we obtain 
\begin{align*} 
\Big(\int_0^t h(s)\|u-v\|_{E_{p,\kappa}(0,s)}^{r}\dd s\Big)^{\frac{p}{r}}
&\leq \Big(\int_0^t h(s)\dd s\Big)^{\frac{p}{r}-1}\int_0^t h(s)
\|u-v\|_{E_{p,\kappa}(0,s)}^{p}\dd s\\
&\lesssim_{N,T}\int_0^t h(s)\|u-v\|_{E_{p,\kappa}(0,s)}^p\dd s,
\end{align*}
where the case $p/r=1$ follows directly and we used that $
\|h\|_{L^1(0,t)}\leq \frac{T^{1+\kappa}}{1+\kappa}+\|u\|_{E_{p,\kappa}(0,t)}^p
+\|v\|_{E_{p,\kappa}(0,t)}^p\lesssim_{N,T}1.$ 
Plugging this into the previous estimate yields the desired estimate. Finally, note that $h\in L^1(0,T)$ since $u,v\in E_{p,\kappa}(0,T)$.  
\end{proof}

\subsection{Proof of Theorem \ref{th:cpt sublevel}} \label{ss:cptsubproof}
We now prove that weak convergence of the controls in $L^2(0,T;U)$ implies strong convergence of the corresponding skeleton solutions in $\mathcal{S}_{p,\kappa}(0,T)$. In the proof, we use the reference operator $A_0$ to treat the term involving the difference of the controls. Related transference arguments appear in \cite[Prop.\ 3.8]{AV22nonlinear1} (see also \cite[Prop.\ 3.18]{AVsurvey}) and in our earlier work \cite[\S3, \S4]{TV26}. 
\begin{proof}[Proof of Theorem \ref{th:cpt sublevel}]
By Lemma \ref{lem:reg skel}, $u^\psi\in\mathcal S_{p,\kappa}(0,T)$ for every control $\psi$. It remains to prove the convergence. 

For $k\in\N$, we define $v^k\ceqq u^{\psi^k}- u^\psi$. As explained at the beginning of the  proof of Lemma \ref{lem:weakstrongMR}, it suffices to prove that $v^k\to 0$ in $\MR_{p,\kappa}^\theta(0,T)$ for all $\theta\in(\frac{1+\kappa}{p},\theta_*)$. We now fix such $\theta$. Let $A_0$ be the reference operator from Assumption \ref{ass:refoperator skeleton}. 

Note that $v^k$ can be decomposed as $v^k=w^k+z^k$, where  $z^k,w^k\in \mathcal{S}_{p,\kappa}(0,T)$ are strong solutions to the following equations,  respectively:  
  \begin{align*} 
&\begin{cases}
  &(z^k)'+{A}_0 z^k={b}(\psi^k-\psi), \\
  &z^k(0)=0,
\end{cases}\\
&\begin{cases}
  &(w^k)'+{A}(\cdot, u^\psi) w^k={B}(\cdot, u^\psi) w^k\psi^k+(B(\cdot, u^\psi) z^k+g^k+\hat{g}^k)\psi^k+(A_0-A(\cdot, u^\psi))z^k+f^k-\hat{f}^k, \\
  &w^k(0)=0,
\end{cases} 
\end{align*}
with  
\begin{align*}
&f^k\ceqq {F}(\cdot, u^{\psi^k})-{F}(\cdot,u^{\psi})\in L^{\pf}(0,T,\wk;X_\alpha),\\
&\hat{f}^k\ceqq (A(\cdot, u^{\psi^k})-A(\cdot, u^\psi))u^{\psi^k}\in L^p(0,T,\wk;X_0),\\
&g^k\ceqq {G}(\cdot,u^{\psi^k})-{G}(\cdot,u^\psi)\in L^{\ptf}(0,T,\wk;\guxG),\\
&\hat{g}^k\ceqq (B(\cdot, u^{\psi^k})-B(\cdot, u^\psi))u^{\psi^k}\in L^p(0,T,\wk;\guxB),\\
&b\ceqq  {B}(\cdot, u^\psi)u^\psi+{G}(\cdot,u^\psi)+g \in L^p(0,T,\wk;\guxB)+L^{\ptf}(0,T,\wk;\guxG).  
\end{align*} 

We have
\begin{align*}
\|v^k\|_{\MR_{p,\kappa}^\theta(0,T)}^p&\lesssim \|w^k\|_{\MR_{p,\kappa}^\theta(0,T)}^p+\|z^k\|_{\MR_{p,\kappa}^\theta(0,T)}^p, 
\end{align*}
and Lemma \ref{lem:weakstrongMR} already yields   $\|z^k\|_{\MR_{p,\kappa}^\theta(0,T)} \to 0$.  
The strategy is   to first prove convergence in $E_{p,\kappa}$
up to a suitable first exit time. We will then show that this
exit time equals $T$ for all sufficiently large $k$  and use
the maximal regularity estimate to obtain convergence in
$\MR_{p,\kappa}^\theta(0,T)$.

Since $(\psi^k)$ converges weakly, we can define
\[
K\ceqq
\sup_{k\in\N}\|\psi^k\|_{L^2(0,T;U)}<\infty.
\]
Moreover, define
\begin{equation*} 
N\ceqq  \|u^\psi\|_{E_{p,\kappa}(0,T)}+1<\infty,\qquad \tau_k\ceqq
\inf\big\{t\in(0,T]:\|v^k\|_{E_{p,\kappa}(0,t)}\geq 1\big\}\wedge T.
\end{equation*} 
Since $v^k(0)=0$ and $t\mapsto\|v^k\|_{E_{p,\kappa}(0,t)}$ is continuous, we have $\tau_k\in(0,T]$ and $\|v^k\|_{E_{p,\kappa}(0,\tau_k)}\leq 1$. 
Consequently, for all $k\in\N$,
\begin{equation}\label{eq:N}
\|u^\psi\|_{E_{p,\kappa}(0,\tau_k)}\vee \|u^{\psi^k}\|_{E_{p,\kappa}(0,\tau_k)}
\leq \|u^\psi\|_{E_{p,\kappa}(0,T)}+\|v^k\|_{E_{p,\kappa}(0,\tau_k)}\leq N.
\end{equation}

By Proposition \ref{prop:maxreg} applied with
$\bar A=A(\cdot, u^\psi)$ and $\bar B=B(\cdot, u^\psi)$, which is justified since $\bar A$ satisfies Assumption \ref{ass:Atime-dep} thanks to 
Assumption \ref{ass:Av maxreg2} and Lemma \ref{lem:Av maxreg}, we have 
for all $t\in(0,T]$:
\begin{align}
 \|w^k\|_{E_{p,\kappa}(0,t)}^p
 +\|w^k\|_{\MR_{p,\kappa}^\theta(0,t)}^p
 &\lesssim_{T,K,\theta}
 \|(A_0-A(\cdot, u^\psi))z^k-\hat{f}^k
   \|_{L^p(0,t,\wk;X_0)}^p
 +\|f^k\|_{L^{\pf}(0,t,\wk;X_\alpha)}^p\notag\\
&\quad 
 +\|B(\cdot, u^\psi)z^k+\hat{g}^k
   \|_{L^p(0,t,\wk;\guxB)}^p
 +\|g^k\|_{L^{\ptf}(0,t,\wk;\guxG)}^p, \label{eq:MR wk}
\end{align}
where we used that  the constants in Proposition \ref{prop:maxreg} are nondecreasing in $T$ and $\|\psi\|_{L^2(0,T;U)}$. 
Throughout the proof, constants may also depend on the
fixed path $u^\psi$ and the reference operator $A_0$, but the constants above are independent of $k$ and $t$.

We now estimate the terms on the right-hand side. By Lemma~\ref{lem:Gronwall est F} and \eqref{eq:N}, we have for all $t\in(0,\tau_k]$ and $\sigma>0$: 
\begin{align*}
&\|f^k\|_{L^{\pf}(0,t,\wk;X_\alpha)}^p+\|g^k\|_{L^{\ptf}(0,t,\wk;\guxG)}^p
\lesssim_{N,T}
\sigma \|v^k\|_{E_{p,\kappa}(0,t)}^{p}+C_\sigma  \int_0^t h^k(s)\|v^k\|_{E_{p,\kappa}(0,s)}^p\dd s,
\end{align*}
where $h^k(s)\ceqq s^\kappa(1+\|u^\psi(s)\|_{X_1}^p+\|u^{\psi^k}(s)\|_{X_1}^p)$ and the constants are independent of $k$ and $\tau_k$.  Note that  
\begin{equation}\label{eq:hk bnd}
\|h^k\|_{L^1(0,\tau_k)}
\leq
\tfrac{T^{1+\kappa}}{1+\kappa}
+\|u^\psi\|_{L^p(0,\tau_k,\wk;X_1)}^p
+\|u^{\psi^k}\|_{L^p(0,\tau_k,\wk;X_1)}^p
\lesssim_T 1+2N^p.
\end{equation}
Moreover, by Assumption \ref{ass:nonlinear} (for $A$ and $B$) and the definition of $N$, we have for all $t\in(0,\tau_k]$: 
\begin{align*}
\|\hat{f}^k\|_{L^p(0,t,\wk;X_0)}^p+\|\hat{g}^k\|_{L^p(0,t,\wk;\guxB)}^p
&\leq
2C_{N,T}^p\int_0^t s^\kappa\|v^k(s)\|_{\Xtr}^p\|u^{\psi^k}(s)\|_{X_1}^p\dd s\\
&\lesssim_{N,T}
\int_0^t h^k(s)\|v^k\|_{E_{p,\kappa}(0,s)}^p\dd s.
\end{align*} 
    Again, by Assumption \ref{ass:nonlinear}, 
    \begin{align*}
&\|{B}(\cdot, u^\psi) z^k\|_{L^p(0,t,\wk;\guxB)} \leq C_{N,T} \|z^k\|_{L^p(0,t,\wk;X_1)} \lesssim_{N,T} \|z^k\|_{\MR_{p,\kappa}^\theta(0,T)},\\
&\|(A_0-A(\cdot, u^\psi))z^k\|_{L^p(0,t,\wk;X_0)}\leq (\|A_0\|_{\calL(X_1,X_0)}+C_{N,T})\|z^k\|_{L^p(0,t,\wk;X_1)} 
  \lesssim_{N,T} \|z^k\|_{\MR_{p,\kappa}^\theta(0,T)}. 
\end{align*}
Finally, \eqref{eq:traceembtheta} gives  
\begin{equation}\label{eq:cTtheta}
\|\cdot\|_{E_{p,\kappa}(0,T)}\leq c_{T,\theta} \|\cdot\|_{\MR_{p,\kappa}^{\theta}(0,T)}.  
\end{equation}  

Collecting the estimates above, we conclude that for all $t\in(0,\tau_k]$,
\[
\|w^k\|_{E_{p,\kappa}(0,t)}^p\lesssim_{N,T,K,\theta} \sigma \|v^k\|_{E_{p,\kappa}(0,t)}^{p}+(C_\sigma\vee 1) \int_0^t h^k(s)\|v^k\|_{E_{p,\kappa}(0,s)}^p\dd s+\|z^k\|_{\MR_{p,\kappa}^\theta(0,T)}^p. 
\] 
Recalling that $v^k=w^k+z^k$, applying \eqref{eq:cTtheta} for $z^k$, and 
fixing $\sigma>0$ sufficiently small,  we obtain  
for all $t\in(0,\tau_k]$: 
\[
\|v^k\|_{E_{p,\kappa}(0,t)}^p
\leq 
C_{N,T,K,\theta}
\int_0^t h^k(s)
\|v^k\|_{E_{p,\kappa}(0,s)}^p\dd s+C_{N,T,K,\theta}
\|z^k\|_{\MR_{p,\kappa}^{\theta}(0,T)}^p.
\] 
Applying Gr\"onwall's inequality to
$t\mapsto\|v^k\|_{E_{p,\kappa}(0,t)}^p$ yields
\begin{align*}
\|v^k\|_{E_{p,\kappa}(0,\tau_k)}^p
&\leq C_{N,T,K,\theta}\exp\big(C_{N,T,K,\theta}\|h^k\|_{L^1(0,\tau_k)}\big)
\|z^k\|_{\MR_{p,\kappa}^{\theta}(0,T)}^p \to 0,
\end{align*}
where for the convergence, we used the uniform bound on
$\|h^k\|_{L^1(0,\tau_k)}$ and the convergence  $\|z^k\|_{\MR_{p,\kappa}^{\theta}(0,T)}\to 0$ from  Lemma \ref{lem:weakstrongMR}.

If $\|v^k\|_{E_{p,\kappa}(0,T)}\geq 1$, then
continuity and the definition of $\tau_k$ imply $\|v^k\|_{E_{p,\kappa}(0,\tau_k)}=1$. 
The convergence above therefore shows that  for all
sufficiently large $k$,  
$\|v^k\|_{E_{p,\kappa}(0,T)}<1$ and $\tau_k=T$. 
Consequently,
\[
\|v^k\|_{E_{p,\kappa}(0,T)}\to 0,
\]
and all the   estimates above hold on $[0,T]$ for all sufficiently large $k$. 

It remains to prove that $v^k\to 0$ in $\MR_{p,\kappa}^{\theta}(0,T)$. By the previous part, we have $\tau_k=T$ for all large enough $k$. 
For such $k$, applying the maximal regularity estimate \eqref{eq:MR wk}  and   the nonlinear estimates with   $t=T$ and $\sigma=1$, and recalling \eqref{eq:hk bnd}, we obtain 
\begin{align*}
\|w^k\|_{\MR_{p,\kappa}^{\theta}(0,T)}^p
&\lesssim_{N,T,K,\theta}
\big(1+\|h^k\|_{L^1(0,T)}\big)
\|v^k\|_{E_{p,\kappa}(0,T)}^p+\|z^k\|_{\MR_{p,\kappa}^{\theta}(0,T)}^p 
\to 0.
\end{align*}
Since $v^k=w^k+z^k$ and $\|z^k\|_{\MR_{p,\kappa}^{\theta}(0,T)}\to0$,
this proves that $\|v^k\|_{\MR_{p,\kappa}^{\theta}(0,T)}\to 0$,
completing the proof.  
\end{proof}

\begin{remark}[Weak-strong continuity on a common interval of existence]
\label{rem:skel common interval}
Fix $T>0$ and let $\psi_n\rightharpoonup\psi$ in $L^2(0,T;U)$.
In Theorem \ref{th:cpt sublevel}, Assumption \ref{ass:glob skel} can
be replaced by the following local hypothesis. For the same initial
value $x\in\Opk$, suppose that \eqref{eq:SEE skeleton} has strong
$E_{p,\kappa}$-solutions $u^{\psi_n}$ and $u^\psi$ on $[0,T]$.
Using the same argument as in the previous proof one sees that
\[
 u^{\psi_n}\to u^\psi  \qquad\text{in }\mathcal S_{p,\kappa}(0,T).
\] 
\end{remark}

\subsection{Consequences}\label{ss:conseqweakstrong}
In the proof of Theorem \ref{th:cpt sublevel}, localization at $\tau_k$ allowed us to prove continuity of the skeleton solution map without assuming an a priori bound on $u^\psi$ uniform over bounded sets of controls $\psi$. The following corollary gives such a bound a posteriori, by combining this continuity with the weak compactness of closed balls in $L^2(0,T;U)$. 
  
\begin{corollary}[Uniform estimate for the skeleton equation]
\label{cor:uniform skeleton estimate}
Under the assumptions of Theorem \ref{th:cpt sublevel}, there exists a nondecreasing function
$\Theta_{x,T}\col \R_+\to\R_+$ such that for every $\psi\in L^2(0,T;U)$,
\begin{equation}\label{eq:uniform skeleton estimate}
\|u^\psi\|_{E_{p,\kappa}(0,T)}
\leq \Theta_{x,T}\big(\|\psi\|_{L^2(0,T;U)}\big).
\end{equation}
\end{corollary}
\begin{proof}
Let $K\in\R_+$ and define 
\begin{equation}\label{eq:SKGammaK}
   S_K\ceqq \{\psi\in L^2(0,T;U):\|\psi\|_{L^2(0,T;U)}\leq K\}, \quad 
   \Gamma_K\ceqq \{u^\psi:\psi\in S_K\}. 
\end{equation}
Then, $S_K$ is compact  and metrizable in the weak topology of $L^2(0,T;U)$. By Theorem \ref{th:cpt sublevel}, the skeleton solution map is continuous on this ball with values in $\mathcal S_{p,\kappa}(0,T)\into E_{p,\kappa}(0,T)$, noting that sequential continuity suffices by the metrizability. Consequently, $\Gamma_K$ is compact in $E_{p,\kappa}(0,T)$, hence bounded, and we can define
\[
\Theta_{x,T}(K)\ceqq \sup_{\psi\in S_K}
\|u^\psi\|_{E_{p,\kappa}(0,T)}<\infty, \qquad K\geq0.
\]
The function $\Theta_{x,T}$ is automatically nondecreasing  and \eqref{eq:uniform skeleton estimate} follows from the definition.
\end{proof} 

The next corollary follows by combining Theorem \ref{th:cpt sublevel} and Proposition \ref{prop:maxreg}. Let us emphasize that the main point is that for $K$ fixed, the constants $R_0$ and $R_{0,\theta}$ are uniform in $\psi$ over all choices $\|\psi\|_{L^2(0,T;U)}\leq K$.

\begin{corollary}[Uniform maximal regularity constant for linearized problems]\label{cor:uniformMRconstant}
   Let the assumptions in Theorem \ref{th:cpt sublevel} be satisfied and let $K\in\R_+$ and $\psi\in L^2(0,T;U)$ with $\|\psi\|_{L^2(0,T;U)}\leq K$. Let 
     $u^\psi$ be the strong $E_{p,\kappa}$-solution to \eqref{eq:SEE skeleton} on $[0,T]$. Then, for any  $f\in \fsp(0,T)$, $g\in \gsp(0,T)$, there exists a unique strong solution $u\in E_{p,\kappa}(0,T)$ to
\begin{equation}  
\begin{cases}
& u' +A(\cdot, u^\psi)u = f  + [B(\cdot, u^\psi)u+g]\psi,\\
&u(0)=0
\end{cases}
\end{equation} 
on $[0,T]$, and for this $u$, the estimates in \eqref{eq:maxregest} are valid  with $s=0,$ zero initial datum, and $R_0=R_0(T,K)$ and $R_{0,\theta}=R_{0,\theta}(T,K)$ independent of $u^\psi$ and $\psi$ and nondecreasing in $T$. 
\end{corollary}
\begin{proof}
A unique strong solution $u\in E_{p,\kappa}(0,T)$ exists thanks to Proposition \ref{prop:maxreg} applied with the linear coefficients $(\bar A,\bar B)=(A(\cdot, u^\psi),B(\cdot, u^\psi))$. It remains to prove the claimed estimate. 

Define $S_K$ and $\Gamma_K$ as in \eqref{eq:SKGammaK}. By Theorem \ref{th:cpt sublevel} and the argument in the proof of Corollary \ref{cor:uniform skeleton estimate}, $\Gamma_K$ is a compact subset of $E_{p,\kappa}(0,T)$, and hence also compact in $C([0,T];\Xtr)$. Next, we will exploit this compactness in a covering argument. 

Fix $v\in\Gamma_K$. By Assumption \ref{ass:Av maxreg2} and Lemma \ref{lem:Av maxreg}, we can apply Proposition \ref{prop:maxreg} with $(\bar A,\bar B)=(A(\cdot, v),B(\cdot,v))$, and we let $R_0^{v}=R_0^v(T,K)$ and $R_{0,\theta}^v=R_{0,\theta}^v(T,K)$ denote the corresponding constants in \eqref{eq:maxregest}, chosen uniformly over $\psi\in S_K$ and nondecreasing in $T$. This is possible since for fixed $v$, these constants can be chosen nondecreasing in $\|\psi\|_{L^2(0,T;U)}$.
Let $N\ceqq\Theta_{x,T}(K)+1$, with $\Theta_{x,T}$ as in Corollary \ref{cor:uniform skeleton estimate} and let $\psi\in S_K$. 
Proposition \ref{prop:maxreg}  implies that $u$ is also the unique strong solution in $E_{p,\kappa}(0,T)$ to   
\begin{equation*}  
\begin{cases}
& \tilde u' +A(\cdot, v)\tilde u =(A(\cdot, v)-A(\cdot, u^\psi))u+ f  +[B(\cdot, v)\tilde u -(B(\cdot, v)-B(\cdot, u^\psi))u+g]\psi,\\
&\tilde u(0)=0 
\end{cases}
\end{equation*}
on $[0,T]$, and applying \eqref{eq:maxregest} to the latter equation gives 
\begin{align}
 \|u\|_{E_{p,\kappa}(0,T)} 
 &\leq R_0^v\Big(\|f\|_{\fsp(0,T)}+\|g\|_{\gsp(0,T)}\notag\\
 &\quad+\|(A(\cdot, v)-A(\cdot, u^\psi))u\|_{L^p(0,T,\wk;X_0)}+\|(B(\cdot, u^\psi)-B(\cdot, v))u\|_{L^p(0,T,\wk;\guxB)}\Big)\notag\\
 &\leq R_0^v\Big(\|f\|_{\fsp(0,T)}+\|g\|_{\gsp(0,T)}+2C_{N,T}\|u^\psi-v\|_{C([0,T];\Xtr)}\|u\|_{L^p(0,T,\wk;X_1)}\Big),
 \label{eq:uR0v}
\end{align}
where in the last line, we applied \eqref{eq: loc lip cond AB} and used that $\|u^\psi\|_{C([0,T];\Xtr)},\|v\|_{C([0,T];\Xtr)}\leq N$ since  $v,u^\psi\in\Gamma_K$.  
Next, define $ \epsilon_v\ceqq (4C_{N,T}(R_0^v\vee 1))^{-1}>0$.  
If $\|u^\psi-v\|_{C([0,T];\Xtr)}<\epsilon_v$, then
$2C_{N,T}R_0^v\|u^\psi-v\|_{C([0,T];\Xtr)}<\frac12$, and absorbing the last term in \eqref{eq:uR0v} into the left-hand side, we find that
\begin{align*}
 &\|u\|_{E_{p,\kappa}(0,T)} 
 \leq 2R_0^v  \Big(\|f\|_{\fsp(0,T)}+\|g\|_{\gsp(0,T)}\Big).
\end{align*}
Using this bound for $\|u\|_{L^p(0,T,\wk;X_1)}$ in the second estimate in \eqref{eq:maxregest}, and estimating the coefficient
differences as in \eqref{eq:uR0v}, we also obtain 
\[
 \|u\|_{H^{\theta,p}(0,T,\wk;X_{1-\theta})}
 \leq 2R_{0,\theta}^v
 \Big(\|f\|_{\fsp(0,T)}+\|g\|_{\gsp(0,T)}\Big),\qquad \theta\in(0,\theta_*].
\]
Furthermore, the balls $B_{\epsilon_v}(v)$ in $C([0,T];\Xtr)$ with $v\in \Gamma_K$ form an open cover of $\Gamma_K$. By compactness, there exist $v_1,\ldots,v_k\in\Gamma_K$ such that $
 \Gamma_K\subset\bigcup_{j=1}^k B_{\epsilon_{v_j}}(v_j)$. Consequently, the claimed estimates hold with
\[
 R_0=2\max_{1\leq j\leq k}R_0^{v_j},  \qquad  R_{0,\theta}=2\max_{1\leq j\leq k}R_{0,\theta}^{v_j}.
\]
Furthermore, if $R_0$ and $R_{0,\theta}$ are taken to be the optimal constants in the  estimates, then they are nondecreasing in $T$. Indeed, extending $\psi,f,g$ by zero from $[0,t]$ to $[0,T]$ and using uniqueness on $[0,t]$ of $u^\psi$ and the linear skeleton solution, we see that any constants admissible on $[0,T]$ are also admissible on $[0,t]$.
\end{proof}

\section{Convergence in probability for the stochastic control problem}\label{sec:stoch control}

In this section, we study the stochastic control problem \eqref{eq:SEE controlled}. Under the assumptions of Theorem \ref{th:LDP abstract}, we show that the differences between   controlled solutions and   skeleton solutions driven by the same bounded stochastic controls converge to zero in probability as $\eps\downarrow0$. 

\begin{theorem}\label{th:stoch control}
Let Assumptions \ref{ass:nonlinear}, \ref{ass:glob SPDE}, \ref{ass:glob skel}, \ref{ass:Av maxreg2}, and \ref{ass:refoperator SMR} be satisfied. 
 
Let $T,K>0$ and let $(\bphieps)_{\eps\in(0,\eps_0)}$ be a collection of predictable stochastic processes $\bphieps\col [0,T]\times \Om\to U$ with   $\|\bphieps\|_{L^2(0,T;U)}\leq K$ a.s. Let $u^\eps(\om)\ceqq u^{\Psi^\eps(\om)}$ for a.e.\ $\om\in\Om$, where $u^{\Psi^\eps(\om)}$  is the strong $E_{p,\kappa}$-solution  to \eqref{eq:SEE skeleton} with $\psi=\Psi^\eps(\om)$ provided by Assumption \ref{ass:glob skel}. 

For all $\eps\in(0,\eps_0)$, there exists a unique strong  $E_{p,\kappa}$-solution $X^\eps$  to the stochastic control problem \eqref{eq:SEE controlled} on $[0,T]$ (with $\bphieps$). Moreover,  $X^\eps\in\mathcal{S}_{p,\kappa}(0,T)$ a.s. 

Finally, $X^\eps- u^{\eps}\to 0$ in probability in $\mathcal{S}_{p,\kappa}(0,T)$ as $\eps\downarrow0$. 
\end{theorem}

We note that the regularization   in Theorem \ref{th:cpt sublevel} implies that $u^{\eps}\in\mathcal S_{p,\kappa}(0,T)$ a.s. Furthermore, below we   explain that $u^\eps$ is adapted.  

\begin{remark}\label{rem:adapted}
Fix a process $\Psi^\eps$ as in the statement of Theorem \ref{th:stoch control}. Then,  for all $t\in[0,T]$, $\one_{[0,t]}\Psi^\eps$ is $\F_t$-measurable as an $L^2(0,T;U)$-valued random variable by predictability. By uniqueness of the skeleton solution on $[0,t]$, we have $u^{\Psi^\eps}(t)=u^{\one_{[0,t]}\Psi^\eps}(t)$ a.s. Moreover, since $\mathcal{S}_{p,\kappa}(0,T)\into C([0,T];\Xtr)$, $L^2(0,T;U) \to \Xtr\col\psi\mapsto u^\psi(t)$ is continuous by Theorem \ref{th:cpt sublevel}. Hence  $u^\eps(\cdot)=u^{\Psi^\eps(\cdot)}$ is adapted.
\end{remark}

\subsection{Transference, regularization, and well-posedness}

Before we prove the main result of this section, we collect some preliminary results. 

Recall from Definition \ref{def: SMR} that $\mathcal{SMR}^\bullet_{p,\kappa}$ is defined for noise inhomogeneities $g$ belonging to $ L^p(\Om;L^p(0,T,\wk;\guxB))$. The next proposition follows from \cite{AVoberwolfach} and gives a stochastic maximal regularity estimate for $g\in L^p(\Om;L^{p_{\tilde\alpha}}(0,T,\wk;\guxG))$, allowing for weaker time integrability when $g$ has additional spatial regularity. It will later be used to treat the term $G(\cdot, Y^\eps)$.  

\begin{proposition}[Transference]\label{prop:SMRtildealpha}
Let $p\in(2,\infty)$, $\kappa\in[0,p/2-1),$ and $T\in(0,\infty)$. 
Let $A_0\in \calL(X_1,X_0)$ have stochastic maximal $L^p(0,T,\wk;X_0)$-regularity. Let $\tilde\alpha\in[0,\frac12-\frac{1+\kappa}{p})$ and   $\ptf=\frac{p(1+\kappa)}{1+\kappa+p\tilde\alpha}$. 

Then, for all $\theta \in (0,\frac12-\tilde\alpha)$, there exists a constant $C_{T,\theta}$ such that for all $[s,t] \subseteq [0,T]$ and progressively measurable $g\in L^p(\Om;L^{\ptf}(s,t,\wk^s;\guxG))$, there exists a unique strong solution $u\in L^p(\Om;L^p(s,t,\wk^s;X_1))$  to \eqref{eq: SMR eq} on $[s,t]$  with $f=0$, and 
 \[
 \|u\|_{L^p(\Omega; L^p(s,t,w_{\kappa}^s;X_1))}+\|u\|_{L^p(\Omega; H^{\theta,p}(s,t, w_ \kappa^s; X_{1-\theta}))}
 \leq C_{T,\theta}\|g\|_{L^p(\Om;L^{\ptf}(s,t,\wk^s;\guxG))}.
 \]
\end{proposition}

As in Lemma \ref{lem:reg skel}, we obtain the following automatic regularization for $E_{p,\kappa}$-solutions in the stochastic case, provided that there exists a reference operator $A_0$ with stochastic maximal regularity. 

\begin{lemma}[{$E_{p,\kappa}\!\mathrel{\scriptstyle\to} \mathcal{S}_{p,\kappa}$ regularization for the SPDE}]\label{lem:reg}
Let Assumptions \ref{ass:nonlinear} and \ref{ass:glob SPDE} hold. Let $T\in(0,\infty)$ and  $\eps\in(0,\eps_0)$. 
Let $Y^\eps$ be as in Assumption \ref{ass:glob SPDE}. Suppose that there exists an $A_0\in\mathcal{L}(X_1,X_0)$ such that $A_0$  has stochastic maximal $L^p(0,T,\wk;X_0)$-regularity. 
  
Then, $Y^\eps\in \mathcal{S}_{p,\kappa}(0,T)$ a.s. 
\end{lemma}
\begin{proof}   
Similar to the proof of Lemma \ref{lem:reg skel}, for $Y^\eps$, we define $\bar{f}\ceqq (A_0-A(\cdot, Y^\eps))Y^\eps+ {F}(\cdot,Y^\eps)+{f}$ and $\bar{g}\ceqq B(\cdot, Y^\eps)Y^\eps+G(\cdot,Y^\eps)+g$, and consider 
\begin{equation}\label{eq:un}
\begin{cases}
\ddd u+A_0u\dd t= \bar f\one_{[0,\tau_n]} \dd t+ \sqrt{\eps}\bar g \one_{[0,\tau_n]}\dd W, \\
u(0)=x, 
\end{cases}
\end{equation}
where $n\in\N$ and $\tau_n\ceqq \inf\{t\in(0,T]:\|Y^\eps\|_{E_{p,\kappa}(0,t)}\geq n\} \wedge T.$   We first construct a strong solution
$u^n\in\mathcal{S}_{p,\kappa}(0,T)$ a.s.\ to \eqref{eq:un}.
To this end, take a decomposition $g=g_1+g_2$
with  $g_1\in L^p(0,T,\wk;\guxB)$  and $g_2\in L^{p_{\tilde\alpha}}(0,T,\wk;\guxG)$ and consider 
\begin{align*}
 & \begin{cases}
\ddd v+A_0v\dd t= \bar f\one_{[0,\tau_n]} \dd t, \\
v(0)=x, 
\end{cases}\\
 & \begin{cases}
\ddd w_1+A_0w_1\dd t= \sqrt{\eps}[B(\cdot, Y^\eps)Y^\eps+g_1] \one_{[0,\tau_n]}\dd W, \\
w_1(0)=0, 
\end{cases}\\
&\begin{cases}
\ddd w_2+A_0w_2\dd t= \sqrt{\eps}[G(\cdot, Y^\eps)+g_2] \one_{[0,\tau_n]}\dd W, \\
w_2(0)=0. 
\end{cases}
\end{align*}
By Remark \ref{rem:SMR implications}(4), $A_0$ has deterministic
maximal regularity. Hence, Proposition \ref{prop:maxreg} (applied pathwise) gives a strong solution $v^n\in \mathcal{S}_{p,\kappa}(0,T)$ a.s.\ to the first equation. By uniqueness and the maximal regularity estimate on $[0,t]$, $v^n(t)$ depends continuously on the restricted forcing $(\bar f\one_{[0,\tau_n]})|_{(0,t)}$, which is $\mathcal F_t$-measurable, so $v^n$ is adapted. 
Also, by the stochastic maximal $L^p(0,T,\wk;X_0)$-regularity of $A_0$, there exists a strong solution $w^n_1\in \mathcal{S}_{p,\kappa}(0,T)$ a.s.\ to the second equation and  Proposition \ref{prop:SMRtildealpha} gives a strong solution  $w^n_2\in\mathcal{S}_{p,\kappa}(0,T)$ a.s.\ for the third one. We used the localization to ensure  finite $p$-th moments of the inhomogeneities. Now, $u^n=v^n+w_1^n+w_2^n$ is a strong solution to \eqref{eq:un}.  

Since $Y^\eps$ and $u^n$ both belong to $L^p(\Om;L^p(0,\tau_n,\wk;X_1))$ and solve the same equation on $[0,\tau_n]$,  uniqueness from stochastic maximal regularity yields $Y^\eps=u^n$ on $[0,\tau_n]$ a.s.\ for each $n\in\N$. 
Moreover, we have $\tau_n(\om)=T$ whenever $n>\|Y^\eps(\cdot,\om)\|_{E_{p,\kappa}(0,T)}$. 
Since a.s., $\|Y^\eps\|_{E_{p,\kappa}(0,T)}<\infty$ and $u^n\in\mathcal{S}_{p,\kappa}(0,T)$ for all $n\in\N$, we conclude that $Y^\eps\in\mathcal{S}_{p,\kappa}(0,T)$ a.s. 
\end{proof} 

Finally, using a Girsanov argument, we show that well-posedness of the original SPDE \eqref{eq:SEE} and regularity of its solutions transfer to the stochastic control problem \eqref{eq:SEE controlled}. For ease of notation, we present the arguments for infinite-dimensional $U$. The finite-dimensional case is treated analogously.

\begin{lemma}[Well-posedness of the stochastic control problem]\label{lem:wpn Xeps} 
Let  Assumptions \ref{ass:nonlinear}, \ref{ass:glob SPDE}, and \ref{ass:refoperator SMR} be satisfied. Let $T,K>0$ and let $(\bphieps)_{\eps\in(0,\eps_0)}$ be a family of predictable stochastic processes $\bphieps\col [0,T]\times \Om\to U$ with   $\|\bphieps\|_{L^2(0,T;U)}\leq K$ a.s.  

Then, for every $\eps\in(0,\eps_0)$, \eqref{eq:SEE controlled} has a unique strong $E_{p,\kappa}$-solution $X^\eps$ on $[0,T]$, and $X^\eps$ belongs a.s.\ to $\mathcal{S}_{p,\kappa}(0,T)$. Moreover,  there exist measurable maps $\G^\eps\col C([0,T];\R^\infty)\to\mathcal{S}_{p,\kappa}(0,T)$ such that $X^\eps=\G^\eps(W(\cdot)+\eps^{-1/2}\int_0^\cdot \bphieps\dd s)$ a.s.\ and $Y^\eps=\G^\eps(W)$ a.s., where $Y^\eps$ is the unique strong $E_{p,\kappa}$-solution from Assumption \ref{ass:glob SPDE}. The maps $\G^\eps$ can be chosen independently of $K$ and of the family $(\Psi^\eps)_{\eps\in(0,\eps_0)}$.
\end{lemma}
\begin{proof}  
By the strong well-posedness for $Y^\eps$ of Assumption \ref{ass:glob SPDE}, Lemma \ref{lem:reg}, and the Yamada--Watanabe theorem in \cite[Th.\ 3.1, Ex.\ 2.13b)]{T25YW} (applied with $\mathbb{B}=\mathcal{S}_{p,\kappa}(0,T)$ and $E=\{u\in\mathbb{B}:u([0,T])\subset\Opk\}$ in condition (7)), for each $\eps\in(0,\eps_0)$,   there exists a measurable It\^o map $\G^\eps\col C([0,T];\R^\infty)\to\mathcal{S}_{p,\kappa}(0,T)$ such that $\G^\eps(W)$ is the unique strong $E_{p,\kappa}$-solution in $\mathcal{S}_{p,\kappa}(0,T)$ to \eqref{eq:SEE}. 
Moreover, for each $\eps\in(0,\eps_0)$, by Girsanov's theorem,  $W(\cdot)+\eps^{-1/2}\int_0^\cdot \bphieps\dd s$ defines a $U$-cylindrical Brownian motion on a probability space $(\Om,\F,\Q_\eps)$ with $\P\ll \Q_\eps\ll \P$, using that Novikov's condition is satisfied since $\|\bphieps\|_{L^2(0,T;U)}\leq K$ a.s. 
By the `transfer property' of the  solution maps $\G^\eps$ from the Yamada--Watanabe theorem, it follows that $\G^\eps(W(\cdot)+\eps^{-1/2}\int_0^\cdot \bphieps\dd s)$   solves \eqref{eq:SEE controlled} uniquely within the class of a.s.\ $\mathcal{S}_{p,\kappa}(0,T)$-valued strong $E_{p,\kappa}$-solutions, and uniqueness in the larger class of all strong $E_{p,\kappa}$-solutions follows by the uniqueness in Assumption \ref{ass:glob SPDE} applied on $(\Om,\F,(\F_t),\Q_\eps)$. More details can be found in  \cite[Lem.\ 4.6]{LDP5} and \cite[Lem.\ 4.2(III*)]{T25L2LDP}. 
\end{proof}

\subsection{Proof of Theorem \ref{th:stoch control}}

Using the preceding results, we will now prove the main result on the stochastic control problem. 

\begin{proof}[Proof of Theorem \ref{th:stoch control}]
By Lemma \ref{lem:wpn Xeps}, there exists a unique strong $E_{p,\kappa}$-solution $X^\eps$ to \eqref{eq:SEE controlled} and $X^\eps\in \mathcal{S}_{p,\kappa}(0,T)$ a.s. It remains to prove the stated convergence in probability in $\mathcal{S}_{p,\kappa}(0,T)$.

We recall that $\mathcal{S}_{p,\kappa}(0,T)$ is metrized by the metric in \eqref{eq:S metric}. Since $\sum_{j\in\N}2^{-j}<\infty$, it suffices to prove that $X^\eps- u^{\eps}\to 0$ in probability in $L^p(0,T,\wk;X_1)\cap H^{\theta_j,p}(0,T,\wk;X_{1-\theta_j})$ for each fixed $j\in\N$. 
To this end, we fix an arbitrary $\theta\in(\frac{1+\kappa}{p},\theta_*)$, where $\theta_*\ceqq (\tfrac12-\tilde\alpha)\wedge (1-\alpha)$. With $\MR_{p,\kappa}^{\theta}(0,T)$ defined in \eqref{eq:MRpkappatheta}, we will prove that $X^\eps- u^{\eps}\to 0$ in probability in $\MR_{p,\kappa}^{\theta}(0,T)$.

By Corollary \ref{cor:uniform skeleton estimate}, we can define 
\begin{align}\label{eq: def esssup N}
N\coloneqq \sup_{\eps\in(0,\eps_0)}\esssup_{\om\in\Om}\|u^\eps(\om)\|_{E_{p,\kappa}(0,T)}\leq \Theta_{x,T}(K)<\infty,
\end{align}
and for $\eps\in(0,\eps_0)$ and $n\in\N$, we define the following set and stopping time: 
\begin{align*}
&\Om_{n,\eps} \ceqq \{\|X^\eps\|_{E_{p,\kappa}(0,T)}< n\},\\ 
&\tau_{n,\eps} \ceqq \inf\{t\in(0,T]:\|X^\eps\|_{E_{p,\kappa}(0,t)}\geq n\}\wedge T.
\end{align*}  
Let $\gamma>0$ be arbitrary and let $n>N$. 
Since $\lim_{t\downarrow0}\|X^\eps\|_{E_{p,\kappa}(0,t)}=\|x\|_{\Xtr}\leq N<n$, we have $\tau_{n,\eps}>0$ a.s. For all  $\eps\in(0,\eps_0)$, we have 
\begin{align}
\P(\|X^\eps- u^{\eps}\|_{\MR_{p,\kappa}^{\theta}(0,T)}>\gamma)
&\leq \P(\{\|X^\eps- u^{\eps}\|_{\MR_{p,\kappa}^{\theta}(0,T)}>\gamma\}\cap \Om_{n,\eps})+\P(\Om_{n,\eps}^c)\notag\\
&\leq \P(\|X^\eps- u^{\eps}\|_{\MR_{p,\kappa}^{\theta}(0,\tau_{n,\eps})}>\gamma)+\P(\Om_{n,\eps}^c), \label{eq:diff prob} 
\end{align}
where the last line uses that $\Om_{n,\eps}\subset\{\tau_{n,\eps}=T\}$.  
 
For the term $\P(\Om_{n,\eps}^c)$, observe that continuity of $t\mapsto \|X^\eps\|_{E_{p,\kappa}(0,t)}$ gives for all $n>N$: 
\[
\|X^\eps\|_{E_{p,\kappa}(0,\tau_{n,\eps})}=n \quad \text{ on }\Om_{n,\eps}^c.
\]
Combining this identity with \eqref{eq: def esssup N} and applying \eqref{eq:cTtheta} to $X^\eps-u^\eps$ on $[0,\tau_{n,\eps}]$ (with the same constant $c_{T,\theta}$ since $(X^\eps-u^\eps)(0)=0$), we obtain 
\begin{align*}
c_{T,\theta}\|X^\eps-u^\eps\|_{\MR_{p,\kappa}^{\theta}(0,\tau_{n,\eps})}\geq 
\|X^\eps-u^\eps\|_{E_{p,\kappa}(0,\tau_{n,\eps})} &\geq \|X^\eps\|_{E_{p,\kappa}(0,\tau_{n,\eps})}-\|u^\eps\|_{E_{p,\kappa}(0,T)}\\
&\geq n-N \quad \text{ a.s.\ on }\Om_{n,\eps}^c.
\end{align*}
Consequently,
\begin{align}
  \P(\Om_{n,\eps}^c) \leq \P\big(c_{T,\theta}\|X^\eps-u^\eps\|_{\MR_{p,\kappa}^{\theta}(0,\tau_{n,\eps})}\geq n-N\big). \label{eq:complement prob}
\end{align}

Put $v^\eps\ceqq X^\eps- u^{\eps}$. To prove the claimed convergence in probability, it suffices to show that for all $\delta>0$ and $n>N$:
\begin{equation}\label{eq: X^eps weak conv to show 2}
  \lim_{\eps\downarrow 0}\P( \|v^\eps\|_{\MR_{p,\kappa}^{\theta}(0,\tau_{n,\eps})}>\delta)=0.
\end{equation} 
Indeed, applying the above with  $\delta=\gamma$  and with $\delta=(n-N)/(2c_{T,\theta})$, and combining with \eqref{eq:diff prob} and \eqref{eq:complement prob} yields $\lim_{\eps\downarrow 0}\P(\|v^\eps\|_{\MR_{p,\kappa}^{\theta}(0,T)}>\gamma)=0$, proving the stated convergence in probability. 

It remains to prove \eqref{eq: X^eps weak conv to show 2}. 
Observe that $v^\eps=X^\eps- u^{\eps}$ is adapted by Remark \ref{rem:adapted} and adaptedness of $X^\eps$. Moreover, $v^\eps$ belongs to $\mathcal{S}_{p,\kappa}(0,T)$ a.s.\ and  is a strong solution to 
\[
\begin{cases}
&\ddd v^{\eps}+A(\cdot, u^\eps)v^{\eps}\dd t= [f^{\eps}-\hat{f}^\eps]\dd t +\big[B(\cdot, u^{\eps})v^{\eps}+g^\eps+\hat{g}^\eps\big]\bphieps\dd t\\&\qquad\qquad\qquad\qquad\qquad +\sqrt{\eps}\big[B(\cdot, X^{\eps})X^{\eps}+G(\cdot, X^{\eps})+g\big]\dd W,\\
&v^{\eps}(0)=0,
\end{cases}
\]
where 
\begin{align*}
&f^\eps\ceqq  F(\cdot, X^{\eps})-F(\cdot, u^{\eps}),\quad \hat{f}^\eps\ceqq  (A(\cdot, X^\eps)-A(\cdot, u^\eps))X^\eps,\\ 
&g^\eps\ceqq G(\cdot, X^{\eps})-G(\cdot, u^{\eps}), \quad \hat{g}^\eps\ceqq (B(\cdot, X^\eps)-B(\cdot, u^\eps))X^\eps.
\end{align*}  
Next, we will show that $v^\eps=w^\eps_n+z^\eps_n$ a.s.\ on $[0,\tau_{n,\eps}]$, for all $\eps\in(0,\eps_0)$ and $n>N$, where  $z^\eps_n,w^\eps_n\in \mathcal{S}_{p,\kappa}(0,T)$ a.s.\  solve the following two equations, respectively:  
\begin{align*}&
\begin{cases}
&\ddd z_n^{\eps}+A_0z_n^{\eps}\dd t=  \sqrt{\eps}[B(\cdot, X^{\eps})X^{\eps}+G(\cdot, X^{\eps})+g]\one_{[0,\tau_{n,\eps}]}\dd W,\\
&z_n^{\eps}(0)=0.
\end{cases}\\
&\begin{cases}
&\ddd w^{\eps}_n+A(\cdot, u^{\eps})w^{\eps}_n\dd t=B(\cdot, u^{\eps})w^{\eps}_n\bphieps\dd t +[B(\cdot, u^{\eps})z^{\eps}_n+g^\eps+\hat{g}^\eps]\one_{[0,\tau_{n,\eps}]}\bphieps\dd t\\
&\qquad\qquad\qquad\qquad\qquad+ [(A_0-A(\cdot, u^{\eps}))z^{\eps}_n+f^{\eps}-\hat{f}^\eps]\one_{[0,\tau_{n,\eps}]}\dd t\\ 
&w^{\eps}_n(0)=0.
\end{cases}
\end{align*} 

We first construct a solution $z_n^\eps$ and derive estimates.
Take a decomposition $g=g_1+g_2$ with $g_1\in L^p(0,T,\wk;\guxB)$ and $g_2\in L^{\ptf}(0,T,\wk;\guxG)$.  
By the local boundedness of $B$  in Assumption \ref{ass:nonlinear}, the estimate
\eqref{eq: bnd FG} for $G$ on $[0,\tau_{n,\eps}]$, and the definition of $\tau_{n,\eps}$, we have for all $\eps\in(0,\eps_0)$:
\begin{align*}
&\|[B(\cdot, X^{\eps})X^{\eps}+ g_1]\one_{[0,\tau_{n,\eps}]}\|_{L^p(\Om;L^p(0,T,\wk;\guxB))} \\
&\qquad+\|[G(\cdot, X^{\eps})+g_2]\one_{[0,\tau_{n,\eps}]}\|_{L^p(\Om;L^{\ptf}(0,T,\wk;\guxG))}\leq \hat{C}_{n,T}  <\infty,
\end{align*}
with a constant $\hat{C}_{n,T}$ independent of $\eps$.  
Therefore, by the stochastic maximal $L^p(0,T,\wk;X_0)$-regularity of $A_0$  (see Definition \ref{def: SMR}) and Proposition \ref{prop:SMRtildealpha}, applied to the two parts of the inhomogeneities separately, we obtain a strong solution
$z_n^\eps\in\mathcal S_{p,\kappa}(0,T)$ a.s.\ satisfying
\begin{align*}
 \|z^\eps_n\|_{L^p(\Om;\MR_{p,\kappa}^\theta(0,T))} & \leq M_{A_0,\theta}\sqrt{\eps}\hat{C}_{n,T}.
\end{align*}  
By Chebyshev's inequality, for any $\delta>0$, we obtain 
\[ 
\P( \|z_n^\eps\|_{\MR_{p,\kappa}^\theta(0,T)} > \delta ) 
\leq \delta^{-p} \E[ \|z_n^\eps\|_{\MR_{p,\kappa}^\theta(0,T)}^p] 
\leq  \delta^{-p}{(M_{A_0,\theta} \sqrt{\eps}\hat{C}_{n,T})^p}.
\]  Consequently, for each fixed $n>N$,
\begin{equation}\label{eq: z^eps to zero}
z_n^\eps\to 0 \quad\text{in probability in }
\MR_{p,\kappa}^\theta(0,T)
\quad\text{as }\eps\downarrow0.
\end{equation} 

Next, we turn to $w_n^\eps$. Since $X^\eps,u^\eps,z_n^\eps \in E_{p,\kappa}(0,T)$ a.s., Assumption \ref{ass:nonlinear} and \eqref{eq: reg FG} imply that the   inhomogeneities in the equation for $w_n^\eps$ belong to $\fsp(0,T)$ and $\gsp(0,T)$ a.s. Since $u^\eps(\om)=u^{\Psi^\eps(\om)}$ and $\|\Psi^\eps(\om)\|_{L^2(0,T;U)}\leq K$ for a.e.\ $\om\in\Om$, Corollary \ref{cor:uniformMRconstant} applied pathwise gives a   strong solution $w_n^\eps\in\mathcal S_{p,\kappa}(0,T)$ a.s. Since $v^\eps-z_n^\eps$ and $w_n^\eps$ solve the same equation on $[0,\tau_{n,\eps}]$, the uniqueness in
Corollary \ref{cor:uniformMRconstant}, again applied pathwise,  yields 
\begin{equation}\label{eq:stopped equal2}
v^\eps=w_n^\eps+z_n^\eps
\quad\text{a.s. on }[0,\tau_{n,\eps}].
\end{equation}
Moreover,  since the constants in Corollary \ref{cor:uniformMRconstant} can be chosen
nondecreasing in $T$ and independent of $\Psi^\eps$ and $u^\eps$ for fixed $K$,  we have a.s.\ for all $t\in(0,T]$: 
\begin{align}\label{eq: MR est w^eps}
\|w_n^\eps&\|_{E_{p,\kappa}(0,t)}
+\|w^{\eps}_n\|_{\MR_{p,\kappa}^\theta(0,t)}\notag\\
&\leq  R_{T,\theta,K}\Big(\|f^\eps\one_{[0,\tau_{n,\eps}]} \|_{L^{\pf}(0,t,\wk;X_\alpha)}+\|[(A_0-A(\cdot, u^\eps))z^{\eps}_n-\hat{f}^{\eps}]\one_{[0,\tau_{n,\eps}]}\|_{L^p(0,t,\wk;X_0)}\notag\\
  & \qquad +\|g^\eps\one_{[0,\tau_{n,\eps}]}\|_{L^{\ptf}(0,t,\wk;\guxG)} +\|[B(\cdot, u^{\eps})z^{\eps}_n +\hat{g}^\eps]\one_{[0,\tau_{n,\eps}]}\|_{L^p(0,t,\wk;\guxB)}\Big).
\end{align} 
Next, we bound the terms on the right-hand side.  

From now on, let $n> N$. Define   
$$h_{n,\eps}(s)\ceqq \one_{[0,\tau_{n,\eps}]}(s)s^\kappa(1+\|X^\eps(s)\|_{X_1}^p+\|u^\eps(s)\|_{X_1}^p).$$ 
By Lemma \ref{lem:Gronwall est F}  applied pathwise on $[0,t\wedge\tau_{n,\eps}]$ and using
\eqref{eq:stopped equal2}, we obtain a.s.\ for all $t\in(0,T]$ and $\sigma>0$:
\begin{align*}
\|&f^\eps\one_{[0,\tau_{n,\eps}]}\|_{L^{\pf}(0,t,\wk;X_\alpha)}^p+\|g^\eps\one_{[0,\tau_{n,\eps}]}\|_{L^{\ptf}(0,t,\wk;\guxG)}^p\\
&\lesssim_{n,T}\sigma \|v^\eps\|_{E_{p,\kappa}(0,t\wedge \tau_{n,\eps})}^{p}+C_\sigma \int_0^t h_{n,\eps}(s)\|v^\eps\|_{E_{p,\kappa}(0,s\wedge \tau_{n,\eps})}^p\dd s\\
&\lesssim \tilde{C}_{\sigma}\|z^\eps_n\|_{E_{p,\kappa}(0,T)}^{p}(1+\|h_{n,\eps}\|_{L^1(0,T)})+\sigma \|w^\eps_n\|_{E_{p,\kappa}(0,t)}^{p}+C_\sigma \int_0^t h_{n,\eps}(s)\|w^\eps_n\|_{E_{p,\kappa}(0,s)}^p\dd s\\
&\lesssim_{n,T,\theta} \tilde{C}_{\sigma}\|z^\eps_n\|_{\MR_{p,\kappa}^{\theta}(0,T)}^{p}+\sigma \|w^\eps_n\|_{E_{p,\kappa}(0,t)}^{p}+C_\sigma \int_0^t h_{n,\eps}(s)\|w^\eps_n\|_{E_{p,\kappa}(0,s)}^p\dd s.
\end{align*} 
In the last inequality, we used \eqref{eq:cTtheta} and the following bound, which follows from the definitions of $h_{n,\eps}$ and $N$ (see \eqref{eq: def esssup N}):
\begin{equation}\label{eq: bnd h^eps}
  \sup_{\eps\in(0,\eps_0)}\esssup_{\om\in \Om}\|h_{n,\eps}\|_{L^1(0,T)}\leq \tfrac{T^{1+\kappa}}{1+\kappa}+ N^p+n^p\leq \tfrac{T^{1+\kappa}}{1+\kappa}+2n^p. 
\end{equation} 
Moreover, by Assumption \ref{ass:nonlinear}   and since $n> N$, we have a.s.\ for all $t\in(0,T]$:
\begin{align*}
\|(A_0-A(\cdot, u^\eps))z^{\eps}_n\|_{L^p(0,t,\wk;X_0)}&\leq (\|A_0\|_{\calL(X_1,X_0)}+C_{n,T})\|z^{\eps}_n\|_{L^p(0,t,\wk;X_1)} 
\lesssim_{n,T} \|z^{\eps}_n\|_{\MR_{p,\kappa}^{\theta}(0,T)},\\
\|B(\cdot, u^{\eps})z^{\eps}_n\|_{L^p(0,t,\wk;\guxB)}&\lesssim_{n,T}\|z^{\eps}_n\|_{L^p(0,t,\wk;X_1)}\leq \|z^{\eps}_n\|_{\MR_{p,\kappa}^{\theta}(0,T)},
\end{align*}
and, using Assumption \ref{ass:nonlinear}, $n> N$, \eqref{eq:stopped equal2}, \eqref{eq: bnd h^eps}, and \eqref{eq:cTtheta}, a.s. 
\begin{align*}
&\|\hat{f}^{\eps}\one_{[0,\tau_{n,\eps}]}\|_{L^p(0,t,\wk;X_0)}^p+ \|\hat{g}^{\eps}\one_{[0,\tau_{n,\eps}]}\|_{L^p(0,t, \wk; \guxB)}^p\\
&\qquad\leq 2C_{n,T}^p \int_0^t\one_{[0,\tau_{n,\eps}]}(s) s^\kappa \|v^{\eps}(s)\|_{\Xtr}^p \|X^{\eps}(s)\|_{X_1}^p \dd s \\
&\qquad\lesssim_{n,T} \|z^\eps_n\|_{E_{p,\kappa}(0,T)}^{p}\|h_{n,\eps}\|_{L^1(0,T)}+\int_0^t h_{n,\eps}(s)\|w^{\eps}_n\|_{E_{p,\kappa}(0,s)}^p\dd s\\
&\qquad\lesssim_{n,T,\theta} \|z^\eps_n\|_{\MR_{p,\kappa}^{\theta}(0,T)}^{p}+\int_0^t h_{n,\eps}(s)\|w^{\eps}_n\|_{E_{p,\kappa}(0,s)}^p\dd s.
\end{align*}  

Now we combine the estimates above with \eqref{eq: MR est w^eps} raised to the power $p$, then fix  $\sigma$ sufficiently small, and apply the (deterministic) Gr\"onwall inequality to the measurable function $t\mapsto \|w^{\eps}_n(\om)\|_{E_{p,\kappa}(0,t)}^p+\|w^{\eps}_n(\om)\|_{\MR_{p,\kappa}^\theta(0,t)}^p$  
pointwise for a.e.\ $\om\in\Om$, to find that for all $\eps\in(0,\eps_0)$, we have a.s. 
\begin{align}\label{eq: w^eps quantitative}
\|w^{\eps}_n\|_{\MR_{p,\kappa}^\theta(0,T)}^p
&\leq C \|z^{\eps}_n\|_{\MR_{p,\kappa}^{\theta}(0,T)}^p\exp(C\|h_{n,\eps}\|_{L^1(0,T)})\notag\\
&\leq C \|z^{\eps}_n\|_{\MR_{p,\kappa}^{\theta}(0,T)}^p\exp(C(\tfrac{T^{1+\kappa}}{1+\kappa}+2n^p)),
\end{align}
where $C$ is a constant depending on $T,\theta,K,$ and $n$.  Combining \eqref{eq: w^eps quantitative} with
\eqref{eq:stopped equal2}, we obtain a.s.
\[
\|v^\eps\|_{\MR_{p,\kappa}^\theta(0,\tau_{n,\eps})}
\leq C_{T,\theta,K,n}
\|z_n^\eps\|_{\MR_{p,\kappa}^\theta(0,T)}.
\]
Together with \eqref{eq: z^eps to zero}, this yields \eqref{eq: X^eps weak conv to show 2}, completing the proof.  
\end{proof}

\begin{remark}
Under the assumptions of Theorem \ref{th:stoch control},  the controlled solutions are bounded in probability as $\eps\downarrow0$, in the sense that for all $\theta\in(\frac{1+\kappa}{p},\theta_*)$,  
\[
\lim_{\gamma\to\infty}\limsup_{\eps\downarrow0}
\P\big(\|X^\eps\|_{\MR_{p,\kappa}^{\theta}(0,T)}>\gamma\big)=0.
\] 
Indeed, Theorem \ref{th:cpt sublevel} implies that $\{u^\psi:\psi\in L^2(0,T;U),\|\psi\|_{L^2(0,T;U)}\leq K\}$ is bounded in $\MR_{p,\kappa}^{\theta}(0,T)$ (by the argument in Corollary \ref{cor:uniform skeleton estimate}), so the claim follows from the triangle inequality and the convergence $X^\eps-u^\eps\to0$ in probability in $\MR_{p,\kappa}^{\theta}(0,T)$ from Theorem \ref{th:stoch control}.
In \cite{T25L2LDP}, boundedness in probability uniformly over $\eps\in(0,\eps_0)$ was one of the sufficient conditions for the LDP, see \cite[Asm.\ 2.6$(III)$, Asm.\ 5.1$(\widetilde{III})$]{T25L2LDP}.  In the present work, we avoid this assumption using the stopping-time argument at the beginning of the proof of Theorem \ref{th:stoch control}.  Using the analogous stopping-time argument, the assumptions \cite[Asm.\ 2.6$(III)$, Asm.\ 5.1$(\widetilde{III})$]{T25L2LDP} can be removed in the latter work. 
\end{remark} 

\section{Proof of the   LDP}\label{sec:main result proof}

Here we prove our main result, Theorem \ref{th:LDP abstract}, by combining the results from the previous sections with the weak convergence approach from \cite[Th.\ 4.4]{budhidupuis01}.
This approach gives sufficient conditions for the LDP. In the formulation below, we use the   adaptation  from \cite[Th.\ 3.2]{matoussi} (see also \cite[Th.\ 4.5]{LDP5}). 
For details on identifications of $U$-cylindrical Brownian motions with sequences of independent real Brownian motions,  we refer to \cite[\S1.2, App.\ B]{T25YW}. 

Fix an orthonormal basis $(e_k)_{k\in\N}$ of $U$. Below, for any $\psi\in L^2(0,T;U)$, we identify $\int_0^\cdot \psi(s)\dd s$ with $\big(\int_0^\cdot (\psi(s),e_k)_U\dd s\big)_{k\in\N} \in C([0,T];\R^\infty)$. 

\begin{proposition}[Weak convergence approach]\label{prop: weak convergence approach}
Let $(\mathcal{S},d)$ be a Polish space and let $(Y^\eps)_{\eps\in(0,\eps_0)}$ be a collection of $\mathcal{S}$-valued random variables on $(\Omega,\F,\P)$.
Let ${W}$ be a $U$-cylindrical Brownian motion, identified with a sequence of independent standard real Brownian motions $W=(\beta_k)_{k\in\N}$ for a fixed orthonormal basis $(e_k)_{k\in\N}$ for $U$.  
Suppose that for   $\eps\in[0,\eps_0)$, there exists a measurable map $\G^\eps\colon C([0,T];\R^\infty)\to\mathcal{S}$ such that:
\begin{enumerate}[label=\emph{(\roman*)},ref=\textup{(\roman*)}]
\item \label{it:suf1} $Y^\eps=\G^\eps(W(\cdot))$ a.s.\ for all $\eps\in(0,\eps_0)$,
  \item \label{it:suf2} for any $K<\infty$,  $(\psi_n)\subset L^2(0,T;U)$ with $\sup_n\|\psi_n\|_{L^2(0,T;U)}\leq K$ and $\psi\in L^2(0,T;U)$ such that $\psi_n\to \psi$ weakly in $L^2(0,T;U)$, it holds that
  \[
  \G^0\Big(\int_0^{\cdot} \psi_n(s)\dd s\Big)\to\G^0\Big(\int_0^\cdot \psi(s)\dd s\Big) \text{ in } \mathcal{S},
  \]
  \item \label{it:suf3} for any $K<\infty$ and for any family $(\Psi^\eps)_{\eps\in(0,\eps_0)}$ of predictable processes $[0,T]\times\Om\to U$ such that for all $\eps\in(0,\eps_0)$, $\|\Psi^\eps\|_{L^2(0,T;U)}\leq K$ a.s., it holds that
  \[
  d\bigg(\G^\eps\Big(W(\cdot)+\frac{1}{\sqrt{\eps}}\int_0^{\cdot} \Psi^\eps(s)\dd s\Big),\G^0\Big(\int_0^\cdot \Psi^\eps(s)\dd s\Big)\bigg)\to 0 \text{ in probability as $\eps\downarrow 0$.}
  \]
\end{enumerate}
Then $(Y^\eps)_{\eps\in(0,\eps_0)}$ satisfies the LDP on $\mathcal{S}$ as $\eps\downarrow 0$, with good rate function
\[
I(z)\coloneqq \frac{1}{2}\inf\Big\{\int_0^T\|\psi(s)\|_U^2\dd s : \psi\in L^2(0,T;U),\, z=\G^0\big(\int_0^{\cdot} \psi(s)\dd s\big)\Big\},
\]
where $\inf\varnothing\ceqq \infty$. 
\end{proposition}

\begin{proof}[Proof of Theorem \ref{th:LDP abstract}]
Existence and uniqueness of a strong $E_{p,\kappa}$-solution $Y^\eps$ to \eqref{eq:SEE} on $[0,T]$ follow from Assumption \ref{ass:glob SPDE}, and Lemma \ref{lem:reg} gives $Y^\eps\in\mathcal S_{p,\kappa}(0,T)$ a.s. 
For the LDP, it suffices to verify the weak convergence approach conditions of Proposition \ref{prop: weak convergence approach} with $\mathcal{S}\ceqq \mathcal{S}_{p,\kappa}(0,T)$. 

We  define the mapping $\mathcal{G}^0\colon C([0,T];\R^\infty)\to\mathcal{S}_{p,\kappa}(0,T)$  in terms of the skeleton equation \eqref{eq:SEE skeleton}:
  \begin{equation}\label{eq: def G^0}
  \mathcal{G}^0(\gamma)\coloneqq \begin{cases}
                    u^\psi, \quad &\text{if } \gamma=\int_0^\cdot \psi(s)\dd s, \, \psi\in L^2(0,T;U),\\
                    0, &\text{otherwise},
                    \end{cases}
  \end{equation}
where $u^\psi$ is the strong $E_{p,\kappa}$-solution to \eqref{eq:SEE skeleton} on $[0,T]$. Such $u^\psi$ exists uniquely by Assumption \ref{ass:glob skel}, and by Lemma \ref{lem:reg skel}, $u^\psi\in\mathcal{S}_{p,\kappa}(0,T)$, so $\G^0$ is well-defined. Furthermore, $\G^0$ is measurable as a consequence of Theorem \ref{th:cpt sublevel}, see the argument in \cite[Rem.\ 4.10]{LDP5}. 

By Lemma \ref{lem:wpn Xeps}, there exist measurable mappings $\G^\eps$ such that \ref{it:suf1} is valid. 
Moreover, Lemma \ref{lem:wpn Xeps} yields that  
$\mathcal{G}^\eps(W(\cdot)+\eps^{-1/2}\int_0^\cdot \bphieps\dd s)=X^\eps$ a.s., where $X^\eps$  is the unique strong solution to the stochastic control problem \eqref{eq:SEE controlled} belonging a.s.\ to $\mathcal{S}_{p,\kappa}(0,T)$.  
Now, condition \ref{it:suf3} follows  from Theorem \ref{th:stoch control}. 

Finally, condition \ref{it:suf2} is satisfied thanks to  Theorem \ref{th:cpt sublevel}. Here, we use that the reference operator $A_0$ from Assumption \ref{ass:refoperator SMR} with  stochastic maximal regularity automatically has deterministic maximal regularity by Remark \ref{rem:SMR implications}, so Assumption \ref{ass:refoperator skeleton}, which is required for Theorem \ref{th:cpt sublevel}, is satisfied. 
\end{proof}

\section{Proof of the ULDP}\label{sec:ULDP}

In this section, we prove Theorem \ref{th:ULDP abstract} using  sufficient ULDP criteria from   \cite{Salins19equivalences}. To keep track of  initial data and   stochastic controls, we write $X_x^{\eps,\Psi}$ for the strong $E_{p,\kappa}$-solution to 
\begin{equation}\label{eq:SEE XxepsPsi}
  \begin{cases} 
  &\ddd X_x^{\eps,\Psi}(t) + A(t,X_x^{\eps,\Psi}(t))X_x^{\eps,\Psi}(t)\dd t= \big(F(t,X_x^{\eps,\Psi}(t))+f(t)\big)\dd t \\
&\qquad\qquad\qquad\qquad\qquad\qquad\qquad\qquad +\big[B(t,X_x^{\eps,\Psi}(t))X_x^{\eps,\Psi}(t)+G(t,X_x^{\eps,\Psi}(t))+g(t)\big]\Psi(t)\dd t\\
&\;\qquad\qquad\qquad\qquad\qquad\qquad\qquad\qquad + \sqrt{\eps}\big[B(t,X_x^{\eps,\Psi}(t))X_x^{\eps,\Psi}(t)+G(t,X_x^{\eps,\Psi}(t))+g(t)\big]\dd W(t),\\
&X_x^{\eps,\Psi}(0)=x.
  \end{cases}
\end{equation} 
Note that in the notation of Sections \ref{sec:intro}--\ref{sec:main result proof}, we have for fixed $x$: 
$$X_x^{\eps,0}=Y^\eps,\qquad X_x^{0,\psi}=u^\psi,\qquad  X_x^{\eps,\bphieps}=X^\eps.$$ 
Let $\A_K$ be as in Theorem \ref{th:stoch control unif} below. 
For the ULDP, essentially, all we need to prove is an  analog of Theorem \ref{th:stoch control} with uniformity over initial data, namely, that  for all $K,\delta\in( 0,\infty)$:
\begin{equation}\label{eq:ULDP cond}
\lim_{\eps\downarrow 0}\sup_{x\in D }\sup_{\Psi\in\A_K}\P(d(X_x^{\eps,\Psi},X_x^{0,\Psi})>\delta)=0. 
\end{equation}  

We now prove this convergence under the conditions of Theorem \ref{th:ULDP abstract}, by reusing the estimates from the proof of Theorem \ref{th:stoch control}.

\begin{theorem}\label{th:stoch control unif}
Let $D\subset\Opk$. Suppose that Assumptions    \ref{ass:Av maxreg2}, \ref{ass:refoperator SMR}, \ref{ass:skel unif}, and \ref{ass:MR unif} hold. Suppose that  there exists an $\eps_0>0$ such that Assumption \ref{ass:glob SPDE} holds with this $\eps_0$ for every $x\in D$. 
 
Let $T,K>0$ and let 
\[
\mathcal{A}_K\ceqq \{\Psi\col [0,T]\times \Om\to U : \Psi \text{ is predictable and } \|\Psi\|_{L^2(0,T;U)}\leq K\text{ a.s.}\}. 
\]

Then, for all $x\in D, \eps\in[0,\eps_0),$ and $\Psi\in \mathcal{A}_K$, there exists a  unique strong $E_{p,\kappa}$-solution  $X_x^{\eps,\Psi}$  to  \eqref{eq:SEE XxepsPsi} on $[0,T]$, and $X_x^{\eps,\Psi}\in\mathcal{S}_{p,\kappa}(0,T)$ a.s. 

Furthermore, in the metric $d$ on $\mathcal{S}_{p,\kappa}(0,T)$ defined in \eqref{eq:S metric}, the convergence in \eqref{eq:ULDP cond} holds  for all $K,\delta\in( 0,\infty)$. 
\end{theorem}
\begin{proof}
Note that existence and uniqueness of $X_x^{\eps,\Psi}$ as stated follow from Assumption \ref{ass:skel unif}, Lemma \ref{lem:reg skel}, and Remark \ref{rem:adapted} if $\eps=0$, and from Lemma \ref{lem:wpn Xeps}  if $\eps>0$. 

Now, we closely follow the proof of Theorem \ref{th:stoch control}, in which we replace  $u^\eps$   by $X_x^{0,\Psi}$,  $X^\eps$   by $X_x^{\eps,\Psi}$, and $\Psi^\eps$   by arbitrary $\Psi\in\mathcal{A}_K$. To prove the convergence, recalling \eqref{eq:S metric}, it suffices to prove that for any $\theta\in(\frac{1+\kappa}{p},\theta_*)$ and $\delta>0$, 
  \[ 
\lim_{\eps\downarrow0}\sup_{x\in D}\sup_{\Psi\in \mathcal{A}_K}\P(\|X_x^{\eps,\Psi}-X_x^{0,\Psi}\|_{\MR_{p,\kappa}^{\theta}(0,T)}>\delta)=0, 
\] 
with $\theta_*\ceqq (\tfrac12-\tilde\alpha)\wedge (1-\alpha)$ and $\MR_{p,\kappa}^{\theta}(0,T)$ defined in \eqref{eq:MRpkappatheta}.

By Assumption \ref{ass:skel unif} applied pointwise in $\om\in\Om$, we have
\begin{align*} 
N\ceqq \sup_{x\in D}\sup_{\Psi\in \mathcal{A}_K}\esssup_{\om\in\Om}\|X^{0,\Psi}_x (\om)\|_{E_{p,\kappa}(0,T)}\leq N_{D,T,K}<\infty. 
\end{align*}
For $\eps\in(0,\eps_0)$ and $n\in\N$, we define the following set and stopping time: 
\begin{align*}
&\Om_{n,\eps,x,\Psi} \ceqq \{\|X_x^{\eps,\Psi}\|_{E_{p,\kappa}(0,T)}< n\},\quad 
 \tau_{n,\eps,x,\Psi} \ceqq \inf\{t\in(0,T]:\|X_x^{\eps,\Psi}\|_{E_{p,\kappa}(0,t)}\geq n\}\wedge T.
\end{align*}  

Put $v_x^{\eps,\Psi}\ceqq X_x^{\eps,\Psi}- X_x^{0,\Psi}$. By \eqref{eq:diff prob}--\eqref{eq:complement prob},  it suffices to show that for all $\delta>0$ and $n>N$:
\begin{equation}\label{eq: X^eps weak conv to show 2 unif}
  \lim_{\eps\downarrow 0}\sup_{x\in D}\sup_{\Psi\in\mathcal{A}_K}\P(\|v_x^{\eps,\Psi}\|_{\MR_{p,\kappa}^{\theta}(0,\tau_{n,\eps,x,\Psi})}>\delta)=0.
\end{equation}  

Fix $n>N$. Making the substitutions indicated above, the proof of Theorem \ref{th:stoch control} gives $v_x^{\eps,\Psi}=w_{n,x}^{\eps,\Psi}+z_{n,x}^{\eps,\Psi}$ a.s.\ on $[0,\tau_{n,\eps,x,\Psi}]$, where the terms on the right-hand side solve 
\begin{align*} 
&\begin{cases}
&\ddd z^{\eps,\Psi}_{n,x}+A_0z^{\eps,\Psi}_{n,x}\dd t=  \sqrt{\eps}[B(\cdot, X_x^{\eps,\Psi})X_x^{\eps,\Psi}+G(\cdot, X_x^{\eps,\Psi})+g]\one_{[0,\tau_{n,\eps,x,\Psi}]}\dd W,\\
&z^{\eps,\Psi}_{n,x}(0)=0, 
\end{cases}\\
&\begin{cases}
&\ddd w^{\eps,\Psi}_{n,x}+A(\cdot, X_x^{0,\Psi})w^{\eps,\Psi}_{n,x}\dd t=B(\cdot, X_x^{0,\Psi})w^{\eps,\Psi}_{n,x}\Psi\dd t \\
&\qquad\qquad\qquad\qquad\qquad\qquad\quad +[B(\cdot, X_x^{0,\Psi})z_{n,x}^{\eps,\Psi}+g^{\eps,\Psi}_{x}+\hat{g}^{\eps,\Psi}_{x}]\one_{[0,\tau_{n,\eps,x,\Psi}]}\Psi\dd t\\
&\qquad\qquad\qquad\qquad\qquad\qquad\qquad + [(A_0-A(\cdot, X_x^{0,\Psi}))z_{n,x}^{\eps,\Psi}+f^{\eps,\Psi}_{x}-\hat{f}^{\eps,\Psi}_{x}]\one_{[0,\tau_{n,\eps,x,\Psi}]}\dd t,\\ 
&w^{\eps,\Psi}_{n,x}(0)=0 
\end{cases}
\end{align*}
on $[0,T]$, with
\begin{align*}
&f^{\eps,\Psi}_{x}\ceqq  F(\cdot, X_x^{\eps,\Psi})-F(\cdot, X_x^{0,\Psi}),\quad \hat{f}^{\eps,\Psi}_{x}\ceqq  (A(\cdot, X_x^{\eps,\Psi})-A(\cdot, X_x^{0,\Psi}))X_x^{\eps,\Psi},\\ 
&g^{\eps,\Psi}_{x}\ceqq G(\cdot, X_x^{\eps,\Psi})-G(\cdot, X_x^{0,\Psi}), \quad \hat{g}^{\eps,\Psi}_{x}\ceqq (B(\cdot, X_x^{\eps,\Psi})-B(\cdot, X_x^{0,\Psi}))X_x^{\eps,\Psi}.
\end{align*}  
Note that $v_x^{\eps,\Psi}, w_{n,x}^{\eps,\Psi},$ and $z_{n,x}^{\eps,\Psi}$ all have zero initial data, and their dependence on $x$ is only through the terms $X_x^{0,\Psi},X_x^{\eps,\Psi}$ appearing in the coefficients and stopping times. 

Since $\|X_x^{\eps,\Psi}\|_{E_{p,\kappa}(0,\tau_{n,\eps,x,\Psi})}\leq n$ a.s., the stochastic maximal regularity estimate for $A_0$ (and Proposition \ref{prop:SMRtildealpha}) used in the proof of Theorem \ref{th:stoch control} gives
\[
\sup_{x\in D}\sup_{\Psi\in\mathcal A_K}
\|z_{n,x}^{\eps,\Psi}\|_{L^p(\Om;\MR_{p,\kappa}^{\theta}(0,T))}
\leq M_{A_0,\theta}\hat C_{n,T}\sqrt{\eps}.
\]
Here $\hat C_{n,T}$ is independent of $x,\Psi$, and $\eps$, by the
local boundedness of $B$ and \eqref{eq: bnd FG} for $G$.

For the estimate of $w_{n,x}^{\eps,\Psi}$, we apply Proposition \ref{prop:maxreg}  pathwise with
\[
  \bar A=A(\cdot,X_x^{0,\Psi}),\qquad
  \bar B=B(\cdot,X_x^{0,\Psi}).
\] 
Since $\Psi\in\A_K$, we have
$X_x^{0,\Psi}(\om)=u_x^{\Psi(\cdot,\om)}$ and
$\|\Psi(\cdot,\om)\|_{L^2(0,T;U)}\leq K$
for a.e.\ $\om\in\Om$. Hence, by Assumption \ref{ass:MR unif},
\[
    M_{p,\kappa,\bar A}(0,T)\leq \Lambda_{D,T,K}
    \qquad\text{a.s.}
\]
Moreover, the operator norms of $\bar A$ and $\bar B$ on $[0,T]$ are bounded by $C_{n,T}$ by Assumption \ref{ass:nonlinear}. 
Together with $\|\Psi\|_{L^2(0,T;U)}\leq K$ a.s.,  by Proposition \ref{prop:maxreg}, these bounds give a linear estimate with a constant independent of $x\in D$ and $\Psi\in\mathcal A_K$. 
The Gr\"onwall estimate in the proof of Theorem \ref{th:stoch control} gives a.s.
\[
\|w_{n,x}^{\eps,\Psi}\|_{\MR_{p,\kappa}^{\theta}(0,T)}^p
\leq C\exp \Big(C\big(\tfrac{T^{1+\kappa}}{1+\kappa}+2n^p\big)\Big)
     \|z_{n,x}^{\eps,\Psi}\|_{\MR_{p,\kappa}^{\theta}(0,T)}^p ,
\]
where $C$ may depend on $T,\theta,K$, and $n$, but is independent of $x,\Psi$, and $\eps$.

Since $v_x^{\eps,\Psi}=w_{n,x}^{\eps,\Psi}+z_{n,x}^{\eps,\Psi}$ on $[0,\tau_{n,\eps,x,\Psi}]$, Chebyshev's inequality and the two estimates above give  for every $\delta>0$:
\[
\sup_{x\in D}\sup_{\Psi\in\mathcal A_K}\P \big(\|v_x^{\eps,\Psi}\|_{\MR_{p,\kappa}^{\theta}(0,\tau_{n,\eps,x,\Psi})}
          >\delta\big) \to 0
\qquad\text{as }\eps\downarrow0.
\]
This proves \eqref{eq: X^eps weak conv to show 2 unif} and completes the proof.  
\end{proof} 

Combining the result above with results from \cite{Salins19equivalences}, we now prove the main result.

\begin{proof}[{Proof of Theorem \ref{th:ULDP abstract}}]
Recall that $\mathcal{S}_{p,\kappa}(0,T)$ is Polish. 
By Lemma \ref{lem:wpn Xeps}  applied for each fixed $x\in D$, there exist measurable mappings $\G_x^\eps$ such that $\G_x^\eps(W+\eps^{-1/2}\int_0^\cdot \Psi(s)\dd s)=X_x^{\eps,\Psi}$ a.s.\ for $\Psi\in\A_K$. Moreover, as in the proof of Theorem \ref{th:LDP abstract}, we let  
$\G_x^0(\int_0^\cdot\psi(s)\dd s)=X_x^{0,\psi}=u^\psi_x$. 

Now, due to \cite[Th.\ 2.10, Th.\ 2.13]{Salins19equivalences}, the ULDP  stated in Theorem  \ref{th:ULDP abstract} holds if \eqref{eq:ULDP cond} is satisfied   for all $K,\delta\in( 0,\infty)$, and this convergence was exactly proved in Theorem \ref{th:stoch control unif}.

Finally, goodness of each rate function $I_x$ holds by Theorem \ref{th:cpt sublevel} and since closed balls in $L^2(0,T;U)$ are weakly compact and metrizable. 
\end{proof}

\section{Criteria for global well-posedness and uniform bounds for skeleton equations}\label{sec:applicationtools}

Below Theorem \ref{th:LDP abstract}, we already gave references to papers that can be used to verify global well-posedness of the small-noise SPDE (Assumption \ref{ass:glob SPDE}). 
In this section, we provide tools for the verification of global well-posedness of the skeleton equation (Assumption \ref{ass:glob skel}), as is required when applying Theorem \ref{th:LDP abstract} to specific equations.   
In particular, these will be used when we apply our results to reaction-diffusion equations in a follow-up paper.

\subsection{Local well-posedness and maximal solution}\label{ss:loc skel}

Let us recall the skeleton equation \eqref{eq:SEE skeleton}: 
\begin{equation*}
\begin{cases}
& u'(t) +A(t,u(t))u(t) = F(t,u(t))+f(t)+ \big[B(t,u(t))u(t)+G(t,u(t))+g(t)\big]\psi(t),\\
&u(0)=x.\tag{\ref{eq:SEE skeleton}}
\end{cases}
\end{equation*}
In an accompanying paper \cite{TV26NonlSkel}, we studied a class of equations that contains the skeleton equation \eqref{eq:SEE skeleton} as its model example, by taking $\gamma=1/2$ and $b(t)=\|\psi(t)\|_U$ therein. 

To connect to \cite{TV26NonlSkel}, let $(B,G,f,g)$ be as in Assumption  \ref{ass:nonlinear} and let $\psi\in L^2_\loc(\R_+;U)$. Our current nonlinearities $A$ and $F$ are the same as in \cite{TV26NonlSkel}. The other two nonlinearities (called $B$ and $G$ in \cite{TV26NonlSkel}) are taken as $v\mapsto -B(\cdot, u)v\psi$ and $G(\cdot, u) \psi$. The inhomogeneity (called $f$ in \cite{TV26NonlSkel}) is taken as $f+g \psi$. It is straightforward to check that Assumption \ref{ass:nonlinear} provides the required conditions of \cite[Asm.\ 3.1]{TV26NonlSkel} with these choices.

We need the following definition.

\begin{definition}[Maximal $E_{p,\kappa}$-solution]\label{def: maximal Epkappa sol}
Let Assumption \ref{ass:nonlinear} hold.   
Let $\psi\in L^2_\loc(\R_+;U)$, $T_*\in(0,\infty]$, and $u_*\col [0,T_*)\to X_0$. Then $(u_*,T_*)$ is called a maximal $E_{p,\kappa}$-solution to \eqref{eq:SEE skeleton} if 
\begin{enumerate}
  \item\label{it:maxsol1} for all $T_0\in(0,T_*)$, $u_*|_{[0,T_0]}$ is a 
  strong $E_{p,\kappa}$-solution to \eqref{eq:SEE skeleton} on $[0,T_0]$,
  \item\label{it:maxsol2} for any $T_1\in(0,\infty)$ and for any $u$ such that for every $T_0 \in (0,T_1)$, $u|_{[0,T_0]}$ is a strong $E_{p,\kappa}$-solution to \eqref{eq:SEE skeleton} on $[0,T_0]$, it holds that $T_1\leq T_*$ and $u=u_*$ on $[0,T_1)$.
\end{enumerate}
\end{definition}

We note that maximal $E_{p,\kappa}$-solutions to \eqref{eq:SEE skeleton} are unique by combining their two properties.

Next, we state a special case of our local well-posedness theorem and related results in \cite{TV26NonlSkel}. The statement of the theorem below follows from \cite[Th.\ 3.7, Rem.\ 3.8, Th.\ 4.4, Th.\ 5.1, Rem.\ 5.2]{TV26NonlSkel} and the above choices. 
 
\begin{theorem}[{Local well-posedness and regularization}]\label{th: loc well-posedness nonlinear}
Let Assumptions  \ref{ass:nonlinear} and \ref{ass:refoperator skeleton} hold and let $\psi\in L^2_\loc(\R_+;U)$.  
Suppose that for all $v\in\Opk$, $A(\cdot,v)$ satisfies Assumption \ref{ass:Atime-dep} with $s=0$.

Then, the following assertions hold. 
\begin{enumerate}
\item For every initial datum $x\in\Opk$, the skeleton equation \eqref{eq:SEE skeleton}  has a unique maximal $E_{p,\kappa}$-solution $(u,T_*)$. 
\item For any $T\in (0,T_*)$, one has $u\in\mathcal{S}_{p,\kappa}(0,T)$, where the latter space is defined in \eqref{eq: def S 0T}.  
\item Suppose additionally that $f=g=0$ and that for all $v\in\Opk$, $r\in[p,\infty)$ and $T\in(0,\infty)$, $A(\cdot,v)$ has maximal $L^r(0,T,w_\kappa;X_0)$-regularity.
Then 
\begin{alignat*}{2}
u&\in H_{\rm loc}^{\theta,r}((0,T_*);X_{1-\theta}),
  &&\qquad \theta\in[0,1/2],\, r\in[p,\infty),\\
u&\in C_{\rm loc}^{\theta-\varepsilon}((0,T_*);X_{1-\theta}),
  &&\qquad 0<\varepsilon<\theta\leq 1/2.
\end{alignat*}
\end{enumerate}
\end{theorem} 

The local $\mathcal{S}_{p,\kappa}$-regularity of $u$ stated above follows   from  Lemma \ref{lem:reg skel} applied on $[0,T]\subset [0,T_*)$.

\begin{remark}[A common local existence time for bounded controls]
\label{rem:skel uniform local time}
In the setting of Theorem \ref{th: loc well-posedness nonlinear}, fix
$x\in\Opk$ and $T_0,K>0$. There exists $T_K=T_K(x,T_0,K)\in(0,T_0]$
such that, for every $\psi\in L^2(0,T_0;U)$ with
$\|\psi\|_{L^2(0,T_0;U)}\leq K$, the skeleton equation with initial
value $x$ has a unique strong $E_{p,\kappa}$-solution on $[0,T_K]$.
This follows from \cite[Th.\ 3.7(3)]{TV26NonlSkel} with
$\gamma=\tfrac12$ and $b(t)=\|\psi(t)\|_U$.
\end{remark}

\subsection{{Sufficient conditions for global well-posedness of the skeleton equation}}

As announced in Section \ref{sec:LDP abstract}, one can give criteria for global well-posedness which can then replace Assumption \ref{ass:glob skel}. Using the local well-posedness result and the blow-up criteria proved in \cite{TV26NonlSkel}, under a very mild condition, it suffices to prove only an a priori estimate.  

The following assumption will be used in the next proposition.   
\begin{assumption}[Uniformity of $A$ under time shifts]\label{ass:uniform constants} 
Let $p\in(1,\infty)$ and $\kappa\in[0,p-1)$. Assumption \ref{ass:Atime-dep} holds for all $s\in[0,\infty)$, and we assume that the corresponding maximal regularity constants satisfy 
\[
\sup_{s\in [0,T)} {M}_{p,\kappa,A}(s,T)<\infty, \ \ \  T>0. 
\]   
\end{assumption}  

The next result is an immediate consequence of \cite[Th.\ 4.9(1), Th.\ 4.8(1)]{TV26NonlSkel}. 
\begin{proposition}[Sufficient condition for global well-posedness in the semilinear case]\label{prop:onlyaprioricrit} 
Let Assumptions \ref{ass:nonlinear} and \ref{ass:refoperator skeleton} hold and let $\Opk=\Xtr$.  Assume that \eqref{eq:SEE skeleton} is semilinear in $A$, i.e.  $A(t,y)=A(t)$, and $A$ satisfies Assumption \ref{ass:uniform constants}. 
Let $\psi\in L^2_\loc(\R_+;U)$ and let $(u,T_*)$ be the maximal $E_{p,\kappa}$-solution to the skeleton equation \eqref{eq:SEE skeleton} given by 
Theorem \ref{th: loc well-posedness nonlinear}. 

Then, the following assertions hold.
\begin{enumerate}
\item  If $T_*<\infty$, then for all $s\in [0,T_*)$, \[\|u\|_{L^p(s,T_*;X_{1-\frac{\kappa}{p}})}
   +\sup_{t\in[s,T_*)}\|u(t)\|_{\Xtr}=\infty \qquad  \text{{(critical case)}}.\]
\item If $T_*<\infty$ and \eqref{eq: subcriticalF} and \eqref{eq: subcriticalG} hold with strict inequalities, then for all $s\in [0,T_*)$, \[\sup_{t\in[s,T_*)}\|u(t)\|_{\Xtr}=\infty \qquad  \qquad \qquad \qquad  \qquad  \text{{(subcritical case)}}.\]
\end{enumerate}
\end{proposition} 
The above criteria give a way to establish global existence. Indeed, to prove that $T_*=\infty$, it suffices to assume that $T_*<\infty$ and use  the
concrete PDE at hand to derive an a priori bound for the relevant norms on $(s,T_*)$ for some $s\in(0,T_*)$. If this can be done for every $\psi\in L^2_{\loc}(\R_+;U)$, then one can conclude that Assumption \ref{ass:glob skel} is satisfied.
 
The following extension  of Proposition  \ref{prop:onlyaprioricrit} to quasilinear equations also holds due to \cite[Th.\ 4.8(1), Th.\ 4.9(1)]{TV26NonlSkel}.  

\begin{remark}[{Sufficient conditions for Assumption  \ref{ass:glob skel}, quasilinear case}]\label{rem:onlyaprioriquasi} 

Proposition \ref{prop:onlyaprioricrit} extends to the quasilinear case under the same assumptions, with the following modification. We allow $A(t,y)$ to depend on $y$ and impose the following.    
\begin{itemize}
\item For all $v\in L^\infty(\R_+;\Xtr)$, $A(\cdot,v(\cdot))$ satisfies Assumption \ref{ass:uniform constants} (with constants that may depend on $v$).   
\end{itemize}
\end{remark}

\begin{remark}
In \cite{TV26NonlSkel}, several other blow-up criteria are discussed. For instance, again with  $\Opk = \Xtr$, $T_*<\infty$ implies that $\lim_{t\uparrow T_*} u(t)$ does not exist in $\Xtr$. It also implies that $\sup_{T\in(0,T_*)}\|u\|_{E_{p,\kappa}(0,T)} = \infty$. See \cite[Cor.\ 4.6, Th.\ 4.7]{TV26NonlSkel}. 
\end{remark}

If $\Opk\subsetneq\Xtr$, the norm-blow-up criteria in the   remarks above remain valid  when assuming additionally that $\overline{u((0,T_*))}^{\,\Xtrzero}\subset \Opk$, and restricting to $\Opk$-valued paths $v$ in Remark \ref{rem:onlyaprioriquasi}.

\subsection{Sufficient conditions for uniform skeleton estimates}
\label{ss:quantitative skeleton} 

In this subsection, we give sufficient conditions for Assumptions \ref{ass:skel unif} and \ref{ass:MR unif} in terms of weaker a priori estimates for the skeleton solutions. We first consider the semilinear case where $A(t,y)=A(t)$. In Remark \ref{rem:quant trace quasilinear II}, we discuss extensions to the quasilinear case.

The following proposition follows by taking $\tau=0$ in \cite[Th.\ 4.9]{TV26NonlSkel} for the general case, including the critical case, and in \cite[Th.\ 4.8]{TV26NonlSkel} for the subcritical case.

\begin{proposition}[Uniform estimates for semilinear skeleton equations]
\label{prop:quant trace II}
Let Assumptions \ref{ass:nonlinear} and \ref{ass:refoperator skeleton}
hold with $\Opk=\Xtr$ and let $D\subset\Xtr$ be bounded.
Suppose that \eqref{eq:SEE skeleton} is semilinear in $A$, i.e.\
$A(t,y)=A(t)$, and that $A$ satisfies
Assumption \ref{ass:uniform constants}.
For $x\in D$ and $\psi\in L^2_\loc(\R_+;U)$, let $(u,T_*)$ be the
maximal $E_{p,\kappa}$-solution to \eqref{eq:SEE skeleton} given by
Theorem \ref{th: loc well-posedness nonlinear}.

Suppose that for all $T_0,K>0$ there exists
$\tilde\Theta_{D,T_0,K}>0$ such that for all $x\in D$ and
$\psi\in L^2_\loc(\R_+;U)$ with $\|\psi\|_{L^2(0,T_0;U)}\leq K$,
\begin{equation}\label{eq:asm theta}
 \sup_{r\in[0,t]}\|u(r)\|_{\Xtr}
 +\|u\|_{L^p(0,t;X_{1-\frac{\kappa}{p}})}
 \leq\tilde\Theta_{D,T_0,K},
 \qquad t\in(0,T_0\wedge T_*).
\end{equation}
If \eqref{eq: subcriticalF} and \eqref{eq: subcriticalG} hold
with strict inequalities, it suffices to assume instead that
\begin{equation}\label{eq:asm theta sub}
 \sup_{r\in[0,t]}\|u(r)\|_{\Xtr}
 \leq\tilde\Theta_{D,T_0,K},
 \qquad t\in(0,T_0\wedge T_*).
\end{equation}

Then, for every $T_0,K>0$, $x\in D$ and $\psi\in L^2(0,T_0;U)$
with $\|\psi\|_{L^2(0,T_0;U)}\leq K$, there exists a unique strong
$E_{p,\kappa}$-solution $u_x^\psi$ on $[0,T_0]$ satisfying
\[
 \|u_x^\psi\|_{E_{p,\kappa}(0,T_0)}\leq N_{D,T_0,K},
\]
with $N_{D,T_0,K}$ independent of $x$ and $\psi$.
In particular, Assumptions \ref{ass:skel unif} and \ref{ass:MR unif} hold.
\end{proposition}

In the subcritical case, under additional assumptions, we can further reduce the verification of Assumption \ref{ass:skel unif}
to proving a uniform trace estimate away from the initial time.
This is advantageous in applications, since one can then exploit instantaneous regularization.

Before we state this reduction in Proposition \ref{prop:quant trace positive II}, we first recall \cite[Prop.\ 3.16]{TV26NonlSkel}
for the skeleton equation \eqref{eq:SEE skeleton}, which gives a uniform local estimate for bounded sets of initial data and controls.

We note that if $D\subset\Opk$ were compact in $\Xtr$, then \cite[Th.\ 3.7(3)]{TV26NonlSkel} and a finite covering
argument already give a common local existence time and the uniform estimate~\eqref{eq:local quant}, even in the critical case and without the stronger estimates~\eqref{eq:AB subcrit II}. However, below, $D$ is merely bounded.

\begin{proposition}[Uniform local estimates in the subcritical case]
\label{prop:loc wpn subcritical II}
Let Assumptions \ref{ass:nonlinear}, \ref{ass:Av maxreg2} and
\ref{ass:refoperator skeleton} hold with $\Opk=\Xtr$ and let
$D\subset\Xtr$ be bounded.
Suppose that \eqref{eq: subcriticalF} and \eqref{eq: subcriticalG}
hold with strict inequalities and that for some
$\eta\in[0,1-\frac{1+\kappa}{p})$, the local Lipschitz estimates
in \eqref{eq: loc lip cond AB} hold in the stronger form
\begin{equation}\label{eq:AB subcrit II}
\begin{aligned}
 \|A(t,y)-A(t,z)\|_{\calL(X_1,X_0)}
 &\leq C_{m,T}\|y-z\|_{X_\eta},\\
 \|B(t,y)-B(t,z)\|_{\calL(X_1,\guxB)}
 &\leq C_{m,T}\|y-z\|_{X_\eta}
\end{aligned}
\end{equation}
for all $m,T>0$, $t\in[0,T]$ and $y,z\in\Xtr$ with
$\|y\|_{\Xtr},\|z\|_{\Xtr}\leq m$.
Finally, suppose that
\begin{equation}\label{eq:frozen MR II}
 \sup_{y\in\Xtr,\,\|y\|_{\Xtr}\leq m}
 M_{p,\kappa,A(\cdot,y)}(0,T)<\infty,\qquad m,T>0.
\end{equation}

Then, for all $T_0,K>0$, there exist $T=T_{D,T_0,K}\in(0,T_0]$
and $C_{D,T_0,K}>0$ such that for every $x\in D$ and
$\psi\in L^2(0,T_0;U)$ with $\|\psi\|_{L^2(0,T_0;U)}\leq K$,
\eqref{eq:SEE skeleton} has a unique strong $E_{p,\kappa}$-solution
$u_x^\psi$ on $[0,T]$, and
\begin{equation}\label{eq:local quant}
 \|u_x^\psi\|_{E_{p,\kappa}(0,T)}
 +\|(u_x^\psi)'\|_{L_+(0,T)}\leq C_{D,T_0,K},
\end{equation}
where  $$
 L_+(0,T)\ceqq L^p(0,T,\wk;X_0)+L^{\pf}(0,T,\wk;X_\alpha)+L^q(0,T,\wkqp;X_{\nicefrac12})
  +L^{\tilde q}(0,T,\wktqtp;X_{\nicefrac12+\tilde\alpha}) $$
with $\frac1q=\frac1p+\frac12$ and
$\frac1{\tilde q}=\frac1{\ptf}+\frac12$.
\end{proposition}

Combining the local estimate \eqref{eq:local quant} with the estimate \eqref{eq:asm theta positive} below gives \eqref{eq:asm theta sub}. Hence, the following result follows from Proposition \ref{prop:quant trace II}.

\begin{proposition}[Reduction to estimates at positive times in the subcritical case]\label{prop:quant trace positive II}
Let Assumptions \ref{ass:nonlinear} and \ref{ass:refoperator skeleton}
hold with $\Opk=\Xtr$ and let $D\subset\Xtr$ be bounded.
Suppose that \eqref{eq:SEE skeleton} is semilinear in $A$, i.e.\ $A(t,y)=A(t)$, and that $A$ satisfies Assumption \ref{ass:uniform constants}.
Suppose that \eqref{eq: subcriticalF} and \eqref{eq: subcriticalG} hold with strict inequalities and that $B$ satisfies the second
estimate in \eqref{eq:AB subcrit II} for some $\eta\in[0,1-\frac{1+\kappa}{p})$. 
This last condition is automatic if $B$ is also independent of the state.

For each $T_0,K>0$, let $T=T_{D,T_0,K}$ be the local existence time from Proposition \ref{prop:loc wpn subcritical II}.
Suppose that for each such $T_0,K$ there exist $\tau\in(0,T)$ and $\tilde\Theta_{D,T_0,K}>0$ such that for every $x\in D$ and
$\psi\in L^2_\loc(\R_+;U)$ with $\|\psi\|_{L^2(0,T_0;U)}\leq K$, the maximal solution $(u,T_*)$ of Theorem \ref{th: loc well-posedness nonlinear} satisfies
\begin{equation}\label{eq:asm theta positive}
 \sup_{r\in[\tau,t]}\|u(r)\|_{\Xtr}
 \leq\tilde\Theta_{D,T_0,K},
 \qquad t\in(\tau,T_0\wedge T_*).
\end{equation}

Then, the conclusion of Proposition \ref{prop:quant trace II} holds.
In particular, Assumptions \ref{ass:skel unif} and \ref{ass:MR unif} hold.
\end{proposition}

\begin{remark}[Extensions to the quasilinear case]
\label{rem:quant trace quasilinear II}
Let $\Opk\subset\Xtr$ and let $D\subset\Opk$ be bounded.
Suppose that for every $x\in D$ and $\psi\in L^2_\loc(\R_+;U)$, the maximal solution $(u,T_*)$ satisfies $\overline{u((0,T_*))}^{\,\Xtrzero}\subset\Opk$.
This condition is automatic if $\Opk=\Xtr$.

In this setting, Propositions \ref{prop:quant trace II} and \ref{prop:quant trace positive II} extend to the quasilinear case, under the  assumption 
that for all $v\in \Gamma\ceqq \{\tilde v\in L^\infty(\R_+;\Xtr):\tilde v(t)\in\Opk\text{ for a.e.\ }t\in\R_+\}$, $A(\cdot,v(\cdot))$ satisfies
Assumption \ref{ass:uniform constants}, and that for all $m,T>0$,
\begin{equation}\label{eq:path MR II}
 \sup_{v\in\Gamma,\,\|v\|_{L^\infty(\R_+;\Xtr)}\leq m\,}
 \ \sup_{0\leq s<T} M_{p,\kappa,A(\cdot,v(\cdot))}(s,T)<\infty.
\end{equation} 
For Proposition \ref{prop:quant trace positive II}, suppose in addition that a common local existence time $T\in(0,T_0]$
and a uniform bound in $E_{p,\kappa}(0,T)$ are available.
If $\Opk=\Xtr$, this follows from Proposition \ref{prop:loc wpn subcritical II} provided that \eqref{eq:AB subcrit II} holds, since taking constant paths gives Assumption \ref{ass:Av maxreg2} and \eqref{eq:frozen MR II}. 

Under the above assumptions, \cite[Th.\ 4.8, Th.\ 4.9]{TV26NonlSkel} apply with $\tau=0$ as in the semilinear case, yielding Assumption \ref{ass:skel unif}. 
Extending each $u_x^\psi$ constantly after $T_0$ and applying \eqref{eq:path MR II} with $m=1+N_{D,T_0,K}$ and $s=0$ then gives Assumption \ref{ass:MR unif}. 
\end{remark}

\begin{remark}[Uniform maximal regularity along skeleton solutions]
\label{rem:MR along skeletons}
For later use, we note that if Assumptions \ref{ass:Av maxreg2} and \ref{ass:skel unif} have already been verified, then \eqref{eq:frozen MR II} and the first estimate in \eqref{eq:AB subcrit II}, both restricted to $\Opk$, suffice for Assumption \ref{ass:MR unif}. This is also true in the critical case. 

To see this, we use Remark \ref{rem:MR lem family}. Fix $T,K>0$.  
By Assumption \ref{ass:skel unif}, we can pick an $n>0$ such
that $\|u_x^\psi\|_{C([0,T];\Xtr)}\leq n$ for all $x\in D$
and $\psi\in S_K$. Hence, by \eqref{eq:frozen MR II},
\[
 M\ceqq \sup_{x\in D,\,\psi\in S_K}\sup_{s\in[0,T]}
 M_{p,\kappa,A(\cdot,u_x^\psi(s))}(0,T)
 \leq\sup_{y\in\Opk,\,\|y\|_{\Xtr}\leq n}
 M_{p,\kappa,A(\cdot,y)}(0,T)<\infty.
\]
Furthermore, by Assumption \ref{ass:skel unif}, \eqref{eq: growth bnd AB}, \eqref{eq: bnd FG}, and H\"older's inequality, $\{(u_x^\psi)':x\in D, \psi\in S_K\}$ is uniformly bounded in $L_+(0,T)$. Applying the increment estimate \cite[(3.39)]{TV26NonlSkel} on shifted intervals, observing that $(r-s)^\nu\leq r^\nu$ for all weight exponents $\nu$ involved, we obtain 
\[
 \|u_x^\psi(t)-u_x^\psi(s)\|_{X_\eta}\leq C_{D,T,K}|t-s|^\omega,
 \qquad 0\leq s<t\leq T,\quad t-s\leq1,
\] for some $\omega>0$. 
Combining this estimate with the first estimate in \eqref{eq:AB subcrit II}, it suffices to choose
$\delta\in(0,1]$ in Remark \ref{rem:MR lem family} such that $MC_{n,T}C_{D,T,K}\delta^\omega\leq\tfrac12$.
Since $n,M,$ and $\delta$ can be chosen independently of $x$ and $\psi$, Remark \ref{rem:MR lem family} yields Assumption \ref{ass:MR unif}.
\end{remark}

\section{Proof of the ULDP in the subcritical case}\label{sec:ULDP compact subcritical}

In this section, we prove Theorem \ref{th:ULDP compact subcritical}. 
The main difficulty is to prove an estimate uniform over bounded sets of initial data in $\Xtr$. For fixed initial data $x$, Corollary \ref{cor:uniform skeleton estimate} already provides an energy estimate. 
To extend this   to an estimate uniform over bounded sets of initial data in  $\Xtr$, the key idea is that away from the initial time, one can establish continuous dependence of skeleton solutions on the initial data in the weaker $X_0$ topology, provided that the solutions remain bounded in the solution space (see \eqref{eq:sub impl}). Together with a uniform local estimate, this allows us to exploit the compact embedding of $X_1$, and hence of $\Xtr$, into $X_0$.

\begin{proof}[Proof of Theorem \ref{th:ULDP compact subcritical}] 
By Theorem \ref{th:ULDP abstract} and the assumptions, it suffices to verify Assumptions \ref{ass:skel unif} and \ref{ass:MR unif}. 

For the verification of these two assumptions, we may assume 
that $D$ is compact in $X_0$. Indeed, since $D$ is bounded in $\Xtr$ and closed trace balls are compact in $X_0$
(see Step~1 below), the closure of $D$ in $X_0$ is compact 
in $X_0$ and bounded in $\Xtr$. Since Assumption \ref{ass:glob skel} holds for every $x$ in this closure, we may replace $D$ by its closure in $X_0$.

Fix $T,K>0$ and let $S_K$ be as in \eqref{eq:SKGammaK}. 
In Step~3, we will combine  Steps~1 and 2 to verify Assumption \ref{ass:skel unif}. Assumption \ref{ass:MR unif} then follows using \eqref{eq:frozen MR II} verified in Step~1.

\smallskip
\noindent\textbf{Step 1} (Uniform local estimate): 
Since $X_1$ embeds compactly into $X_0$, it follows from \cite[Th.\ 3.8.1, Cor.\ 3.8.2]{BL76} and reiteration that 
$\Xtr$ embeds compactly into $X_\eta$. Thus, using reflexivity of $\Xtr$, for all $m>0$, $D_m\ceqq\{z\in\Xtr:\|z\|_{\Xtr}\leq m\}$ is both relatively compact and weakly compact in $X_\eta$, hence closed, and therefore compact in $X_\eta$.

Next, we prove that \eqref{eq:frozen MR II} holds. For $y\in D_m$, write $M_y\ceqq M_{p,\kappa,A(\cdot,y)}(0,T)<\infty$ by Assumption \ref{ass:Av maxreg2}.
By \eqref{eq:Xeta lip} and absorption, similar to the proof of Lemma \ref{lem:Av maxreg}, we have $M_z\leq 2M_y$ for
$z\in D_m$ whenever $M_y C_{m,T}\|z-y\|_{X_\eta}\leq\tfrac12$. 
By compactness of $D_m$ in $X_{\eta}$, there exist $y_1,\ldots,y_k\in D_m$ such that $\sup_{z\in D_m} M_z \leq 2\max_{1\leq i\leq k}M_{y_i}<\infty$, 
proving \eqref{eq:frozen MR II}.

Consequently, recalling also  \eqref{eq:Xeta lip} and the assumed subcriticality of $F$ and $G$, we may apply Proposition \ref{prop:loc wpn subcritical II}, which yields a $t_0\in(0,T)$ and $N_{D,K,t_0}<\infty$ such that
\begin{equation}\label{eq:sub II common time}
 \sup_{x\in D}\sup_{\psi\in S_K} \big[\|u_x^\psi\|_{E_{p,\kappa}(0,t_0)}+ \|(u_x^\psi)'\|_{L_+(0,t_0)}\big]\leq N_{D,K,t_0},
\end{equation}
with the space $L_+(0,t_0)$ defined in Proposition \ref{prop:loc wpn subcritical II}.

\smallskip
\noindent\textbf{Step 2} (Continuous dependence away from time zero): 
Let $x_j,x\in D$ and $\psi_j\in S_K$ for $j\in\N$, and suppose that $x_j\to x$ in $X_0$. Let
\[
 u_j\ceqq u_{x_j}^{\psi_j},\qquad
 v_j\ceqq u_x^{\psi_j},\qquad
 w_j\ceqq u_j-v_j.
\]
We claim that for any $(\tau_j)\subset(t_0,T]$, the following implication holds:
\begin{equation}\label{eq:sub impl}
 \sup_{j\in\N}\|u_j\|_{E_{p,\kappa}(0,\tau_j)}<\infty\implies \lim_{j\to\infty} \big( \|w_j\|_{C([t_0,\tau_j];\Xtr)} +\|w_j\|_{L^p(t_0,\tau_j,\wk;X_1)}\big)=0.
\end{equation} 

Suppose that $N\ceqq\sup_{j\in\N}\|u_j\|_{E_{p,\kappa}(0,\tau_j)}<\infty$. 
By Corollary \ref{cor:uniform skeleton estimate}, we have for fixed $x\in D$: 
\[
\sup_{j\in\N}\|v_j\|_{E_{p,\kappa}(0,\tau_j)}\leq \sup_{\psi\in S_K}\|u_x^\psi\|_{E_{p,\kappa}(0,T)}\eqqc N_{x,K,T}<\infty.
\]
Moreover, since $(v_j)\subset\Gamma_K$, where $\Gamma_K$ is defined in \eqref{eq:SKGammaK} for the fixed initial datum $x$, the compactness argument in the proof of Corollary \ref{cor:uniformMRconstant}, applied directly to the maximal regularity estimate in Definition \ref{def: MR},
yields 
\begin{equation}\label{eq:sub II singleton}
 \sup_{j\in\N} M_{p,\kappa,A(\cdot,v_j(\cdot))}(0,T)<\infty.
\end{equation}  
Next, note that $\|x_j-x\|_{\Xtr}$ need not become small, as we only have convergence in $X_0$. Therefore, we remove the initial data from $w_j$ using cutoff functions $\chi_n$ defined by
 $\chi_n(s)\ceqq  (0\vee(1+\frac1n\log\frac{s}{t_0}))\wedge1$ (with $\chi_n(0)\ceqq 0$). Note that
\[
 \chi_n=0\,  \text{ on }\,[0,t_0e^{-n}],\qquad
 \chi_n'(s)=(ns)^{-1} \, \text{ on }\,(t_0e^{-n},t_0),\qquad
 \chi_n=1 \, \text{ on }\,[t_0,T].
\]

We will bound $\|\chi_n w_j\|_{E_{p,\kappa}(0,\tau_j)}$ using the space
$ L_+(0,t)$ from Proposition \ref{prop:loc wpn subcritical II}.  
We claim that
\begin{equation}\label{eq:sub II comparison}
 \|\chi_n w_j\|_{E_{p,\kappa}(0,\tau_j)} \leq C\|\chi_n'w_j\|_{L_+(0,t_0)}
\end{equation}
for a constant $C$ independent of $n$ and $j$.
Indeed, $\chi_n w_j$ solves
\[
 (\chi_n w_j)' + A(\cdot,v_j)\chi_n w_j = [B(\cdot,v_j)\chi_n w_j]\psi_j+h, \qquad (\chi_n w_j)(0)=0,
\]
where
\begin{align*}
h&\ceqq \chi_n'w_j
+\chi_n\big(A(\cdot,v_j)-A(\cdot,u_j)\big)u_j+\chi_n\big(F(\cdot,u_j)-F(\cdot,v_j)\big)\\
&\qquad+\chi_n\big[\big(B(\cdot,u_j)-B(\cdot,v_j)\big)u_j
+G(\cdot,u_j)-G(\cdot,v_j)\big]\psi_j.
\end{align*}
By 
\cite[Th.\ 2.11]{TV26NonlSkel}, we have 
\[
 \|\chi_n w_j\|_{E_{p,\kappa}(0,t)}\leq C\|h\|_{L_+(0,t)}
\]
for all $t\in(0,\tau_j]$, with $C$ independent of $j$, $n$, and $t$ thanks to \eqref{eq:sub II singleton} and \eqref{eq: growth bnd AB}.

For $A$ and $B$, we use \eqref{eq: loc lip cond AB} and H\"older's inequality. For $F$ and $G$, we argue as in the proof of Lemma \ref{lem:Gronwall est F}, in which multiplying \eqref{eq: loc lip cond FG} by $\chi_n$ simply replaces $u_j-v_j$ by $\chi_n w_j$ in the difference norms.
Then, using $\|\psi_j\|_{L^2(0,T;U)}\leq K$ and absorbing $\sigma\|\chi_n w_j\|_{E_{p,\kappa}(0,t)}^p$ for sufficiently
small $\sigma>0$, and noting that $\chi_n'=0$ on $(t_0,T]$, we obtain for all $t\in(0,\tau_j]$,
\begin{align*}
 \|\chi_n w_j\|_{E_{p,\kappa}(0,t)}^p &\lesssim_{N,x,K,T} \|\chi_n'w_j\|_{L_+(0,t_0)}^p 
 +\int_0^t s^\kappa (1+\|u_j(s)\|_{X_1}^p+\|v_j(s)\|_{X_1}^p)\|\chi_n w_j\|_{E_{p,\kappa}(0,s)}^p\dd s.
\end{align*}
Since $\|(\cdot)^\kappa
 (1+\|u_j\|_{X_1}^p+\|v_j\|_{X_1}^p)\|_{L^1(0,\tau_j)}\lesssim_{T,\kappa} 1+ N^p+N_{x,K,T}^p$, Gr\"onwall's inequality gives \eqref{eq:sub II comparison}.

We continue by bounding the right-hand side $\|\chi_n'w_j\|_{L_+(0,t_0)}$ of \eqref{eq:sub II comparison}. Write
\begin{equation}\label{eq:chi decomp}
 \chi_n'(s)w_j(s)=\chi_n'(s)(x_j-x)+\chi_n'(s)\int_0^s w_j'(r)\dd r.
\end{equation}
For $a\in(0,1)$, a change of variables in each component of the sum space $L_+(0,t_0)$,
taking the infimum over all decompositions of $w_j'$,
and \eqref{eq:sub II common time} give
\[
 \|w_j'(a\cdot)\|_{L_+(0,t_0)}\leq \|w_j'\|_{L_+(0,t_0)}a^{-\delta}\leq 2N_{D,K,t_0} a^{-\delta},
 \qquad
 \delta\ceqq\frac{1+\kappa}{p} +\max\{\alpha,\tfrac12+\tilde\alpha\}<1.
\]
Therefore, since $s\chi_n'(s)\leq n^{-1}$ and by the triangle inequality for the Bochner integral, we have
\[
\Big\|\chi_n'(s)\int_0^s w_j'(r)\dd r\Big\|_{L_+(0,t_0)}= \Big\|s\chi_n'(s)\int_0^1 w_j'(as)\dd a
 \Big\|_{L_+(0,t_0)}
 \leq n^{-1}\int_0^1
 \|w_j'(a\cdot)\|_{L_+(0,t_0)}\dd a
 \lesssim n^{-1}.
\]
Recalling that $\chi_n=1$ on $[t_0,T]$, and recalling \eqref{eq:sub II comparison} and \eqref{eq:chi decomp}, we thus obtain
\begin{align*}
 \|w_j\|_{C([t_0,\tau_j];\Xtr)}
 +\|w_j\|_{L^p(t_0,\tau_j,\wk;X_1)}
 &\leq \|\chi_n w_j\|_{E_{p,\kappa}(0,\tau_j)}\lesssim \|\chi_n'\|_{L^p(0,t_0,\wk)}\|x_j-x\|_{X_0}
 +n^{-1}.
\end{align*}
Since $x_j\to x$ in $X_0$, letting first $j\to\infty$ and then $n\to\infty$ proves \eqref{eq:sub impl}.

\smallskip
\noindent\textbf{Step 3} (Uniform global estimate): 
We now verify Assumption \ref{ass:skel unif}. 
Suppose that the latter fails. Then there exist $(x_j)\subset D$ and $(\psi_j)\subset S_K$ such that $\|u_{x_j}^{\psi_j}\|_{E_{p,\kappa}(0,T)}\to\infty$.
By compactness of $D$ in $X_0$, passing to a subsequence, we may assume that $x_j\to x$ in $X_0$ for some $x\in D$.

Let $L\ceqq N_{D,K,t_0}+N_{x,K,T}+1$ with the constants from Steps 1 and 2, and define for $j\in\N$:
\[
\tau_j\ceqq \inf\{t\in(0,T]:\|u_j\|_{E_{p,\kappa}(0,t)}=L\}\wedge T. 
\]
By continuity and \eqref{eq:sub II common time}, we have $t_0<\tau_j\leq T$. Since $\|u_j\|_{E_{p,\kappa}(0,T)}\to\infty$, we have  $\|u_j\|_{E_{p,\kappa}(0,\tau_j)}=L$ for all large enough $j\in\N$.
Hence, for all such $j$, \eqref{eq:sub impl} of Step~2 gives
\begin{align*}
 L=\|u_j\|_{E_{p,\kappa}(0,\tau_j)}
 &\leq \|u_j\|_{E_{p,\kappa}(0,t_0)} +\|v_j\|_{E_{p,\kappa}(0,T)} +\|w_j\|_{C([t_0,\tau_j];\Xtr)} +\|w_j\|_{L^p(t_0,\tau_j,\wk;X_1)}\\
 &\leq N_{D,K,t_0}+N_{x,K,T}+o(1),
\end{align*}
contradicting the definition of $L$.

Finally, \eqref{eq:frozen MR II} proved in Step 1 and Assumption \ref{ass:skel unif} proved above imply that also Assumption \ref{ass:MR unif} is satisfied, by the last part of Remark \ref{rem:MR along skeletons}. 
Restricting both estimates to the original set $D$ proves the first assertion of Theorem \ref{th:ULDP compact subcritical}. 
If Assumption~\ref{ass:glob SPDE} holds on $D$ with a common $\eps_0>0$, then Theorem \ref{th:ULDP abstract} gives the second assertion.
\end{proof}

\section{An LDP without a ULDP over bounded sets}\label{sec:LDP no ULDP} 

In our general ULDP result, Theorem \ref{th:ULDP abstract}, we require a uniform a priori estimate for the skeleton solutions and uniform maximal regularity along these solutions (Assumptions \ref{ass:skel unif} and \ref{ass:MR unif}).
In Theorem \ref{th:ULDP compact subcritical}, we showed that in the subcritical case, under a compact embedding of $X_1$ into $X_0$ and suitable local Lipschitz assumptions on $A$ and $B$, both uniform bounds follow from global well-posedness of the skeleton equation for   fixed initial data.

In the next example, we consider an autonomous semilinear equation in an infinite-dimensional Hilbert space with subcritical nonlinearities and one-dimensional noise. 
All assumptions of Theorem \ref{th:LDP abstract} are satisfied for every initial datum, but both the uniform a priori estimate in Assumption \ref{ass:skel unif} and the Freidlin--Wentzell ULDP fail on a bounded set of initial data.

This shows that in Theorem \ref{th:ULDP abstract}, the uniform a priori estimate in Assumption \ref{ass:skel unif} cannot in general be replaced by global well-posedness of each skeleton equation. Moreover, it shows that the compactness assumption in Theorem \ref{th:ULDP compact subcritical} cannot be omitted in general, even in the semilinear subcritical case.    

\begin{example}[An LDP without a Freidlin--Wentzell ULDP over bounded sets of initial data]
\label{ex:LDP no ULDP}
Let $X_0=X_1=H\ceqq\ell^2\oplus\R$, $\Opk=H$, $U=\R$, $p\in(2,\infty)$, $\kappa=0$ and $A=B=f=g=0$.
Let $(e_n)$ be the standard orthonormal basis of $\ell^2$ and define $Q\in\calL(\ell^2)$ by $Qe_n=n^{-1}e_n$.
For $x=(y_0,z_0)\in H$, consider the following equation for $Y_x^\eps=(y,z^\eps)$:
\[
\begin{cases}
 y'=\|y\|_{\ell^2}^2(1-\langle Qy,y\rangle_{\ell^2})y,
 &y(0)=y_0,\\
 \ddd z^\eps=\sqrt{\eps}\|y\|_{\ell^2}\dd W,
 &z^\eps(0)=z_0,
\end{cases}
\]
where $W$ is a standard real Brownian motion. The skeleton solution
$u_x^\psi=(y,z^\psi)$ has the same first component as $Y^\eps_x$, while its second component  solves $(z^\psi)'=\|y\|_{\ell^2}\psi$, $z^\psi(0)=z_0$.

Up to equivalent norms, all interpolation spaces coincide with $H$ and
$$
E_{p,0}(0,T)=C([0,T];H),\qquad 
\mathcal S_{p,0}(0,T)
 =C([0,T];H)\cap
\bigcap_{0<\theta<1/2}H^{\theta,p}(0,T;H).
$$ 
Note that the polynomial drift is Lipschitz on bounded sets and the diffusion is globally Lipschitz. Consequently, Assumption \ref{ass:nonlinear} holds with $m=1$, $\alpha=\tilde\alpha=0$, $\rho=\tilde\rho=1,$ and $ \beta=\varphi=\tilde\beta=\tilde\varphi  =1-\frac{3}{4p},$ 
where \eqref{eq: subcriticalF} and \eqref{eq: subcriticalG}   hold with strict inequalities. 
Moreover, $A_0\ceqq 0$ has stochastic maximal $L^p(0,T;H)$-regularity by \cite[Th.\ 3.13]{AVsurvey}, so Assumption \ref{ass:refoperator SMR} is satisfied. 
Since $A=0$, Assumption \ref{ass:Av maxreg2} and the uniform maximal regularity bound in Assumption \ref{ass:MR unif} hold trivially. Below, we will show that the SPDE and skeleton equations are   well-posed and the LDP holds with a good rate function for fixed initial data, but for  initial data in $D=\{x\in H:\|x\|_H\leq 1\}$, both a uniform skeleton estimate  and the Freidlin--Wentzell ULDP fail. 

If $y_0=0$, then $y=0$. Otherwise, we write $y_0=r_0e$ with $r_0>0$ and $\|e\|_{\ell^2}=1$. Since the drift is a scalar multiple of $y$, we have $y(t)=r(t)e$, where $r$ solves
\[
 r'=r^3(1-a_e r^2),\; r(0)=r_0,\qquad
 a_e\ceqq\langle Qe,e\rangle_{\ell^2}>0.
\]
Since $a_e^{-1/2}$ is an equilibrium, $r'>0$ for $0<r<a_e^{-1/2},$ and $r'<0$ for $r>a_e^{-1/2}$, we have  $0<r(t)\leq\max\{r_0,a_e^{-1/2}\}$. 
By  the classical blow-up criterion for ODEs (see \cite[Cor.\ 2.16]{teschl12}),
this gives  a global solution $r\in C^1([0,\infty))$. Hence, we obtain a solution $y\in C([0,T];\ell^2)$, which is furthermore unique by local Lipschitz continuity of the drift and Gr\"onwall's inequality.  Since $y\in C([0,T];\ell^2)$, existence and uniqueness of continuous solutions $z^\eps$ and $z^\psi$ follow directly by integration. Recalling that $E_{p,0}(0,T)=C([0,T];H)$, this verifies Assumptions \ref{ass:glob SPDE} and \ref{ass:glob skel} for every $x\in H$. 

By Theorem \ref{th:LDP abstract}, for every $x\in H$ and
$T\in(0,\infty)$, the family $(Y_x^\eps)_{\eps>0}$
satisfies the LDP on $\mathcal S_{p,0}(0,T)$ as
$\eps\downarrow0$, with good rate function
\[
 I_x(v)\ceqq\frac12\inf\Big\{\int_0^T|\psi(t)|^2\dd t:  \psi\in L^2(0,T;\R),\ v=u_x^\psi\Big\},
 \qquad \inf\varnothing\ceqq \infty.
\]

Now take $T=1$, $D\ceqq\{x\in H:\|x\|_H\leq1\},$ and
$x_n\ceqq(e_n,0)\in D$.
Although $a_e>0$ for all unit vectors $e$, we have $a_{e_n}=n^{-1}\to0$, so the coefficient of the damping term in the equation for $r$ becomes arbitrarily small.
For $x=x_n$, we have $y(t)=r_n(t)e_n$ with $r_n(0)=1$.
Since $(r_n^{-2})'=-2+2n^{-1}r_n^2$, the skeleton solution $u_{x_n}^0$ corresponding to $\psi=0$ satisfies
\[
 \|u_{x_n}^0\|_{C([0,1];H)}^2
 =\|r_n\|_{C([0,1])}^2
 \geq\int_0^1r_n(t)^2\dd t
 =\frac n2\big(1+r_n(1)^{-2}\big)
 \geq\frac n2.
\]
Thus Assumption \ref{ass:skel unif} fails already for the zero control. 

We now show that the Freidlin--Wentzell ULDP fails even in $E_{p,0}(0,1)=C([0,1];H)$. Starting from $x_n$, we have $z^\eps(1)=\sqrt{\eps}\int_0^1r_n(t)\dd W(t)$ with $r_n$ deterministic, so $z^\eps(1)$ is a centered Gaussian with variance $\eps\int_0^1r_n(t)^2\dd t\geq\frac{\eps n}{2}$. Thus, for every $\eps>0$, we obtain
\[
 \P\big(\|Y_{x_n}^\eps-u_{x_n}^0\|_{C([0,1];H)}<1\big)
 =\P\big(\|z^\eps\|_{C([0,1])}<1\big) \leq \P\big(|z^\eps(1)|<1\big)
 \leq\frac{2}{\sqrt{2\pi\frac{\eps n}{2}}} 
 \to 0\quad\text{as }n\to\infty.
\]
Moreover, since $I_{x_n}(u_{x_n}^0)=0$, we have $u_{x_n}^0\in\Phi_{x_n}(s_0)= \{z : I_{x_n}(z) \leq s_0\}$ for all $s_0>0$ and $n\in\N$. 
Therefore, for all $s_0>0$, the convergence above gives 
\[
 \liminf_{\eps\downarrow0}
 \inf_{x\in D}\inf_{v\in\Phi_x(s_0)} \Big(\eps\log\P\big(\|Y_x^\eps-v\|_{C([0,1];H)}<1\big) +I_x(v)\Big) =-\infty.
\]
This contradicts the Freidlin--Wentzell lower bound in Definition \ref{def:uldp}.
The embedding $\mathcal S_{p,0}(0,1)\into E_{p,0}(0,1)$ is uniformly continuous by linearity and since  the metric in \eqref{eq:S metric} is translation invariant. Hence the Freidlin--Wentzell lower bound also fails in $\mathcal S_{p,0}(0,1)$.
\end{example}

\section*{Acknowledgements and declarations}


\subsubsection*{Funding}
Both authors were supported by the VICI subsidy VI.C.212.027 of the Netherlands Organisation for Scientific Research (NWO) during this study. 

\subsubsection*{AI disclosure} 
This project was already at an advanced stage before the authors first  used AI models in this work. Preliminary projects began in 2024, and in March 2026, 
the authors obtained a first version of the LDP stated in Theorem \ref{th:LDP abstract} and  an application to reaction-diffusion equations.  

In the final months of the project, the authors asked ChatGPT (GPT-5.6 and GPT-6) for improvements to proofs. 
Most notably, ChatGPT suggested using the times $\tau_k$ and $\tau_{n,\eps}$ in the proofs of Theorems \ref{th:cpt sublevel} and \ref{th:stoch control}, 
respectively, in order to drop two a priori bound assumptions that the authors had imposed as in \cite{T25L2LDP}. 
These ideas were incorporated  with only minimal adjustments to the proofs.

At the end of the project, the authors added Theorem \ref{th:ULDP abstract}, and  used ChatGPT (GPT-6.2 and GPT-6.3) to give a proof of a subcritical ULDP result that they expected to hold without the uniform skeleton bound assumption. The latter resulted in Theorem \ref{th:ULDP compact subcritical}.
Moreover, the authors owe the construction in Example \ref{ex:LDP no ULDP} to ChatGPT  (GPT-6.3). 

Finally, the authors used  ChatGPT (GPT-6.3) to check the final draft  for mathematical and typographical errors, which led only to minor corrections.

The authors are fully responsible for the content and correctness of the manuscript.  

\subsubsection*{Data availability} No datasets were generated or analyzed during this study. 

\subsubsection*{Conflicts of interest} The authors have no relevant financial or non-financial interests. 


\bibliographystyle{plain}
\bibliography{literature}

\end{document}